\documentclass[11pt,reqno]{amsart}
\usepackage[margin=1.08in,headsep=16pt,headheight=14pt]{geometry}
\usepackage{amsmath,amssymb}

\usepackage{tikz}
\definecolor{thtblue}{RGB}{32,79,131}
\definecolor{thtgreen}{RGB}{0,117,105}
\definecolor{thtrust}{RGB}{166,64,25}
\definecolor{thtink}{RGB}{34,47,60}
\tikzset{
  tht/.style={font=\small,draw=thtink,text=thtink,
    line width=.55pt,line join=round,line cap=round,
    every node/.style={inner sep=2.3pt}},
  tht axis/.style={->,line width=.45pt,thtink},
  tht grid/.style={line width=.3pt,black!18},
  tht guide/.style={line width=.5pt,dash pattern=on 1.9pt off 2pt,black!56},
  tht open/.style={line width=.82pt,dash pattern=on 3.5pt off 2pt},
  tht title/.style={font=\small\itshape},
  tht point/.style={circle,inner sep=0pt,minimum size=4.4pt,fill=thtink},
  tht hollow/.style={circle,inner sep=0pt,minimum size=5pt,fill=white,
      line width=.8pt,draw=thtink}
}
\usepackage[final,hidelinks,bookmarksnumbered]{hyperref}
\hypersetup{pdftitle={The triangular Hilbert transform: the full H\"older range and maximal truncations}}
\allowdisplaybreaks[2]
\numberwithin{equation}{section}
\newtheorem{theorem}{Theorem}

\newtheorem{lemma}{Lemma}[section]
\newtheorem{proposition}[lemma]{Proposition}
\newtheorem*{corollary}{Corollary}
\newcommand{\R}{\mathbb R}
\newcommand{\Z}{\mathbb Z}
\newcommand{\ind}{\mathbf 1}
\newcommand{\T}{\mathcal T}
\newcommand{\D}{\mathcal D}
\newcommand{\F}{\mathcal F}
\newcommand{\Q}{\mathcal Q}
\newcommand{\A}{\mathcal A}
\newcommand{\E}{\mathcal E}
\newcommand{\B}{\mathcal B}
\newcommand{\Lr}{\mathcal L_\rho}
\newcommand{\op}{\mathrm{op}}
\newcommand{\HS}{\mathrm{HS}}
\newcommand{\ac}{\mathrm{ac}}
\newcommand{\en}{\mathfrak F^{(q)}}
\newcommand{\del}{\partial}
\newcommand{\eps}{\varepsilon}
\newcommand{\dd}{\,d}
\newcommand{\bz}{\mathbf z}
\newcommand{\base}{\mathrm b}
\newcommand{\avg}[2]{\langle #1\rangle_{#2}}
\newcommand{\rr}{\mathsf r}
\DeclareMathOperator{\tr}{tr}
\DeclareMathOperator{\dist}{dist}
\DeclareMathOperator{\supp}{supp}
\DeclareMathOperator{\diag}{diag}
\DeclareMathOperator{\Rea}{Re}
\title[The triangular Hilbert transform]{The triangular Hilbert transform:\\ the full H\"older range and maximal truncations}
\author{Wenjuan Li, Boqian Liu, Huiju Wang, and Shaoyi Wu}
\thanks{This work is supported by the National Key R\&D Program of China
	(No.~2023YFA1010800) and the National Natural Science Foundation of China
	(Nos.~12301113 and 12271435).}

\date{}
\begin{document}

\begin{abstract}
We establish uniform bounds for the triangular Hilbert transform throughout the open H\"older simplex, extending the symmetric estimate at $(3,3,3)$ to every triple $1<s_0,s_1,s_2<\infty$ satisfying $1/s_0+1/s_1+1/s_2=1$.
The main result is a maximal truncation inequality from $L^{p_1}(\mathbb{R}^2)\times L^{p_2}(\mathbb{R}^2)$ to $L^p(\mathbb{R}^2)$ for independently varying exponents $2<p_1,p_2<\infty$ and $1/p=1/p_1+1/p_2$. It implies joint almost-everywhere and $L^p$ convergence of the truncations and, by symmetry, the full range of uniform trilinear estimates.
	
The principal difficulty in passing beyond the symmetric point is to obtain a local estimate compatible with both
exponents close to two and arbitrarily large exponents. We address this by replacing the cubic trace energy with
a functional whose growth in each singular value $t$ is comparable to $t^2\log(1+t)$. An average of resolvents over several scales recovers control of the mixed terms lost through this reduction in growth. Combined with a decomposition according to row and column densities, this yields a local estimate for every $q>2$ with a density gain of $\delta^{1-1/q}$ up to a logarithmic factor.
	
We also obtain quantitative bounds on the growth of the maximal norm and extend the estimates to odd homogeneous kernels with integrable angular part, uniformly in the dimension and in the linear maps defining the translations.
\end{abstract}

\maketitle
\begingroup
\small
\makeatletter
\def\l@part{\@tocline{-1}{6pt plus1pt}{0pt}{}{\bfseries}}
\makeatother
\tableofcontents
\endgroup

\section{Introduction and main results}\label{s:intro}

The triangular Hilbert transform provides a fundamental example
of a multilinear singular integral with entangled variables.
A natural question is to determine the full range of Lebesgue
exponents for which the associated trilinear form is bounded
uniformly in the truncation radii. Although symmetry and
interpolation reduce the symmetric estimate at $(3,3,3)$ to
a bound at any off-diagonal H\"older triple, the reverse
implication is not available. A further difficulty arises
when the truncation radii are allowed to vary from point to
point. In this paper, we establish a maximal truncation
estimate and deduce uniform bounds for the trilinear form
throughout the open H\"older simplex.

\subsection{Maximal truncations, the scalar form and norm growth}
For complex-valued functions on the plane and $0<\eps<L<\infty$, write
\begin{equation}\label{def:T}
 \begin{split}
 T_{\eps,L}(F_1,F_2)(x,y)&=
 \int_{\eps<|t|<L}F_1(x+t,y)F_2(x,y+t)\,\frac{dt}{t},\\
 T_*(F_1,F_2)(x,y)&=\sup_{0<\eps<L<\infty}|T_{\eps,L}(F_1,F_2)(x,y)|.
 \end{split}
\end{equation}
We take measurable representatives and define the maximal function to be
zero on the exceptional null set in Theorem~\ref{thm:main}. Changing
either representative on a null set does not affect the truncations
outside a common null set: apply Fubini to the translated exceptional
sets on each strip $|t|\le n$, $n\in\mathbb N$.

For $t>0$, the terms at $t$ and $-t$ in \eqref{def:T} sample the two
pairs of points in Figure~\ref{fig:cycle}(a) with opposite signs. The cancellation between them must be
controlled even when the two radii vary with $(x,y)$.

\begin{theorem}[Maximal truncations]\label{thm:main}
Let $2<p_1,p_2<\infty$ and $1/p=1/p_1+1/p_2$. For $F_i\in L^{p_i}(\R^2)$
the finite truncations are absolutely defined on a common set of full
measure and $T_*$ is measurable there. Moreover,
\begin{equation}\label{main}
 \|T_*(F_1,F_2)\|_p\le C_{p_1,p_2}\|F_1\|_{p_1}\|F_2\|_{p_2}.
\end{equation}
\end{theorem}

\begin{corollary}[Joint principal values]
Under the hypotheses of Theorem~\ref{thm:main}, the truncations
$T_{\eps,L}(F_1,F_2)$ converge to a common limit $T(F_1,F_2)$ almost
everywhere and in $L^p(\R^2)$ as $\eps\downarrow0$ and
$L\uparrow\infty$ independently.
\end{corollary}

\begin{theorem}[The full H\"older range]\label{thm:scalar}
Let $1<s_0,s_1,s_2<\infty$ with $\sum_i1/s_i=1$.
For $F_i\in L^{s_i}(\R^2)$ one has
\begin{equation}\label{scalar}
 \sup_{0<\eps<L<\infty}
 \left|\int_{\R^2} F_0(x,y)T_{\eps,L}(F_1,F_2)(x,y)\dd x\dd y\right|
 \le C_{s_0,s_1,s_2}\prod_{i=0}^2\|F_i\|_{s_i}.
\end{equation}
The scalar integrals have a joint limit as $\eps\downarrow0$ and $L\uparrow\infty$.
\end{theorem}
The position of the supremum distinguishes the two theorems.
In \eqref{main} it is taken pointwise, whereas in \eqref{scalar}
it is taken after integration. By duality the latter gives
uniform $L^p$ bounds for fixed radii, and hence joint $L^p$
convergence by approximation, whenever $1<p_1,p_2<\infty$ and
$1/p=1/p_1+1/p_2<1$ (Section~\ref{s:scalar}). This includes
pairs with one exponent at most two, for which we do not assert
almost-everywhere convergence.

\begin{theorem}[Growth of the maximal norm]\label{thm:quant}
There are absolute constants $c,C>0$ such that for $2\le p<\infty$,
\begin{equation}\label{quant}
 cp\le
 \sup_{\|F_1\|_{2p}=\|F_2\|_{2p}=1}\|T_*(F_1,F_2)\|_p
 \le Cp^5 .
\end{equation}
\end{theorem}

As $p$ increases, the reciprocal exponents of the associated scalar
estimate approach the vertex $(1,0,0)$ of the H\"older simplex.
Even the indicator of a single square forces the maximal norm to
grow at least linearly along this path. Its optimal order of growth
remains open.

\smallskip\noindent\emph{How the three results are related.}
We prove Theorem~\ref{thm:main} by the following implications:
\[
 \underset{\text{Proposition~\ref{p:tree}}}{\text{Tree estimate}}
 \;\xrightarrow{\ \text{stopping squares}\ }\;
 \underset{\text{Proposition~\ref{p:testing}}}{\text{Variable-radius testing}}
 \;\xrightarrow{\ \text{finite maxima}\ }\;
 \underset{\text{Theorem~\ref{thm:main}}}{\text{Maximal bound}} .
\]
We work backwards in Part~\ref{part:reduction}. Section~\ref{s:pre}
proves the second implication and Section~\ref{s:trees} the first.
The task in Parts~\ref{part:local} and~\ref{part:tree} is then to
prove the single-tree estimate, completed in Section~\ref{s:sum}.

For fixed radii the symmetry of the triangular form allows any of
the three functions to serve as the test. This gives
Theorem~\ref{thm:scalar} from Theorem~\ref{thm:main}
(Section~\ref{s:conseq}). The upper bound in Theorem~\ref{thm:quant}
comes from tracking the constants in the proof of Theorem~\ref{thm:main};
the lower bound follows from a single square (Section~\ref{s:quant}).

\subsection{The triangular form}
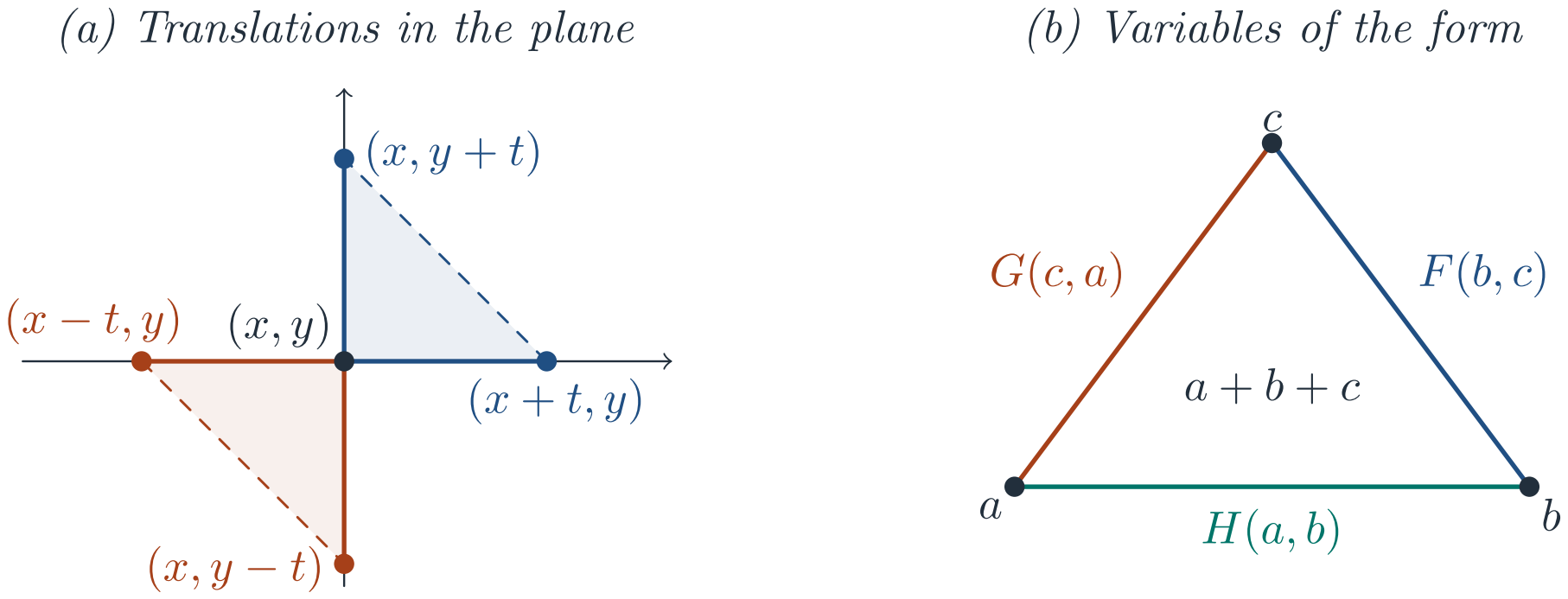
\begin{figure}[htbp]
\centering
\begin{tikzpicture}[tht]
 \begin{scope}
  \node[tht title] at (0,2.53) {(a) Translations in the plane};
  \draw[tht axis] (-2.46,0)--(2.51,0);
  \draw[tht axis] (0,-1.72)--(0,2.09);
  \fill[thtblue!9] (0,0)--(1.55,0)--(0,1.55)--cycle;
  \fill[thtrust!8] (0,0)--(-1.55,0)--(0,-1.55)--cycle;
  \draw[thtblue,line width=1pt] (1.55,0)--(0,0)--(0,1.55);
  \draw[thtrust,line width=1pt] (-1.55,0)--(0,0)--(0,-1.55);
  \draw[thtblue,dashed] (1.55,0)--(0,1.55);
  \draw[thtrust,dashed] (-1.55,0)--(0,-1.55);
  \node[tht point] at (0,0) {};
  \node[above left] at (0,0) {$(x,y)$};
  \foreach \x/\y in {1.55/0,0/1.55}
    \node[tht point,fill=thtblue] at (\x,\y) {};
  \foreach \x/\y in {-1.55/0,0/-1.55}
    \node[tht point,fill=thtrust] at (\x,\y) {};
  \node[below,text=thtblue] at (1.62,-.04) {$(x+t,y)$};
  \node[right,text=thtblue] at (.06,1.59) {$(x,y+t)$};
  \node[above,text=thtrust] at (-1.92,.04) {$(x-t,y)$};
  \node[left,text=thtrust] at (-.06,-1.59) {$(x,y-t)$};
 \end{scope}
 \begin{scope}[xshift=7.1cm]
  \node[tht title] at (0,2.53) {(b) Variables of the form};
  \coordinate (va) at (-1.97,-.96);
  \coordinate (vb) at (1.97,-.96);
  \coordinate (vc) at (0,1.67);
  \draw[thtgreen,line width=1pt] (va)--node[below=2pt] {$H(a,b)$}(vb);
  \draw[thtblue,line width=1pt] (vb)--node[above right=1pt] {$F(b,c)$}(vc);
  \draw[thtrust,line width=1pt] (vc)--node[above left=1pt] {$G(c,a)$}(va);
  \foreach \p in {va,vb,vc} \node[tht point] at (\p) {};
  \node[below left] at (va) {$a$};
  \node[below right] at (vb) {$b$};
  \node[above] at (vc) {$c$};
  \node at (0,-.19) {$a+b+c$};
 \end{scope}
\end{tikzpicture}
\caption{Two descriptions of \eqref{def:T}. Left: both coordinate displacements
have length $t>0$. Right: each edge carries one
function in \eqref{simplex}. The vertices record shared variables;
the singularity is on $a+b+c=0$.}
\label{fig:cycle}
\end{figure}

Use $x=-a$, $y=-b$, $t=a+b+c$. The absolute Jacobian is one. Set
\begin{equation}\label{coord}
\begin{aligned}
 F(b,c)&=F_1(b+c,-b),& G(c,a)&=F_2(-a,c+a),\\
 f(a,b)&=F(b,-a-b),& g(a,b)&=G(-a-b,a).
\end{aligned}
\end{equation}
Thus $f(a,b)=F_1(-a,-b)$, $g(a,b)=F_2(-a,-b)$, and all four changes of
two variables preserve area. With $H(a,b)=F_0(-a,-b)$ the scalar pairing is
\begin{equation}\label{simplex}
 \Lambda_{\eps,L}(H,F,G)=
 \iiint_{\eps<|a+b+c|<L}
 H(a,b)F(b,c)G(c,a)\,\frac{da\,db\,dc}{a+b+c}.
\end{equation}
Each factor in \eqref{simplex} shares a different variable with
each of the other two. This is the triangle in
Figure~\ref{fig:cycle}(b).

For $\lambda>0$ replace each function by its composition with the
dilation by $\lambda$ and divide both radii by $\lambda$. The form
is multiplied by $\lambda^{-2}$ and the product of the norms by
$\lambda^{-2\sum_i1/s_i}$. This forces the H\"older relation in
\eqref{scalar}, since \eqref{simplex} is nonzero, for instance when
$H,F,G$ are indicators of small squares centred at $(1,1)$ for $\eps=2$ and $L=4$. Permutations of $a,b,c$ act on all
three functions, up to reversals of their arguments.

\subsection{The exponent regions}
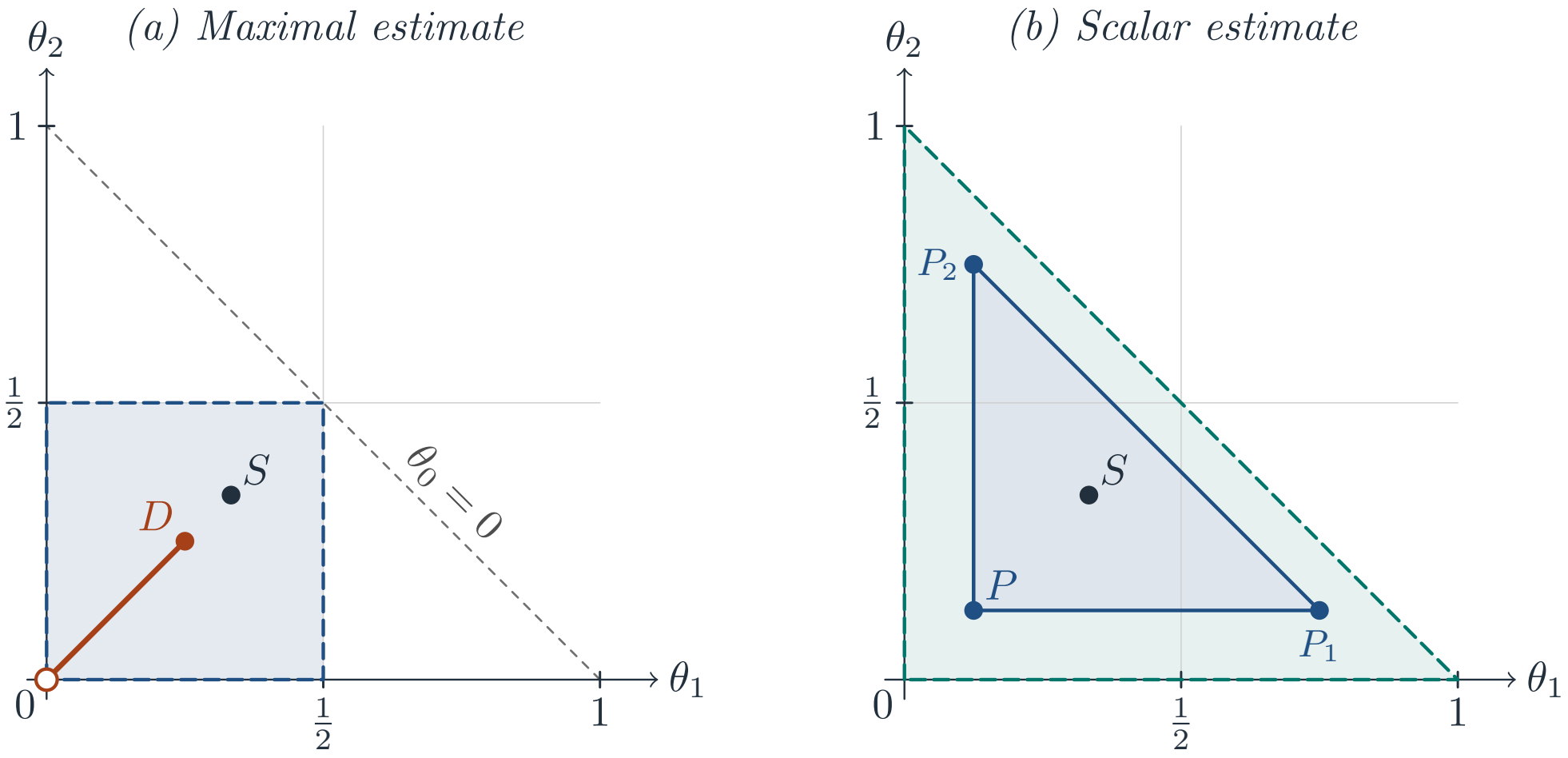
\begin{figure}[htbp]
\centering
\begin{tikzpicture}[tht]
 \foreach \shift/\panel in {0/1,7.1/2}{
 \begin{scope}[xshift=\shift cm,x=4.58cm,y=4.58cm]
   \ifnum\panel=1
     \node[tht title] at (.5,1.175) {(a) Maximal estimate};
     \fill[thtblue!12] (0,0) rectangle (.5,.5);
     \draw[tht guide] (1,0)--(0,1);
   \else
     \node[tht title] at (.5,1.175) {(b) Scalar estimate};
     \fill[thtgreen!10] (0,0)--(0,1)--(1,0)--cycle;
     \fill[thtblue!15] (.125,.125)--(.75,.125)--(.125,.75)--cycle;
   \fi
   \draw[tht grid] (.5,0)--(.5,1) (0,.5)--(1,.5);
   \draw[tht axis] (-.035,0)--(1.105,0) node[right] {$\theta_1$};
   \draw[tht axis] (0,-.035)--(0,1.105) node[above] {$\theta_2$};
   \foreach \t/\lab in {0.5/{\frac12},1/1}{
     \draw (\t,.014)--(\t,-.014) node[below] {$\lab$};
     \draw (.014,\t)--(-.014,\t) node[left] {$\lab$};
   }
   \node[below left] at (0,0) {$0$};
   \ifnum\panel=1
     \draw[thtblue,tht open] (0,0) rectangle (.5,.5);
     \draw[thtrust,line width=1.25pt] (0,0)--(.25,.25);
     \node[tht hollow,draw=thtrust] at (0,0) {};
     \node[tht point,fill=thtrust] at (.25,.25) {};
     \node[above left,text=thtrust] at (.25,.25) {$D$};
     \node[rotate=-45,above,text=black!70] at (.699,.301) {$\theta_0=0$};
   \else
     \draw[thtgreen,tht open] (0,0)--(0,1)--(1,0)--cycle;
     \draw[thtblue,line width=.85pt] (.125,.125)--(.75,.125)--(.125,.75)--cycle;
     \foreach \x/\y in {.125/.125,.75/.125,.125/.75}
       \node[tht point,fill=thtblue] at (\x,\y) {};
     \node[above right,text=thtblue] at (.125,.125) {$P$};
     \node[text=thtblue,font=\footnotesize] at (.061,.75) {$P_2$};
     \node[text=thtblue,font=\footnotesize] at (.75,.061) {$P_1$};
   \fi
   \node[tht point] at ({1/3},{1/3}) {};
   \node[above right] at ({1/3},{1/3}) {$S$};
 \end{scope}}
\end{tikzpicture}
\caption{Reciprocal exponents, with $\theta_0=1-\theta_1-\theta_2$.
Dashed boundaries of the shaded regions are excluded. Left: the open
square in Theorem~\ref{thm:main}; the segment $(0,D]$ marks
Theorem~\ref{thm:quant}. Right: the open triangle in
Theorem~\ref{thm:scalar}. The inner triangle is the convex hull of the
permutations of $(3/4,1/8,1/8)$. The dot $S$ is the symmetric point.}
\label{fig:range}
\end{figure}

For the scalar form write $\theta_i=1/s_i$ and use
$(\theta_1,\theta_2)$ as coordinates, so that
$\theta_0=1-\theta_1-\theta_2$. For the maximal estimate the same
coordinates mean $\theta_i=1/p_i$ for $i=1,2$, and $\theta_0=1/p'$
where $p'=p/(p-1)$. Figure~\ref{fig:range} compares the two regions.

The average of the three cyclic permutations of any reciprocal
triple is $(1/3,1/3,1/3)$. Thus trilinear interpolation at fixed
radii always gives the centre $S$, but the size of the region it
gives depends on the starting triple. For instance, $(4/3,8,8)$
corresponds to $P=(1/8,1/8)$ in Figure~\ref{fig:range}. Its
permutations give $P_1=(3/4,1/8)$ and $P_2=(1/8,3/4)$.
Their convex hull consists precisely of the triples with
$\min_i\theta_i\ge1/8$. Any finite collection of interior triples,
even with all their permutations, leaves a neighbourhood of each
side uncovered.

The segment in the left panel explains why a family of estimates
can do more. Pair the upper bound in Theorem~\ref{thm:quant} with
an $L^{p'}$ function. The three permutations of
\[
 \left(1-\frac1p,\frac1{2p},\frac1{2p}\right)
\]
span the triangle $\min_i\theta_i\ge1/(2p)$, since subtracting
$1/(2p)$ from every coordinate leaves three nonnegative numbers
of sum $1-3/(2p)$. As $p$ runs from $2$ to infinity these triangles
exhaust the open simplex. Thus even this one-parameter family
suffices, by interpolation, for the scalar inequality
\eqref{scalar}. It does not give the same freedom to permute the
exponents in a pointwise maximal estimate.

Theorem~\ref{thm:main} gives a direct proof of the scalar inequality
without interpolation. At most one of the three positive
numbers $\theta_i$ can be at least $1/2$. Permute the two smaller
ones into positions $1,2$ and use \eqref{main} there. The point
$(1/2,1/4)$, for instance, lies on an excluded side of the maximal
square, yet represents an interior scalar triple which can be
permuted to $D$. This argument requires fixed radii. A permutation
interchanging $a$ and $c$ in \eqref{simplex} would turn a radius
depending on $(a,b)$ into one depending on $(c,b)$, and hence on
the variable of integration.

\subsection{The symmetric point and the full H\"older range}\label{s:background}
The triangular form is the first member of the simplex family
beyond the classical Hilbert transform
\cite[Section~9]{GPS}. In the two-function form the kernel is
$1/(a+b)$ and the functions are functions of $a$ and $b$ separately.
In \eqref{simplex} each variable belongs to two functions. One
consequence is that the form is invariant under the simultaneous
replacements
\[
 \begin{aligned}
 H(a,b)&\longmapsto e^{i(\phi_0(a)-\phi_1(b))}H(a,b),\\
 F(b,c)&\longmapsto e^{i(\phi_1(b)-\phi_2(c))}F(b,c),\\
 G(c,a)&\longmapsto e^{i(\phi_2(c)-\phi_0(a))}G(c,a)
 \end{aligned}
\]
for arbitrary measurable real phases $\phi_j$. The phases cancel
pointwise around the cycle in Figure~\ref{fig:cycle}, before any
integration or passage to principal values.

Kova\v c, Thiele and Zorin-Kranich \cite[Appendix~B]{KTZ} explain how
the same form encodes uniform estimates for the one-dimensional
bilinear Hilbert transform and bounds for the linearized Carleson
operator. The latter connection illustrates the role of unequal
exponents. In the reduction of \cite[Appendix~B.3]{KTZ}, formulated
there for $s>2$, the trilinear exponents are $(s,2s',2s')$:
the dual function $h\in L^{s'}$ is split into two factors of modulus
$|h|^{1/2}$, each in $L^{2s'}$. This gives the symmetric triple at
$s=3$, but already at $s=4$ it gives $(4,8/3,8/3)$.

Demeter and Thiele \cite[Section~6]{DT} discussed the flat bilinear
operator in connection with averages for commuting transformations.
Kova\v c, Thiele and Zorin-Kranich \cite[Section~1 and Theorem~1.7]{KTZ}
studied its triangular coordinates and obtained bounds for a Walsh model
under a structural restriction on one of the three functions.
For curved variants, Li, Wang and Yu \cite{LWY} studied estimates
with independent exponents when the translations are by $t$ and
$\gamma(t)$ under smoothness and curvature assumptions on $\gamma$.
In \eqref{def:T} both translations are linear in $t$.

In the survey of Durcik and Thiele \cite[Conjecture~1]{DTS}, the
simplex Hilbert form with $h$ factors is conjectured to satisfy the
estimate with all exponents equal to $h$. At $h=3$ this is precisely
Thiele's Problem~13 \cite[Section~9]{GPS}. The symmetry argument
above explains the choice of this single triple: any estimate in
the open simplex would settle the problem as stated.

\subsubsection*{Cancellation across scales}
For a sum over $n$ consecutive smooth dyadic scales, the triangle
inequality gives a bound of order $n$. Zorin-Kranich
\cite[Theorem~1.3]{ZK} obtained $o(n)$ throughout the open H\"older
range for the simplex form. The square function of Durcik, Kova\v c,
\v Skreb and Thiele \cite[Corollary~5]{DKST} gives square-root
growth for the corresponding smooth sums from $L^4\times L^4$ to
$L^2$ by Cauchy--Schwarz.

For the hard truncations in \eqref{simplex}, taking absolute values
and applying H\"older's inequality at each $t$ costs a factor
$2\log(L/\eps)$. Durcik, Kova\v c and Thiele
\cite[Theorem~1 and Corollary~2]{DKT} proved that for every triple
as in Theorem~\ref{thm:scalar} there is an $\eta>0$ depending only
on the triple such that, for Schwartz functions and $0<\eps<L$,
\[
 |\Lambda_{\eps,L}(H,F,G)|
 \lesssim_{s_0,s_1,s_2}
 \bigl(\log(L/\eps)\bigr)^{1-\eta}
 \|H\|_{s_0}\|F\|_{s_1}\|G\|_{s_2}.
\]
At $(2,4,4)$ and its permutations one may take $\eta=1/2$.
Theorem~\ref{thm:scalar} removes the dependence on $L/\eps$
throughout this same open range for the triangular form.

\subsubsection*{Pointwise truncations}
At the symmetric point, the maximal estimate
$L^3\times L^3\to L^{3/2}$ was established in
\cite[Theorem~1.1]{O}, which in particular implies
the uniform trilinear estimate at $(3,3,3)$.
Theorem~\ref{thm:main} extends this maximal estimate
to independent exponents $2<p_1,p_2<\infty$.
Together with the symmetry of the triangular form,
this yields uniform trilinear bounds throughout
the open H\"older simplex. For the proof it is essential that the constant
remain uniform over all measurable choices of the two radii.
Indeed, even the maximum over a finite family requires a choice
of annulus that can change from point to point. We make this
choice on the testing set in Section~\ref{s:recover}, using the
estimate \eqref{testing} proved below for variable radii.

\subsubsection*{Consequences for other singular integrals}
In the classification of trilinear singular Brascamp--Lieb forms,
Becker, Durcik and Lin \cite[Conjecture~1 and Section~1.5.5]{BDL}
ask for boundedness throughout the open H\"older simplex for a
class of data that includes the triangular Hilbert transform.
Theorem~\ref{thm:scalar} gives this range for the particular form
\eqref{simplex} with the Hilbert kernel. The conjecture also
concerns other linear maps and general Calder\'on--Zygmund kernels.

For odd homogeneous kernels there is a direct way to pass from
\eqref{def:T} to a family of such estimates. In polar coordinates
each direction gives two translations along a line parameter, and
the bound for that pair must be uniform as the directions of the
translations become parallel. Following the method of rotations in
\cite[Appendix~B.2]{KTZ} (see also \cite[Section~1.6]{BDL}), we
show in Section~\ref{s:rotations} that the fixed-radius and maximal
inequalities pass to arbitrary pairs of linear maps in every
dimension $d\ge2$, each in its respective exponent range. The
angular part of the kernel need only be integrable.

\subsection{How the tree estimate leads to the maximal bound}
The difficulty in Theorem~\ref{thm:main} is that two points of the
plane may select different annuli. To estimate a finite maximum
on a set $E$, choose the annulus separately on each cell of a fine
partition of $E$. In the triangular form this choice affects only
the factor $H(a,b)$: at scale $\sqrt s$ we retain exactly the cells
whose annuli contain that scale. This gives the truncated test
$H_s$ in \eqref{mask}. All dependence on the two radii now lies in
a single function.

A tree groups squares on which the density of $E$ and the two
local $L^q$ averages have prescribed upper bounds. With the averages
normalized to be at most one, Proposition~\ref{p:tree} bounds the
contribution of a tree with root $R$ and density bound $\delta$ by
\[
 C_q |R|\,\delta^{1-1/q}\bigl(1+\log(1/\delta)\bigr).
\]
The constant is independent of the number of scales and of the
number of distinct radii.

The two ends of the maximal square impose different requirements
on a local estimate. As one of $p_1,p_2$ decreases to two, the
exponent $q$ of the local averages must lie between two and
$\min(p_1,p_2)$ and so may be less than three. When both exponents
are large, testing on a fraction $\delta$ of a square requires a
density power greater than $1-1/p$, which approaches one.
Proposition~\ref{p:tree} meets both requirements: for every $q>2$
it gives a gain of $\delta^{1-1/q}$ up to a logarithmic factor.
The choice $\max(2,p)<q<\min(p_1,p_2)$ then leaves room to absorb
this factor; see Section~\ref{s:route}.

\subsubsection*{Controlling the mixed trace}
The cyclic matrices, differentiation in the Gaussian masses and
linearization through the testing function are adapted from
\cite[Sections~2--6]{O}. We give the arguments for these steps
below, without assuming an estimate at the symmetric point.
The cubic growth of the earlier energy poses a difficulty when only
$L^q$ averages with $2<q<3$ are available.

To illustrate the growth restriction, let $E_\varepsilon$ occupy
area $\varepsilon$ in a unit square and put
$f_\varepsilon=\varepsilon^{-1/q}\ind_{E_\varepsilon}$. For $2<q<3$,
\[
 \|f_\varepsilon\|_q=1,\qquad
 \int |f_\varepsilon|^3=\varepsilon^{1-3/q}\longrightarrow\infty,
 \qquad
 \int |f_\varepsilon|^2\log(1+|f_\varepsilon|)
 =\varepsilon^{1-2/q}\log(1+\varepsilon^{-1/q})
 \longrightarrow0 .
\]
This scalar example motivates the growth condition; it does not
identify a moment of a kernel with a moment of its singular values.
For the matrices we use $\tr\Phi(Z^*Z)$, where
$\Phi'(x)=2\log(1+\sqrt x)$. A singular value $t$ contributes
\[
 \Phi(t^2)=4\int_0^t v\log(1+v)\,dv
 \asymp t^2\log(1+t).
\]
Thus the energy retains cubic growth at zero. For large singular
values its sum is bounded by twice the squared Hilbert--Schmidt norm
times $\log(1+\|Z\|_{\op})$. In the example following
\eqref{eq:energy-size}, a single normalized edge has rank one.
Its energy grows logarithmically in $1/\rho$, whereas a cubic
energy would grow like $1/\rho$.

Growth alone does not explain the choice of $\Phi$. The positive
resolvent representation of $\Phi'$ in Lemma~\ref{l:phi} gives
the comparison \eqref{eq:cost-monotone} for the second differential.
It allows us both to separate the blocks of a Gram matrix in
Lemma~\ref{l:trace} and to change one Gaussian variance in
\eqref{eq:mass-transfer} without diagonalizing two matrices in a
common basis.

The weaker growth at infinity has a consequence for the mixed trace:
two products in \eqref{eq:mixed-trace} involve the testing matrix
without a spectral weight. To estimate them we average resolvents
at several scales. The relevant second derivative is a square and
can vanish at an individual scale. Interpolating the vector inside
the square and bounding the remainder by an edge energy gives
\eqref{eq:resolvent-lower}.

\subsubsection*{Localizing without losing the density gain}
Proposition~\ref{p:local} estimates one odd integral with the
kernels held fixed. Summing a separate energy bound on each square
would cost the area of the root once per generation. We instead
integrate by parts on a finite tree, so that neighbouring squares
contribute only the \emph{difference} of their energies. The difficulty
is that even the supports of the two matrices can differ.

We classify the rows and columns of the test separately, keeping
each class unchanged between two density thresholds. This limits
how often a point changes class. Lemmas~\ref{l:change}
and~\ref{l:delete} bound the cost of each change. For fixed row
and column levels the identity \eqref{eq:finite-identity} accounts
also for jumps at the truncation radii and for the boundary of
the tree. The resulting estimate (Proposition~\ref{p:pair}) is
independent of the number of generations. Summing over the two
levels gives the required power of $\delta$ in Section~\ref{s:sum}.

The constants relevant to Theorem~\ref{thm:quant} occur in the tree
estimate \eqref{tree}, the stopping argument \eqref{finite-test}
and the passage to the norm in \eqref{smooth-strong}.
Appendix~\ref{s:example} addresses the sharpness of the sampling
rule in \eqref{eq:resolvent-lower}, independently of the proof of
the three theorems.

\part{Reduction of Theorem A to a single tree}\label{part:reduction}

\section{From testing with variable radii to the maximal bound}\label{s:pre}

We first isolate the estimate that must be uniform in the choice of
annuli. Proposition~\ref{p:testing} below is the only assertion
we assume in this section. We deduce the maximal inequality
\eqref{main} from it, then reduce the proposition to a bound on
one finite tree in Section~\ref{s:trees}.

The idea behind the testing inequality is to estimate
the integral of a finite maximal truncation over a
measurable set $E$. By selecting a truncation at each
point and absorbing its phase into an auxiliary function
$H$ satisfying $|H|\leq\mathbf 1_E$, we are led to a
trilinear expression with two variable truncation radii.
We refer to $E$ as the testing set and to $H$ as the
testing function. In the scale decomposition below,
both truncation radii are incorporated into the single
factor $H_s$ defined in \eqref{mask}, while the other
two factors remain independent of the truncation.
The resulting estimate retains the local density of $E$,
which will be essential in recovering the strong-type
bound by rearrangement.

We use Lebesgue measure unless another measure is indicated.
All rectangles, including squares, have sides parallel to the axes, $AQ$ denotes the concentric
dilate by $A$, and $\avg{v}{Q}=|Q|^{-1}\int_Q v$. Constants implicit in
$\lesssim$ are absolute unless a dependence is indicated. They may depend
on the two fixed smooth functions used below. The letters $C,c$ in estimates
denote positive constants whose values may change.

\subsection{Maximal functions and rearrangements}
For the maximal theorem and the comparison of centred and
uncentred averages see \cite[Sections~1.3--1.4, Theorem~2]{Br};
for the Hardy--Littlewood inequality see \cite[Lemma~1.6]{Bu}.
We include proofs to track the constants and the change of measure on a line.

\begin{lemma}\label{l:max}
For $d=1,2$ put $Mv(x)=\sup_{P\ni x}\avg{|v|}{P}$, with all bounded
intervals or squares of positive measure allowed. Then $\|Mv\|_\infty\le
\|v\|_\infty$, and for $\lambda>0$,
\[
 |\{Mv>\lambda\}|\le 3^d\lambda^{-1}\|v\|_1 .
\]
For $1<a<\infty$,
$\|Mv\|_a\le 2(3^d a/(a-1))^{1/a}\|v\|_a$.
The one-dimensional bounds hold with the same constants for averages
and norms formed with $d\nu=w(x)\,dx$, if $1\le w\le B<\infty$ almost
everywhere, independently of $B$.
\end{lemma}
\begin{proof}
Slightly enlarge witnesses to a strict inequality, so their interiors
cover the level set. For a compact subset take a finite subcover. Select
disjoint cubes in decreasing order of side, discarding those meeting a
selected cube. The triples of the selected cubes cover the compact set.
Sum the measures and use inner regularity. The $L^\infty$ assertion is
immediate. Since the part where $|v|\le\lambda/2$ contributes at most
$\lambda/2$, integration of the weak estimate for the remaining part
gives
\[
 \|Mv\|_a^a\le 2\cdot3^d a\int |v(x)|
 \int_0^{2|v(x)|}\lambda^{a-2}\dd\lambda\dd x.
\]
In the weighted case $x\mapsto\int_0^x w(t)\,dt$ is an increasing
bijection onto $\R$ carrying $\nu$ to Lebesgue measure and intervals
to intervals.
\end{proof}

\begin{lemma}\label{l:rearr}
For a nonnegative measurable $u$ on $\R^d$, let
$u^*(t)=\inf\{\lambda\ge0:|\{u>\lambda\}|\le t\}$ for $t>0$.
For $u,v\ge0$, $b>0$ and $0<a<\infty$,
\[
 \int uv\le\int_0^\infty u^*(t)v^*(t)\,dt,\qquad
 \sup_{|E|=b}\int_Eu=\int_0^b u^*(t)\,dt,\qquad
 \int u^a=\int_0^\infty (u^*)^a .
\]
The equalities and inequality hold also for extended nonnegative integrals.
\end{lemma}
\begin{proof}
The superlevel sets of $u^*$ are initial intervals of the same measure
as those of $u$, up to endpoints. This proves the last equality by
integration in the level variable. Intersecting two superlevel sets gives
measure at most the smaller of their measures, with equality for initial
intervals. Integrate over the two levels. For a simple function of finite
support the second equality follows by taking the highest values first,
splitting a level set if necessary by nonatomicity. Approximate from below
by such functions and use the formula
$\int_0^b u^*=\int_0^\infty\min(b,|\{u>t\}|)\,dt$.
\end{proof}

We also use the following elementary form of Schur's estimate.
If a kernel $K$ between two measure spaces has absolute row and column
integrals at most $A$ and $B$, respectively, its $L^2$ operator norm is at
most $\sqrt{AB}$. Indeed, $|Kv(x)|^2\le A\int |K(x,y)||v(y)|^2\,d\mu(y)$,
and integration in $x$ gives the claim.

\subsection{The testing inequality for variable radii}
The Gaussian integral below has two useful features. Integrating
in its three centres gives a smooth version of the Hilbert kernel
after summation over scales, as shown in \eqref{eq:centre-kernel}
and \eqref{smoothpair}. Before this integration, the three odd
factors allow us to estimate the contribution of a single square.
For variance $v>0$ write $\gamma_v(x)=(2\pi v)^{-1/2}e^{-x^2/(2v)}$.
The three centres are $\bz=(z_0,z_1,z_2)$, corresponding to $a,b,c$ in
\eqref{simplex}. We use $s>0$ for the square of the spatial scale and
$D=z_0+z_1+z_2$ for the coordinate normal to the singular plane. Set
\begin{equation}\label{wind}
 k_s(x)=\frac{x}{\sqrt s}\gamma_s(x)=-\sqrt s\,\gamma_s'(x),
 \qquad w_\iota=\gamma_{\kappa_\iota s}(D),\qquad
 (\kappa_0,\kappa_1)=(1/10,1/5).
\end{equation}
The narrower weight $w_0$ occurs in the testing inequality; the wider
weight $w_1$ will absorb polynomial factors in $|D|/\sqrt s$.
The index $\iota$ always takes the values $0,1$. Define
\begin{equation}\label{odd}
 \Q_s(H,F,G)(\bz)=\iiint H(a,b)F(b,c)G(c,a)
 k_s(a-z_0)k_s(b-z_1)k_s(c-z_2)\dd a\dd b\dd c .
\end{equation}
Here a rectangular step function is constant on the cells of a finite
partition by lines parallel to the axes, up to null sets. We first take
$F,G,H$ compactly supported rectangular step functions
in their indicated pairs of variables. Let $|H|\le\ind_E$ with $E$ a
finite union of bounded rectangles. Take positive, finitely valued
rectangular step functions $\eps(a,b)<L(a,b)$, extended by constants
outside a bounded rectangle. Define
\begin{equation}\label{mask}
 H_s(a,b)=H(a,b)\ind_{\{\eps(a,b)^2<s<L(a,b)^2\}} .
\end{equation}
Here and below $\iint$ with differentials $d\bz\,ds$ or $d\bz\,ds/s$
ranges over $\R^3\times(0,\infty)$. Recall from \eqref{coord} that
$f(a,b)=F(b,-a-b)$ and $g(a,b)=G(-a-b,a)$. With $M$ the maximal
operator of Lemma~\ref{l:max}, write $M_q f=(M(|f|^q))^{1/q}$.

\begin{proposition}[Testing with variable radii]\label{p:testing}
For the step functions above, $q>2$ and $0<\theta<1-1/q$,
\begin{equation}\label{testing}
 \iint w_0|\Q_s(H_s,F,G)|\dd\bz\,\frac{ds}{s}
 \le \frac{C_q}{1-1/q-\theta}
      \int_{\R^2}(M\ind_E)^\theta M_q f\, M_q g .
\end{equation}
The constant $C_q$ is independent of the partitions and of the number
and values of the radii. For $q\ge3$ one may take $C_q\lesssim q^3$.
\end{proposition}
We allow the right-hand side to be infinite. For nonzero $f,g$ as
above and $|E|>0$, it is finite exactly when $\theta+2/q>1$; see the
discussion following \eqref{finite-test}. The exponents used to deduce
Theorem~\ref{thm:main} always satisfy this condition.

\subsection{A finite maximum of smooth truncations}\label{s:recover}
Assume Proposition~\ref{p:testing}. We first show how the two radii
in \eqref{mask} select the truncation that maximizes a local average.
Recall from \eqref{wind} that $k_s=-\sqrt s\,\gamma_s'$ and
$w_0=\gamma_{\kappa_0s}(z_0+z_1+z_2)$ with $\kappa_0=1/10$.
Integrating the three factors $k_s$ of \eqref{odd} against $w_0$
in the centres gives the following convolution at $t=a+b+c$:
\begin{equation}\label{eq:centre-kernel}
 (k_s*k_s*k_s*\gamma_{\kappa_0s})(t)
 =-s^{3/2}\gamma'''_{(3+\kappa_0)s}(t)=s^{-1/2}\Psi(t/\sqrt s),
 \qquad \Psi=-\gamma'''_{3+\kappa_0}.
\end{equation}
Indeed completing the square gives $\gamma_v*\gamma_w=\gamma_{v+w}$
and the three derivatives commute with convolution.
Integrating over the scales in \eqref{mask} gives a smooth kernel
and the corresponding truncation:
\begin{equation}\label{smoothpair}
\begin{aligned}
 I_{\eps,L}(t)&=\int_{\eps^2}^{L^2}s^{-1/2}\Psi(t/\sqrt s)\,\frac{ds}s,\\
 Y_{\eps,L}(a,b)&=\int F(b,c)G(c,a)I_{\eps,L}(a+b+c)\dd c .
\end{aligned}
\end{equation}
For a nonempty finite family $\mathcal R$ of pairs $0<\eps<L$,
let $Y=\max_{(\eps,L)\in\mathcal R}|Y_{\eps,L}|$. For step
functions $F,G$ and every finite union $E$ of bounded rectangles,
\begin{equation}\label{eq:smooth-testing}
 \int_E Y\le \frac{C_q}{1-1/q-\theta}
           \int_{\R^2}(M\ind_E)^\theta \mathfrak m_q,\qquad
 \mathfrak m_q=M_q f\,M_q g .
\end{equation}
To see this, partition $E$ into rectangles of diameter tending to zero,
and denote averaging on the cells by $\mathbb E_n$. In each cell
choose a pair maximizing $|\mathbb E_n Y_{\eps,L}|$, and use the
conjugate phase of this average as $H$, with zero at a zero average.
Set $H=0$ outside $E$ and extend the radii by constants. By
\eqref{mask} and \eqref{eq:centre-kernel},
\[
 \int_E\max_{\mathcal R}|\mathbb E_n Y_{\eps,L}|
 =\iint w_0\Q_s(H_s,F,G)\dd\bz\,\frac{ds}s .
\]
Fubini applies absolutely since the scales lie in a compact subinterval
of $(0,\infty)$ and the functions are bounded with bounded support.
The triangle inequality and \eqref{testing} now bound this
quantity by the right-hand side of \eqref{eq:smooth-testing}.
The difference of the two maxima is bounded in $L^1(E)$ by the sum
over $\mathcal R$ of $\|\mathbb E_nY_{\eps,L}-Y_{\eps,L}\|_{L^1(E)}$,
which tends to zero by approximation by continuous functions and
contractivity of averaging. This proves \eqref{eq:smooth-testing}.

\subsection{From testing on sets to the strong bound}
For the exponents of Theorem~\ref{thm:main} choose
\begin{equation}\label{eq:exponent-choice}
 \max(2,p)<q<\min(p_1,p_2),\qquad 1-1/p<\theta<1-1/q .
\end{equation}
This is possible since $p<\min(p_1,p_2)$. Recall that
$\mathfrak m_q=M_q f\,M_q g$ in \eqref{eq:smooth-testing}, where $M_q f=(M(|f|^q))^{1/q}$.
Lemma~\ref{l:max} at $p_i/q$ and H\"older's inequality give
$\|\mathfrak m_q\|_p\lesssim_{p_1,p_2,q}\|F_1\|_{p_1}\|F_2\|_{p_2}$.
Write $p'=p/(p-1)$. As $\theta p'>1$, we may extend \eqref{eq:smooth-testing}
to any measurable $E$ of finite measure. Indeed choose finite unions
$E'$ of rectangles with $|E\triangle E'|\to0$ by regularity, passing
to a subsequence for almost everywhere convergence. On the left use
Fatou's lemma. On the right use subadditivity of $x^\theta$ and
\[
 \|M\ind_{E\triangle E'}\|_{\theta p'}^\theta\|\mathfrak m_q\|_p
 \lesssim_{p,\theta}|E\triangle E'|^{1/p'}\|\mathfrak m_q\|_p .
\]

This approximation contributes no factor to the limiting inequality.
By Lemma~\ref{l:max}, for $|E|=v>0$ one has
$(M\ind_E)^*(t)\le\min(1,9v/t)$. Take the supremum over such $E$
in \eqref{eq:smooth-testing} and apply Lemma~\ref{l:rearr}.
Using $t=vu$ and $9^\theta\le9$ gives
\begin{equation}\label{eq:rearranged}
\begin{aligned}
 Y^*(v)&\le\frac1v\int_0^vY^*(t)\dd t\\
 &\le\frac{C_q}{1-1/q-\theta}
 \left(\int_0^1 \mathfrak m_q^*(vu)\dd u+
             9^\theta\int_1^\infty u^{-\theta}\mathfrak m_q^*(vu)\dd u\right).
\end{aligned}
\end{equation}
Since $\|\mathfrak m_q^*(\cdot\,u)\|_{L^p(0,\infty)}=u^{-1/p}\|\mathfrak m_q\|_p$, Minkowski's
inequality applied to \eqref{eq:rearranged} gives
\begin{equation}\label{smooth-strong}
 \|Y\|_p\le \frac{C_q}{1-1/q-\theta}
 \left(\frac{p}{p-1}+\frac1{\theta+1/p-1}\right)\|\mathfrak m_q\|_p .
\end{equation}
The two terms are the integrals of $u^{-1/p}$ on $(0,1)$ and
$u^{-\theta-1/p}$ on $(1,\infty)$, respectively. We enlarged $C_q$
by at most a factor of nine, so it is independent of $\theta$ and
$\mathcal R$ and still satisfies $C_q\lesssim q^3$ for $q\ge3$.

\subsection{Passage to hard truncations}
\begin{proof}[Proof of Theorem~\ref{thm:main} assuming Proposition~\ref{p:testing}]
Keep the family $\mathcal R$ of smooth truncations \eqref{smoothpair}
finite. Approximate $F,G$ by rectangular step
functions in the two planes $(b,c)$ and $(c,a)$, respectively. The
area identities in \eqref{coord} preserve convergence in the original
norms. For each pair of radii the kernel $I_{\eps,L}$ is integrable
by \eqref{eq:centre-kernel}. After returning to $(x,y)$ the norm of the bilinear
map into $L^p$ is bounded by $\|I_{\eps,L}\|_1$ by Minkowski and
H\"older. Thus the maximum converges in $L^p$ since its difference is
bounded by the finite sum of the absolute differences. This proves the
smooth bound for general $F_1,F_2$ with a constant uniform in $\mathcal R$.
In passing to the limit here one can first bound $\|\mathfrak m_q\|_p$ by the
product of norms as above, so no pointwise limit of maximal functions
is required.

To compare \eqref{smoothpair} with \eqref{def:T}, recall that
$\Psi=-\gamma'''_{3+\kappa_0}$ in \eqref{eq:centre-kernel}. For $v\ge0$ put
$\Psi_1(v)=2\int_0^v\Psi(y)\dd y$ and
$c_{\rm ker}=2\gamma''_{3+\kappa_0}(0)\ne0$. Oddness and the
substitution $v=|t|/\sqrt s$ give, for $t\ne0$,
\begin{equation}\label{hard-error}
\begin{aligned}
 I_{\eps,L}(t)&=\frac{\Psi_1(|t|/\eps)-\Psi_1(|t|/L)}t,\\
 E_\lambda(t)&=\frac{\Psi_1(|t|/\lambda)-c_{\rm ker}\ind_{\{|t|>\lambda\}}}t,\\
 |E_\lambda(t)|&\lesssim\lambda^{-1}(1+|t|/\lambda)^{-2}.
\end{aligned}
\end{equation}
Here $\Psi_1(v)=O(v^2)$ near zero and
$\Psi_1(v)-c_{\rm ker}=-2\gamma''_{3+\kappa_0}(v)$.
Thus almost everywhere $I_{\eps,L}$ is $c_{\rm ker}$ times the hard
kernel plus $E_\eps-E_L$. Uniformly in $\lambda$ the corresponding
error integral in the original variables is bounded by
\[
 C\big(M_x(|F_1|^2)\, M_y(|F_2|^2)\big)^{1/2},
\]
where $M_x,M_y$ act in the indicated coordinates. Use Cauchy--Schwarz
with the positive bound in \eqref{hard-error}. For each squared function the
central interval costs at most a constant times its maximal function,
and the annulus $2^j\lambda<|t|\le2^{j+1}\lambda$ costs $O(2^{-j})$
times that function. Lemma~\ref{l:max} on lines at $p_i/2>1$,
Fubini and H\"older give the required $L^p$ estimate for these errors.

Take increasing finite families exhausting all pairs of positive
rational radii. Monotone convergence gives \eqref{main} with the
supremum restricted to these pairs. On each annulus
$1/n<|t|<n$, $n\ge2$, the integral with absolute values has finite
$L^p$ norm by Minkowski and H\"older. On a common set of full measure
all these absolute integrals are finite. Absolute continuity of the
integral gives continuity in both radii there, proving the assertion
for every pair and measurability of the full supremum.
\end{proof}

\section{From a single tree to the testing inequality}\label{s:trees}

The integral in \eqref{testing} extends over all centres and scales.
We partition the first two centres and the scale by dyadic squares.
A stopping argument will group the squares into trees on which the
three averages on the right of \eqref{testing} can be treated as
constants. The only estimate needed on each tree is
Proposition~\ref{p:tree}.

\subsection{Localizing the integral to a tree}
Let $\D$ be the standard half-open dyadic squares in $\R^2$. Choose
nonnegative $\varphi,\psi\in C_c^\infty(\R)$, each with integer translates
summing to one. Such a function is obtained by dividing a bump positive
on $[-1,1]$ by the sum of its integer translates. For
$Q=I\times J=2^j([m_0,m_0+1)\times[m_1,m_1+1))$, put $\ell_Q=2^j$ and
\begin{equation}\label{chi}
 \chi_Q=\varphi(2^{-j}z_0-m_0)\varphi(2^{-j}z_1-m_1)
              \psi(\log_4 s-j).
\end{equation}
Then $\sum_{Q\in\D}\chi_Q=1$. We write $Q\sim Q'$ when
$\supp\chi_Q\cap\supp\chi_{Q'}\ne\varnothing$. Choose a fixed $C>1$
and $0<c_1<c_2$ so that
\begin{equation}\label{box}
 \supp\chi_Q\subset\B_Q
 :=\{(\bz,s):(z_0,z_1)\in\operatorname{int}(CQ),\
                    c_1\ell_Q^2<s<c_2\ell_Q^2\}.
\end{equation}
There is no restriction on $z_2$. Each square has boundedly many
neighbours, with comparable sides and distance $O(\ell_Q)$. A spatial
derivative of order $j'=1,2$ costs $O(\ell_Q^{-j'})$ and an $s$ derivative
costs $O(\ell_Q^{-2})$, directly by \eqref{chi}.

A finite tree $\T$ is a finite set of dyadic squares with a largest member
$R=I_R\times J_R$, containing every ancestor of each member up to $R$.
The following statement will be proved in Section~\ref{s:sum}.
\begin{proposition}[The tree estimate]\label{p:tree}
Suppose $2<q<\infty$ and $\delta=2^{-K}$, $K\in\Z_{\ge0}$. Assume for
each $Q\in\T$ and every square $P\supseteq Q$, dyadic or otherwise,
\begin{equation}\label{average}
 \avg{\ind_E}{P}\le\delta,\qquad
 \avg{|f|^q}{P}\le1,\qquad \avg{|g|^q}{P}\le1.
\end{equation}
Then
\begin{equation}\label{tree}
 \sum_{Q\in\T}\iint\chi_Q w_0|\Q_s(H_s,F,G)|\dd\bz\,\frac{ds}{s}
 \lesssim_q |R|\,\delta^{1-1/q}(1+K).
\end{equation}
For $q\ge3$ the implicit constant can be taken to be $Cq^3$.
\end{proposition}
The requirement on all containing squares controls the Gaussian tails.

\smallskip\noindent\emph{Sharpness of the density power.}
Take $\T=\{R\}$, $R=I^2$ with $I=[0,1)$, and put
$I_\delta=[0,\delta)$. Let
\[
 E=I_\delta\times I,\quad H=\ind_E,\quad
 F(b,c)=\ind_I(b)\ind_I(c),\quad
 G(c,a)=\delta^{-1/q}\ind_I(c)\ind_{I_\delta}(a).
\]
By \eqref{coord}, $\int |f|^q=\int |g|^q=1$. Since $|E|=\delta$
and every square containing $R$ has area at least one,
\eqref{average} holds. Take constant radii with
$\eps^2<c_1<c_2<L^2$ in \eqref{box}. On $\supp\chi_R$,
\[
 \delta^{-(1-1/q)}\Q_s(H_s,F,G)(\bz)
 =\left(\frac1\delta\int_{I_\delta} k_s(a-z_0)\dd a\right)
   \prod_{j=1}^2\int_I k_s(x-z_j)\dd x .
\]
Choose a compact box of positive volume in $\{\chi_R>0\}$ on which
$z_0\ne0$ and $z_1,z_2\ne1/2$. The first factor converges uniformly
there to $k_s(-z_0)\ne0$. Each remaining factor equals
$\sqrt s\,(\gamma_s(-z_j)-\gamma_s(1-z_j))$ and never vanishes
there. Since $\chi_R w_0$ is bounded below on the box, the left
side of \eqref{tree} is at least $c\delta^{1-1/q}$ for all small
dyadic $\delta$. Thus the power cannot be increased, even with
the factor $1+K$. Whether this logarithmic factor is necessary
remains open.

\subsection{Why the power of the density matters}\label{s:route}
Suppose first that the right-hand side of \eqref{tree} were
$C_q|R|\delta^\gamma(1+K)$ for some $\gamma>0$.
The stopping construction below would give
\eqref{testing} for every $0<\theta<\gamma$, since
\[
 \delta^\gamma(1+K)
 =\delta^\theta(1+K)2^{-K(\gamma-\theta)}
 \lesssim \frac{\delta^\theta}{\gamma-\theta}
 \quad (0<\gamma-\theta\le1).
\]
In passing from testing to a strong bound, the rearrangement of
$(M\ind_E)^\theta$ gives the integral
$\int_1^\infty u^{-\theta-1/p}\,du$ in \eqref{smooth-strong}.
Thus we need $\theta>1-1/p$. The two maximal functions $M_q$
also require $q<p_1,p_2$. With $\gamma=1-1/q$ the conditions become
\[
 \max(2,p)<q<\min(p_1,p_2),\qquad
 1-1/p<\theta<1-1/q .
\]
Both intervals are nonempty for every pair in Theorem~\ref{thm:main}:
$p$ is strictly smaller than either $p_i$. In particular, a density
power bounded away from one would restrict the attainable values of
$p$ in this argument.

\subsection{Stopping squares and the proof of the testing inequality}\label{s:stopping}
\begin{proof}[Proof of Proposition~\ref{p:testing} assuming Proposition~\ref{p:tree}]
Let $\mathcal G$ consist of finitely many disjoint
dyadic roots of a common size and all their descendants down to a
fixed finite depth. The averages in \eqref{average} are over
\emph{all} squares containing the given square. Accordingly put
\begin{equation}\label{upperavg}
 S_Q(v)=\sup_{P\supseteq Q}\avg{|v|}{P}
 \qquad (P\text{ need not be dyadic}).
\end{equation}
We can disregard the trivial case
when one of $\ind_E,|f|^q,|g|^q$ vanishes almost everywhere. Fix a large
absolute $A_*>4$. Under each root $R$ select the maximal strict dyadic
subsquares $Q$ in $\mathcal{G}$ for which
\[
 S_Q(v)>A_* S_R(v)\quad
 \text{for some }v\in\{\ind_E,|f|^q,|g|^q\}.
\]
The remaining squares, after removing the selected squares and all
their descendants, form one tree. Recurse at each selected square.

Any witness $P$ to this strict inequality has side less than $\ell_R$:
otherwise an axis-parallel square covering $P\cup R$ has area at most
$4|P|$, a contradiction. Hence $P\subseteq 3R$. Lemma~\ref{l:max}
applied to $v\ind_{3R}$ bounds the total area of the immediate stopping
squares by $CA_*^{-1}|R|\le|R|/2$. For each resulting tree let $G_\T$
be its root minus the immediate stopping squares. Then
\[
 \mathcal{G}=\bigsqcup_{\T\in\F}\T,\qquad
 |G_\T|\ge|R_\T|/2,\qquad \sum_{\T\in\F}\ind_{G_\T}\le1
 \quad\text{almost everywhere}.
\]
For $R=R_\T$ take
\begin{equation}\label{rootconstants}
 a_\T=(A_*S_R(|f|^q))^{1/q},\qquad
 b_\T=(A_*S_R(|g|^q))^{1/q}.
\end{equation}
Choose $\delta_\T=2^{-K_\T}$ by rounding $\min(1,A_*S_R(\ind_E))$
up to the next dyadic power, with equality allowed.
By \eqref{upperavg}, these choices give \eqref{average} on every
containing square with $f/a_\T,g/b_\T$ in place of $f,g$.

For $\theta$ in \eqref{testing} the gap $1-1/q-\theta$ is positive.
Using $(1+K)2^{-(1-1/q-\theta)K}\lesssim(1-1/q-\theta)^{-1}$
and $\delta_\T\le2A_*S_R(\ind_E)$, we have
\[
 \delta_\T^{1-1/q}(1+K_\T)
 \lesssim\frac{S_R(\ind_E)^\theta}{1-1/q-\theta}.
\]
For $x\in G_\T$ one has $Mv(x)\ge S_R(v)$ for each of the three
functions. Apply Proposition~\ref{p:tree} to each tree with
$F/a_\T,G/b_\T$, restore the factor $a_\T b_\T$, and sum over
the disjoint sets of square labels. Since
$|R_\T|\le2|G_\T|$, the choices \eqref{rootconstants} yield
\begin{equation}\label{finite-test}
\begin{aligned}
 \sum_{Q\in\mathcal{G}}\iint\chi_Qw_0|\Q_s(H_s,F,G)|\dd\bz\,\frac{ds}s
 &\le\frac{C_q}{1-1/q-\theta}\sum_{\T\in\F}
 \int_{G_\T}(M\ind_E)^\theta M_q f\,M_q g\\
 &\le\frac{C_q}{1-1/q-\theta}\int_{\R^2}(M\ind_E)^\theta M_q f\,M_q g .
\end{aligned}
\end{equation}
Here $C_q$ depends only on $q$, with $C_q\lesssim q^3$ for $q\ge3$.
For the present bounded, compactly supported data, assume $f,g$
are nonzero and $|E|>0$. Each of $M\ind_E$, $M(|f|^q)$ and
$M(|g|^q)$ is comparable to $|x|^{-2}$ at infinity, with constants
depending on the data: any square through $x$ meeting the support
has side at least $c|x|$, and one of side $C|x|$ contains the support.
Thus the integrand decays like $|x|^{-2(\theta+2/q)}$ and its integral
is finite precisely when $\theta+2/q>1$.
In \eqref{eq:exponent-choice} we have $2/q>1/p$ and
$\theta>1-1/p$, so the integral is finite.

Finally let $\mathcal{G}_n$ consist of all dyadic squares of side in
$[2^{-n},2^n]$ contained in $[-2^n,2^n)^2$. For each $n$ the
tree estimate is applied only to finite trees. The stopping
trees can change with $n$, but
\[
 \left(\sum_{Q\in\mathcal{G}_n}\chi_Q\right)w_0|\Q_s(H_s,F,G)|
 \uparrow w_0|\Q_s(H_s,F,G)|.
\]
Monotone convergence of this quantity against $d\bz\,ds/s$ proves
\eqref{testing}.
\end{proof}

\subsection{What remains to be proved on a tree}\label{s:treeplan}
The proof of Theorem~\ref{thm:main} now reduces to
\eqref{tree}. The estimate has to give the prescribed density
power and at the same time allow arbitrarily many generations.
We describe how the two requirements are met.

\smallskip\noindent\emph{Cancellation at one centre and scale.}
Fix a tree with the normalization \eqref{average}. For each square,
split the test into row and column classes indexed by
$r,u\in\{\delta,2\delta,\ldots,1\}$. The quantities
\[
 d=\min(\sqrt{ru},\sqrt\delta),\qquad
 \rho=d/\sqrt\delta,\qquad \beta=1/2-1/q
\]
are fixed for a given pair throughout the tree. The normalized
kernels are denoted by $U_Q,B_Q,C_Q$ in \eqref{eq:normalized}.
In Part~\ref{part:local}, the trace inequality \eqref{eq:mixed-trace}
controls the odd integral except for two mixed products. The
second variation of the sampled
resolvents controls their squares with coefficient
$c\rho^{2/q}/q^2$ in \eqref{eq:resolvent-lower}. Taking a square root explains
the factor $q\rho^{-1/q}$ in the local estimate \eqref{eq:local-odd}.
When $\rho=1$ the star quadratic forms already control both products.

\smallskip\noindent\emph{Summing over squares.}
In Part~\ref{part:tree}, integrating \eqref{eq:local-odd} by
parts replaces a sum over all squares by
energy differences across neighbouring squares, jumps at the
truncation radii, and a boundary contribution. The first variation
estimate \eqref{eq:energy-change} bounds changes of the test by $\delta^{-1}$
times an integral over the set where the test changes. The packing
of class changes and the count of endpoint events bound the sum of
these integrals by $C_q\delta|R|$. Deleting the remaining rows or
columns and estimating the boundary introduce at most the factor
$1+\log(1/\rho)$. Proposition~\ref{p:pair} therefore bounds the
contribution for this pair by
$C_q q\rho^{-1/q}(1+\log(1/\rho))|R|$, independently of the depth.

\smallskip\noindent\emph{Summing over the two levels.}
Restoring the original kernels multiplies this bound by
$C_*d(\delta^2/(ru))^\beta$; see \eqref{eq:reconstruct}.
The key identity is
\[
 d\left(\frac{\delta^2}{ru}\right)^\beta\rho^{-1/q}
 =\delta^{1-1/q}
 \begin{cases}
 (ru/\delta)^{1/(2q)},&ru<\delta,\\
 (ru/\delta)^{-\beta},&ru\ge\delta .
 \end{cases}
\]
The power on the critical line $ru=\delta$ is exactly the target
power. On either side the coefficients decay geometrically in
$|\log_2(ru/\delta)|$, even after multiplication by
$1+\log(1/\rho)$. At most $K+1$ pairs have the same product.
This gives \eqref{tree}; the precise sum is evaluated in
Section~\ref{s:sum}.

\par\medskip\noindent\begin{minipage}{\linewidth}
\noindent\textbf{Guide to notation.}\enspace
The last column gives the definitions. The tree root is denoted by
$R$; a subscripted $R_i$ is the star matrix at vertex $i$.

\begin{center}
\small
\renewcommand{\arraystretch}{1.14}
\begin{tabular}{@{}l@{\hspace{1.4em}}l@{\hspace{1.4em}}r@{}}
\multicolumn{3}{@{}l}{\emph{Coordinates and Gaussian weights}}\\
$F,G;\ f,g$ & Functions on the edges and on the testing plane & \eqref{coord}\\
$k_s,w_\iota,H_s$ & Odd kernel, normal weight and truncated test & \eqref{wind}, \eqref{mask}\\
$d\mu_i,\omega_i,L_i,\alpha^{(v)}$ & Gaussian measures, masses, derivatives and rates & \eqref{eq:masses}, \eqref{rates}\\
$\mathcal P_i^{\alpha,\iota},\mathcal H_l,\mathcal H_{jk}$ & Heat operator and derivatives in the masses & \eqref{eq:heat-op}--\eqref{eq:mass-chain}\\[3pt]
\multicolumn{3}{@{}l}{\emph{Matrices at a fixed centre and scale}}\\
$W_i,R_i,T_i,S_i$ & Scaled edge, star and the two Gram matrices & \eqref{eq:stars}\\
$e_i,e_i^{\mathrm{ed}};\ A_i,E_i$ & Energies and associated quadratic forms & \eqref{energies}, \eqref{eq:vertex-costs}\\
$X,Y;\ i,j,k$ & Edge pairs and their row and column vertices & \eqref{pairs}\\
$H_X,K_X,V$ & Insertions and costs at the three ends & \eqref{insertions}, \eqref{ends}\\
$P_t,Q_t,F_t,\en$ & Resolvents, samples and positive average & \eqref{eq:resolvents}--\eqref{eq:sampled}\\[3pt]
\multicolumn{3}{@{}l}{\emph{One tree and one pair of density levels}}\\
$\chi_Q,\B_Q$ & Cutoff and enlarged region for a square & \eqref{chi}, \eqref{box}\\
$\Pi_Q,\Pi'_Q;\ m_r,m_u$ & Active rows and columns and their size bounds & \eqref{classes}\\
$\mathcal J_r(a),N_{r,A}$ & Changes of row class and overlap count & \eqref{switchfamily}, \eqref{eq:overlap}\\
$d,\rho,\beta,\Lr$ & Normalizing factors fixed across the tree & \eqref{scales}\\
$U_Q,B_Q,C_Q$ & Normalized kernels on the three edges & \eqref{eq:normalized}\\
$D_Q,\Omega_Q$ & Growth in the normal and spatial directions & \eqref{normalgrowth}, \eqref{eq:spatial-weight}\\
$\rr_Z,\|Z\|_{\infty,2}$ & Row norm with the row mass removed & \eqref{rownorm}\\
$\D_0$ & Set of possible changes: neighbours or jumps & \eqref{fixedset}, \eqref{evtset}\\
$Z_r,Z'_u,Z_{r,u}$ & Slice estimates and their common majorant & \eqref{slice}, \eqref{eq:majorant}\\[3pt]
\multicolumn{3}{@{}l}{\emph{Summation and integration by parts}}\\
$c_\T(r,u),\Lambda_\T(r,u)$ & Reconstruction and dissipation coefficients & \eqref{coeff}\\
$\xi,\mathcal P_\xi,w_\xi$ & Variance, vertex and weight indices & \eqref{eq:heat-index}\\
$e_{\xi,Q},V_{\xi,Q}$ & Energy on a tree and its extension by zero & \eqref{eq:single-level}, \eqref{eq:zero-energy}\\
$\mathcal S_\Xi,\mathcal J_\Xi,\mathcal R_\Xi$ & Spatial differences, jumps and cutoff error & \eqref{space}--\eqref{rem}
\end{tabular}
\end{center}
\end{minipage}\par

\part{The local estimate: cancellation at one scale}\label{part:local}

\section{The triangular trace and the two mixed products}\label{s:phi}

The goal of this part is Proposition~\ref{p:local}. At fixed
$(\bz,s)$ we will write the odd integral \eqref{odd} as a trace,
with one matrix for each side of the triangle. The trace estimate
of Lemma~\ref{l:trace} separates the terms controlled by a single
energy from two products that require a second estimate. We first
construct the energy and prove the comparison that permits this
separation.

\subsection{The logarithmic energy and its second differential}

All Hilbert spaces in the matrix arguments are finite dimensional and
complex. Use $\langle X,Y\rangle=\tr(X^*Y)$, with norm $\|\cdot\|_{\HS}$;
$\|\cdot\|_{\op}$ is the operator norm. All differentials are real.
Define
\begin{equation}\label{eq:phi}
\begin{gathered}
 \Phi(x)=2(x-1)\log(1+\sqrt x)-x+2\sqrt x,\\
 \Phi'(x)=2\log(1+\sqrt x),\quad
 \Phi''(x)=\frac1{\sqrt x(1+\sqrt x)}\quad(x>0).
 \end{gathered}
\end{equation}
Then $\Phi(0)=\Phi'(0)=0$ and $0\le\Phi(x)\le x\Phi'(x)$.
The property we need in addition to these scalar bounds is a
comparison of second differentials in the order of positive
matrices. The integral representation below expresses $\Phi'$ as
a positive mixture of $x/(x+t)$. After differentiation this gives
a positive integral of squared norms in \eqref{eq:cost-integral};
the comparison then follows by contraction, even for matrices
that do not commute.
For $S\ge0$ and $J=J^*$ annihilating $\ker S$, define in a spectral basis
\begin{equation}\label{eq:divided-cost}
b_S(J)=\sum_{\lambda_a,\lambda_b>0}
 (\Phi')^{[1]}(\lambda_a,\lambda_b)|J_{ab}|^2,
\end{equation}
where the first divided difference is
$(\Phi'(x)-\Phi'(y))/(x-y)$ for $x\ne y$ and $\Phi''(x)$ for $x=y$.
Let $b_S(J_1,J_2)$ be its real polarization. An empty sum is zero.

\begin{lemma}\label{l:phi}
On the range of $S$, the first and second differentials of $\tr\Phi(S)$
in direction $J$ are $\tr(\Phi'(S)J)$ and $b_S(J)$.
If $0\le S\le cT$, $c\ge1$, and $J$ annihilates $\ker S$, then
\begin{equation}\label{eq:cost-monotone}
b_S(J)\ge c^{-1}b_T(J).
\end{equation}
For $x,y>0$ and $m=\max(\sqrt x,\sqrt y)$,
\begin{equation}\label{eq:divided-lower}
(\Phi')^{[1]}(x,y)\ge [m(1+m)]^{-1}.
\end{equation}
\end{lemma}
\begin{proof}
The identity
\[
 \Phi'(x)=\frac2\pi\int_0^\infty
 \frac{x}{x+t}\frac{\arctan\sqrt t}{t}\,dt
\]
follows by differentiating for $x>0$, integrating by parts and putting
$t=v^2$. The derivative is
$(2/\pi)\int_0^\infty[(1+v^2)(x+v^2)]^{-1}\,dv
=1/(\sqrt x(1+\sqrt x))$ by partial fractions and continuity at $x=1$.
Both sides vanish at zero by dominated convergence.
For polynomials the first differential formula follows by cyclicity.
For clarity, on a compact spectral interval rescaled to $[0,1]$, any
continuous function $f$ is uniformly approximated by the polynomials
$\sum_{k=0}^n f(k/n)\binom nk x^k(1-x)^{n-k}$. Indeed the weights
sum to one and the weighted mean of $(k/n-x)^2$ is $x(1-x)/n$ by
the binomial formula. The mass outside $|k/n-x|<a$ is therefore at
most $1/(4na^2)$; use uniform continuity inside and then let $a\downarrow0$.
Apply this to $\Phi'$ and integrate the polynomials, matching $\Phi$
at the left endpoint. Passing to the limit in the integral of the
trace differential along a line segment proves the first formula for
$\Phi$. Differentiating the integral for $\Phi'$ on the positive spectral
subspace now gives
\begin{equation}\label{eq:cost-integral}
b_S(J)=\frac2\pi\int_0^\infty\arctan\sqrt t\,
 \|(S+tI)^{-1/2}J(S+tI)^{-1/2}\|_{\mathrm{HS}}^2dt .
\end{equation}
Indeed the derivative of $I-t(S+tI)^{-1}$ is
$t(S+tI)^{-1}J(S+tI)^{-1}$. On this subspace a positive lower bound on
the spectrum in a neighbourhood gives an integrable bound at zero; at
infinity the differentiated integrand is $O(t^{-2})$. Evaluation in the
spectral basis gives \eqref{eq:divided-cost} also for repeated eigenvalues.

For $S\le T$, the matrix $(T+tI)^{-1/2}(S+tI)^{1/2}$ is a contraction,
as seen by multiplying it by its adjoint. Conjugating the sandwiched
matrix in \eqref{eq:cost-integral} by this contraction shows $b_T(J)\le b_S(J)$.
Here $\ker T\subseteq\ker S$. Apply this comparison to $S\le cT$,
substitute $t=cu$ in $b_{cT}$ and use $\arctan\sqrt{cu}\ge\arctan\sqrt u$.
This proves \eqref{eq:cost-monotone}. The decrease of $\Phi''$ gives \eqref{eq:divided-lower}.
\end{proof}

\begin{lemma}\label{l:rank}
Let $Z(t)=Z_-+tD_0$, $0\le t\le1$, $Z_+=Z(1)$. For this path and for
any rectangular matrix $Z$, respectively,
\begin{equation}\label{eq:rank-path}
\begin{aligned}
 &\operatorname{tr}\Phi(Z_+^*Z_+)-\operatorname{tr}\Phi(Z_-^*Z_-)\\
 &=2\int_0^1\Rea\langle Z(t)\Phi'(Z(t)^*Z(t)),D_0\rangle\,dt,\\
 &|(Z\Phi'(Z^*Z))_{ab}|\le 2\|\operatorname{row}_aZ\|_2\|\operatorname{col}_bZ\|_2.
\end{aligned}
\end{equation}
If $0\le D_1\le S$, then
\begin{equation}\label{eq:gram-deletion}
0\le\operatorname{tr}(\Phi(S)-\Phi(S-D_1))
 \le 2\log(1+\sqrt{\|S\|_{\mathrm{op}}})\operatorname{tr}D_1 .
\end{equation}
\end{lemma}
\begin{proof}
Add $\eps I$ to the Gram matrix, integrate the first differential, and
let $\eps\downarrow0$. Continuity of $\Phi'$ gives uniform convergence
on the bounded spectral interval, so that the rank may change.
Since $\Phi'(x)^2\le4x$, the norm of column $b$ of $\Phi'(Z^*Z)$
is at most twice that of column $b$ of $Z$. Apply Cauchy--Schwarz.
For \eqref{eq:gram-deletion} integrate along $S-tD_1$ and use
$0\le\Phi'(S-tD_1)\le\Phi'(\|S\|_{\op})I$.
\end{proof}

\subsection{Separating the two mixed products}\label{s:trace}

\begin{figure}[htbp]
\centering
\begin{tikzpicture}[tht]
 \foreach \shift/\i/\j/\k/\first/\second in
  {0/0/1/2/{U}/{C^*/\rho},
   4.8/1/2/0/{B/\rho}/{U^*},
   9.6/2/0/1/{C/\rho}/{B^*/\rho}}{
  \begin{scope}[xshift=\shift cm]
   \node[tht title] at (0,2.68) {Star $R_{\i}$};
   \node[circle,draw=thtblue,fill=thtblue!10,minimum size=22pt] (r) at (0,1.82) {$\mathsf H_{\i}$};
   \node[circle,draw=black!55,minimum size=22pt] (l) at (-1.36,0) {$\mathsf H_{\j}$};
   \node[circle,draw=black!55,minimum size=22pt] (k) at (1.36,0) {$\mathsf H_{\k}$};
   \draw[->,thtblue,line width=.9pt] (l)--node[above left=-1pt,text=thtblue] {$\first$}(r);
   \draw[->,thtgreen,line width=.9pt] (k)--node[above right=-1pt,text=thtgreen] {$\second$}(r);
  \end{scope}}
\end{tikzpicture}
\caption{The two blocks of each $R_i$ have the same range space.
The edge entering from the right is the adjoint of $W_{i-1}$.
Only the first two stars contain $U$ or $U^*$; this is why the
resolvent terms in Section~\ref{s:odd} occur at vertices 0 and 1.}
\label{fig:stars}
\end{figure}
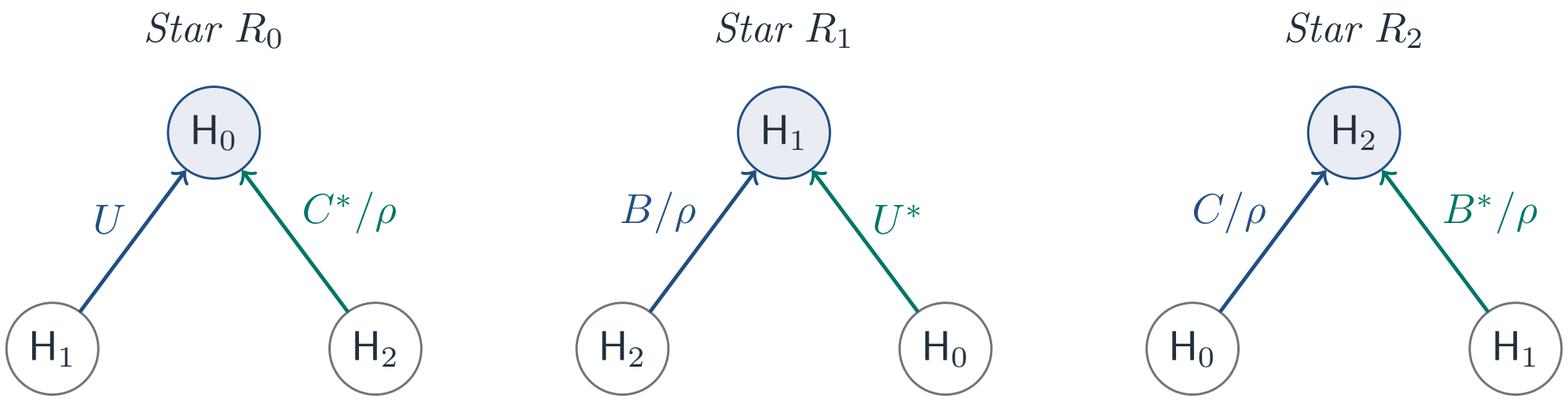

The three edges will play the roles of $H,F,G$ in \eqref{simplex},
in that order. For now they are arbitrary matrices
$U:\mathsf H_1\to\mathsf H_0$, $B:\mathsf H_2\to\mathsf H_1$ and
$C:\mathsf H_0\to\mathsf H_2$, with $\|U\|_{\op}\le1$.
Index the vertices modulo three. For $0<\rho\le1$, set
\begin{equation}\label{eq:stars}
 (W_0,W_1,W_2)=(U,B/\rho,C/\rho),\quad
 R_i=[W_i,W_{i-1}^*],\quad T_i=R_i^*R_i,\quad S_i=R_iR_i^* .
\end{equation}
We call $R_i$ the star at $i$, a map from the direct sum of the two
neighbouring spaces. Figure~\ref{fig:stars} gives the three
orientations explicitly. In particular $R_0$ contains $C^*/\rho$,
whereas $R_1$ contains $U^*$ with no factor of $1/\rho$.

For the function $\Phi$ in \eqref{eq:phi}, the star and edge energies are
\begin{equation}\label{energies}
 e_i=\rho^2\tr\Phi(T_i)=\rho^2\tr\Phi(S_i),\qquad
 e_i^{\mathrm{ed}}=\rho^2\tr\Phi(W_i^*W_i).
\end{equation}
The two formulas for $e_i$ agree since $T_i$ and $S_i$ have the same
positive eigenvalues with multiplicities and $\Phi(0)=0$.
For a self-adjoint $D_i$ on $\mathsf H_i$ we use the quadratic form
$b_S$ of \eqref{eq:divided-cost} in two ways:
\begin{equation}\label{eq:vertex-costs}
\begin{aligned}
 A_i(D_i)&=\rho^2 b_{T_i}(R_i^*D_iR_i),\\
 E_i(D_i)&=\rho^2\sum_{Z=W_i,W_{i-1}^*}b_{Z^*Z}(Z^*D_iZ).
\end{aligned}
\end{equation}
In the first line the two blocks of $R_i$ interact. In the second
we take their costs separately, counting both even if they coincide.
A column end is treated as a row end of the adjoint.

\begin{lemma}\label{l:trace}
For self-adjoint contractions $D_i$,
\begin{equation}\label{eq:mixed-trace}
\begin{aligned}
 |\operatorname{tr}(D_0UD_1BD_2C)|
 &\lesssim\sum_i A_i(D_i)+\sqrt{A_2(D_2)}
   \big(\|UD_1B\|_{\mathrm{HS}}+\|CD_0U\|_{\mathrm{HS}}\big).
\end{aligned}
\end{equation}
For $\max_i\|D_i\|_{\op}\le \Lambda$ the right side may be multiplied by $\Lambda$.
\end{lemma}
\begin{proof}
Write $B'=B/\rho$, $C'=C/\rho$ and $d_i=A_i(D_i)/\rho^2$ in this proof.
Use singular value decompositions, retaining positive singular values only:
\[
 U=\sum_a x_a u_av_a^*,\quad B'=\sum_b y_b w_bz_b^*,\quad
 C'=\sum_c z'_c s_ct_c^* .
\]
Let $X_{ab}=v_a^*D_1w_b$, $Y_{bc}=z_b^*D_2s_c$ and $Z_{ca}=t_c^*D_0u_a$.
These three matrices are contractions. The trace with $U,B',C'$ is
$\sum_{a,b,c}x_ay_bz'_cX_{ab}Y_{bc}Z_{ca}$.
By the squared triangle inequality,
$T_1\le2\diag((B')^*B',UU^*)$. Apply \eqref{eq:cost-monotone} with
$J=R_1^*D_1R_1$, retain the off-diagonal block in a spectral basis of
the block diagonal majorant and use \eqref{eq:divided-lower}. Thus
\begin{equation}\label{eq:block-lower}
d_1\gtrsim
 \sum_{a,b}\frac{x_a^2y_b^2|X_{ab}|^2}
 {\max(x_a,y_b)(1+\max(x_a,y_b))}.
\end{equation}
Cyclically, $d_2,d_0$ control the corresponding sums for $Y,Z$.

Fix an ordering of the three edges to resolve ties and partition the
triples according to their largest singular value. For instance,
fix $a$ and consider the region where $x_a$ is maximal, with this
convention for ties. The permitted pairs $(b,c)$ form a Cartesian
product: the two inequalities comparing $y_b,z'_c$ with $x_a$ are
independently strict or weak. If $P$ and $Q$ project onto the
corresponding coordinates, the intervening matrix is $PYQ$. The two
singular vector families defining $Y$ are orthonormal, so $Y$ is the
composition of an isometry, $D_2$, and the adjoint of an isometry.
Consequently $\|PYQ\|_{\op}\le\|D_2\|_{\op}\le1$, independently of
the dimensions. The same holds for the compressions of $X$ and $Z$.
We apply this estimate before enlarging either index set.
If $x_a$ is largest, the absolute value for this $a$ is bounded by
\[
 x_a\left(\sum_{y_b\le x_a}y_b^2|X_{ab}|^2\right)^{1/2}
     \left(\sum_{z'_c\le x_a}(z'_c)^2|Z_{ca}|^2\right)^{1/2}.
\]
Strict restrictions have been relaxed only after taking the squared
norms. Since $x_a\le1$, $x_a/(1+x_a)\ge x_a/2$, and summation costs at
most a constant times $d_1+d_0$ by \eqref{eq:block-lower} and its cyclic counterpart.
If $y_b$ or $z'_c$ is largest but at most one, cyclically permuting
the argument gives respectively $O(d_1+d_2)$ or $O(d_2+d_0)$.

If $y_b>1$ is largest, compression of $Z$ bounds the contribution for $b$ by
\[
 \left(\sum_a x_a^2y_b^2|X_{ab}|^2\right)^{1/2}
 \left(\sum_{z'_c\le y_b}(z'_c)^2|Y_{bc}|^2\right)^{1/2}.
\]
By orthonormality the sum of the squares of the first factors is
at most $\|UD_1B'\|_{\HS}^2$. In the cyclic form of
\eqref{eq:block-lower} for $d_2$, the coefficient of
$(z'_c)^2|Y_{bc}|^2$ on this range is $y_b/(1+y_b)\ge1/2$.
Thus the sum of the squares of the second factors is $O(d_2)$.

If $z'_c>1$ is largest, compress $X$ instead. For fixed $c$ the
corresponding bound is
\[
 \left(\sum_a (z'_c)^2x_a^2|Z_{ca}|^2\right)^{1/2}
 \left(\sum_{y_b\le z'_c} y_b^2|Y_{bc}|^2\right)^{1/2}.
\]
The first squared factors sum to at most $\|C'D_0U\|_{\HS}^2$;
the second sum to $O(d_2)$ since $z'_c/(1+z'_c)\ge1/2$.
Cauchy--Schwarz in the index of the maximal singular value gives the bound
\[
 C\sqrt{d_2}\bigl(\|UD_1B'\|_{\HS}+\|C'D_0U\|_{\HS}\bigr)
\]
for singular values above one. Multiplication by $\rho^2$ replaces
$\sqrt{d_2}$ by $\sqrt{A_2(D_2)}$ and $B',C'$ by $B,C$ in this
product, proving \eqref{eq:mixed-trace}. For $\Lambda>0$ apply the result
to $D_i/\Lambda$ and use homogeneity; the case $\Lambda=0$ is immediate.
\end{proof}

\subsection{The edge estimates needed for the two products}
The two mixed products in \eqref{eq:mixed-trace} arise from edges
with a common row vertex. The following conventions apply also in
Section~\ref{s:res}:
\begin{equation}\label{pairs}
 \begin{array}{c|ccc}
 (X,Y)&\text{common row }i&\text{column of }X:\ j&\text{column of }Y:\ k\\ \hline
 (U,C^*)&0&1&2\\
 (U^*,B)&1&0&2
 \end{array}
\end{equation}
For self-adjoint $L_i,L_j,L_k$ write
\begin{equation}\label{insertions}
 H_X=X^*L_iX,\qquad K_X=XL_jX^*,\qquad V=YL_kY^* .
\end{equation}
The costs at the three ends, taken from \eqref{eq:vertex-costs}, are
\begin{equation}\label{ends}
\begin{aligned}
 E_{X,i}&=\rho^2 b_{X^*X}(H_X),&
 E_{X,j}&=\rho^2 b_{XX^*}(K_X),&
 E_{Y,k}&=\rho^2 b_{YY^*/\rho^2}(V/\rho^2).
\end{aligned}
\end{equation}
Thus $Y$ in \eqref{pairs} is unscaled, but its cost is computed
on the edge $Y/\rho$.

\begin{lemma}\label{l:dual}
For either pair in \eqref{pairs},
\begin{equation}\label{eq:edge-lower}
\rho^2\|H_X\|_{\mathrm{HS}}^2\le2E_{X,i},\qquad
 \rho^2\|K_X\|_{\mathrm{HS}}^2\le2E_{X,j}.
\end{equation}
For every self-adjoint $D$ on $\mathsf H_i$,
\begin{equation}\label{eq:edge-dual}
|\operatorname{tr}(DV)|^2\le
 E_{Y,k}\left(\tfrac{\rho^2}2\|D\|_{\mathrm{HS}}^2+3\|DY\|_{\mathrm{HS}}^2\right).
\end{equation}
\end{lemma}
\begin{proof}
Use \eqref{eq:divided-lower} and $\|X\|_{\op}\le1$ for \eqref{eq:edge-lower}.
In a spectral basis of $YY^*$ let the eigenvalues be $\sigma_a^2$
and write $m_{ab}=\max(\sigma_a,\sigma_b)$. Since $V$ annihilates the
kernel, \eqref{eq:divided-lower} gives
\[
 E_{Y,k}=\rho^2 b_{YY^*/\rho^2}(V/\rho^2)
 \ge\sum_{m_{ab}>0}\frac{|V_{ab}|^2}{m_{ab}(\rho+m_{ab})}.
\]
Use weighted Cauchy--Schwarz and
$m_{ab}(\rho+m_{ab})\le \rho^2/2+3(\sigma_a^2+\sigma_b^2)/2$.
The two sums involving the squared singular values both equal
$\|DY\|_{\HS}^2$ by self-adjointness.
\end{proof}

\section{Controlling the trace by Gaussian differentiation}\label{s:heat}

The quadratic forms in \eqref{eq:mixed-trace} are useful only if
their integrals can be summed over scales. We realize them as
second derivatives of the energies in \eqref{energies} by varying the
Gaussian masses. The operator in \eqref{eq:heat-op} is chosen so that
its adjoint annihilates the normal weight. This cancellation will
remove the interior term in the integration by parts in
Section~\ref{s:ibp}. The two mixed products are treated separately
in Section~\ref{s:res}.

\subsection{Gaussian weights and the adjoint identity}
At vertices $0,1,2$ use the coordinates $a,b,c$ of \eqref{simplex}.
At each vertex take finitely many disjoint intervals of positive length
covering the relevant supports. The kernels are constant on pairs of
intervals and vanish elsewhere. At centre $\bz$ and scale $\sqrt s$,
a variance rate $\alpha_i$ gives the measure and interval masses
\begin{equation}\label{eq:masses}
 d\mu_i(x)=\gamma_{\alpha_i s}(x-z_i)\,dx,\qquad
 \omega_i(I)=\int_I d\mu_i,\qquad
 L_i=\diag_I\bigl(\partial_{z_i}\log\omega_i(I)\bigr).
\end{equation}
The weighted matrix of a kernel on a pair of intervals has coefficient
equal to its constant value times the square roots of both masses.
Equivalently, take normalized interval indicators as orthonormal vectors
in $L^2(d\mu_i)$.
The integral operator vanishes on the orthogonal complement of their
span. The same letter will denote a kernel and its weighted matrix;
products, norms and traces always refer to the latter.
For a refinement $I=\bigsqcup_\nu I_\nu$ suppress the vertex
index and write $Ve_I=\sum_\nu\sqrt{\omega(I_\nu)/\omega(I)}\,e_{I_\nu}$.
The supports of distinct columns are disjoint, so $V$ is an
isometry. At fixed masses a matrix $Z$ becomes
$V_{\rm row}ZV_{\rm col}^*$, preserving its nonzero singular
values. In addition,
\[
 (V^*L_{\rm fine}V)_{II}
 =\sum_\nu\frac{\omega(I_\nu)}{\omega(I)}
            \frac{\partial_z\omega(I_\nu)}{\omega(I_\nu)}
 =\partial_z\log\omega(I).
\]
All off-diagonal coefficients vanish. Hence $V^*L_{\rm fine}V=L$
and, for example, $Z^*LZ$ becomes
$V_{\rm col}(Z^*LZ)V_{\rm col}^*$. The Gram matrix and the
insertion acquire the same zero extension, which leaves
\eqref{eq:divided-cost} unchanged. We choose common partitions
before differentiating; no derivative of $V$ is taken.

We distinguish the rates used to represent the odd kernel from
those used to differentiate the energies:
\begin{equation}\label{rates}
 \alpha^{\base}=(11/10,11/10,11/10),\qquad
 \alpha_i^{(v)}=
 \begin{cases}
  1,&i=v,\\
  11/10,&i\ne v,
 \end{cases}\qquad v=0,1,2 .
\end{equation}
Only $\alpha=\alpha^{(v)}$ occurs in a heat operator. In each case
$\sum_l\alpha_l=16/5$. For $\{i,j,k\}=\{0,1,2\}$ and the normal
weights $w_\iota$ of \eqref{wind}, set
\begin{equation}\label{eq:heat-op}
\mathcal P_i^{\alpha,\iota}=
 \sum_l\alpha_l\partial_{z_l}^2
 -(16/5+\kappa_\iota)\partial_{z_j}\partial_{z_k}-2\partial_s,\qquad \iota=0,1 .
\end{equation}
The formal adjoint is taken with respect to $d\bz\,ds$.
Direct differentiation gives $2\del_s w_\iota=\kappa_\iota\del_D^2w_\iota$,
hence $(\mathcal P_i^{\alpha,\iota})^*w_\iota=0$.

The spatial part of \eqref{eq:heat-op} is indefinite. Its
quadratic form on the $j,k$ coordinates has opposite signs at
$(1,1)$ and $(1,-1)$, since
$\alpha_j+\alpha_k<16/5+\kappa_\iota$. We use the Gaussian
identities, the adjoint cancellation above and the energy
inequalities \eqref{eq:wide-bound} and \eqref{eq:resolvent-lower}.
No parabolic maximum principle is involved.

\subsection{Differentiation in the masses}
The quantities $e_i,e_i^{\mathrm{ed}}$ in \eqref{energies} are
scalar functions of the masses: they are the energies of a star and
of a single edge. In contrast, $A_i(D_i),E_i(D_i)$ in
\eqref{eq:vertex-costs} are quadratic forms in a direction $D_i$.
For a variation at vertex $i$, the first measures the curvature of
the star energy in its row masses, while the second adds the
curvatures at the two incident edge ends. We now identify the
direction selected by the heat operator.
Fix $(\bz,s)$ and the rates in \eqref{eq:masses}. At vertex $l$ vary the
masses along the line
\begin{equation}\label{massline}
 \omega_l(I)\longmapsto\omega_l(I)(1+\varepsilon_l L_l(I)),
 \qquad L_l(I)=\partial_{z_l}\log\omega_l(I).
\end{equation}
Here $L_l(I)$ stays fixed. This multiplies the corresponding end of
each incident matrix by $(I+\varepsilon_lL_l)^{1/2}$.
Write $\mathcal H_l$ for $\partial_{\varepsilon_l}^2$ at zero and
$\mathcal H_{jk}$ for $\partial_{\varepsilon_j}\partial_{\varepsilon_k}$
at zero, with the two masses varied independently.
For an energy $e$ of fixed unweighted kernels, the chain rule gives
\begin{equation}\label{eq:mass-chain}
\mathcal P_i^{\alpha,\iota}e=\sum_l\alpha_l\mathcal H_l e
 -(16/5+\kappa_\iota)\mathcal H_{jk}e .
\end{equation}
Indeed, distinct spatial variables affect distinct masses. For
each vertex $l$ the coefficient of the first differential with
respect to $\omega_l(I)$ vanishes by the Gaussian identity
$\alpha_l\partial_{z_l}^2\omega_l(I)-2\partial_s\omega_l(I)=0$.
The remaining second differential in the $z_l$ direction is
evaluated on $\partial_{z_l}\omega_l(I)=\omega_l(I)L_l(I)$,
exactly the direction in \eqref{massline}.

To justify the smoothness needed here, a matrix of fixed rank $d>0$
between changes of kernels is a fixed matrix multiplied on both sides
by positive diagonal matrices. Factoring the fixed matrix as $AB^*$ with
$d$ independent columns in both factors gives, after weighting, a
factorization $A'B'^*$. The positive eigenvalues of its Gram matrix
are those of $(A'^*A')^{1/2}B'^*B'(A'^*A')^{1/2}$.
This matrix is positive definite and smooth: the square root is smooth
there by the implicit function theorem, since $Z\mapsto SZ+ZS$ is
invertible for positive definite $S$ by diagonalization.
Lemma~\ref{l:phi} therefore applies. Rank zero is immediate.
For a row variation of $R_i$ in \eqref{eq:stars}, the kernel of $T_i=R_i^*R_i$
is fixed; for column variations that of $S_i=R_iR_i^*$ is fixed. Thus the formulas below
use no lower bound uniform in the smallest positive eigenvalue.

In \eqref{eq:vertex-costs} now insert the logarithmic derivatives $L_i$ of
\eqref{eq:masses}. We denote the total star and edge costs by
\begin{equation}\label{costs}
 \A_\alpha=\sum_{i=0}^2 A_i(L_i),\qquad
 \E_\alpha=\sum_{i=0}^2 E_i(L_i).
\end{equation}

\begin{lemma}\label{l:wide}
For the energies \eqref{energies} at any of the three rates
$\alpha^{(v)}$ in \eqref{rates},
\begin{equation}\label{eq:wide-bound}
 \sum_i \mathcal P_i^{\alpha,1}(e_i+e_i^{\mathrm{ed}})
 \ge \mathcal A_\alpha+\tfrac3{10}\mathcal E_\alpha .
\end{equation}
\end{lemma}
\begin{proof}
The row variation of star $i$ gives $A_i(L_i)$ using $T_i$. Use $S_i$
for the other two vertices. With $Z$ the incident block whose column
vertex is $l$, write $Y_{i,l}=\rho^2 b_{S_i}(ZL_lZ^*)$ for its column
cost. The mixed derivative is the corresponding polarized form:
$S_i$ is the sum of the two column Gram matrices, affine in the two
parameters. Consequently
\[
 2|\mathcal H_{jk}e_i|\le Y_{i,j}+Y_{i,k},\qquad
 \sum_{i\ne l}Y_{i,l}\le E_l(L_l).
\]
For the second assertion apply \eqref{eq:cost-monotone} to $ZZ^*\le S_i$.
Each labelled end appears once. The coefficient of the mixed derivative
is $-17/5$. Hence the star sum is bounded below by
$\sum_i\alpha_i A_i(L_i)-\sum_l(17/10-\alpha_l)E_l(L_l)$.
The edge $W_i$ is independent of vertex $i-1$, so the mixed derivative
of its energy vanishes. These edge energies add
$\sum_l\alpha_l E_l(L_l)$, and $2\alpha_l-17/10\ge3/10$.
\end{proof}

\section{Recovering the two products by averaging resolvents}\label{s:res}

Lemma~\ref{l:wide} gives the positive terms needed for the first
sum in \eqref{eq:mixed-trace}. To control the remaining two
products we add an energy for each pair of edges in \eqref{pairs}.
Its second derivative must control the product, while its first
derivative must remain small enough for the comparison of
neighbouring squares.

Fix $q>2$, $0<\rho<1$ and a pair $(X,Y)$ from \eqref{pairs}.
We seek a lower bound for the second variation that controls
$\|X^*L_iY\|_{\HS}^2$ at the common row vertex $i$. Two restrictions
determine the sampling interval and the degree of interpolation.

First, when the testing matrix changes on a tree, differentiating
a resolvent supplies a factor $t$, while the row estimate
\eqref{eq:jt-bound} introduces $\rho^{-2/q}$. To keep the constant
in \eqref{eq:sample-change} uniform, the proof there requires
$t\rho^{-2/q}\lesssim1$. Thus $\rho^{2/q}$ is the largest order
allowed by this particular first-variation argument. We take
$\tau=\rho^{2/q}/4$.

Second, interpolation at $N$ nodes recovers the constant term of a
polynomial of degree at most $N-1$. The vector remainder is of order
$t^N$. Its square in \eqref{eq:common-row} is multiplied by $t$, so its
coefficient is bounded by $\tau^{2N+1}$. To absorb this error using
the factor $\rho^2$ in \eqref{eq:edge-lower}, it suffices to take
\[
 2N+1\ge q,\qquad N=\left\lceil\frac{q-1}{2}\right\rceil,
 \qquad
 \tau^{2N+1}=4^{-(2N+1)}\rho^{2(2N+1)/q}\le\rho^2 .
\]
This choice depends on $q$ alone. The positive weights below allow
the first and second variation bounds to hold for the same average.

For the calculation write
\begin{equation}\label{products}
 S=XX^*,\quad T=X^*X,\quad A_0=X^*Y,\quad B_0=X^*L_iY .
\end{equation}
In both orientations in \eqref{pairs}, $X$ is $U$ or $U^*$,
so $\|X\|_{\op}\le1$ and $0\le S,T\le I$ on their respective
spaces. The parameter $t$ samples the resolvent; the Gaussian
variance scale $s$ in \eqref{eq:masses} is held fixed. Define
\begin{equation}\label{eq:resolvents}
\begin{aligned}
 &\tau=\tfrac14\rho^{2/q},\quad 0<t\le\tau,\qquad
 P_t=(I-tS)^{-1},\quad Q_t=(I-tT)^{-1},\\
 &F_t(X,Y)=\operatorname{tr}\bigl(Y^*(P_t-I)Y\bigr)
            =t\operatorname{tr}(A_0^*Q_tA_0).
\end{aligned}
\end{equation}
Both inverses lie between $I$ and $4I/3$. The identity
$P_t-I=tXQ_tX^*$ gives the last equality in \eqref{eq:resolvents}
and, with $H_X=X^*L_iX$ as in \eqref{insertions}, gives
\[
 B_0+tH_XQ_tA_0=X^*L_i(I+tXQ_tX^*)Y=X^*L_iP_tY .
\]
Thus cancellation in the square below occurs precisely when
$L_iP_tY$ has range orthogonal to the range of $X$; see
Appendix~\ref{s:example}.

\begin{lemma}\label{l:hess}
Under the mass variations \eqref{massline}, with $H_X=X^*L_iX$,
$K_X=XL_jX^*$ and $V=YL_kY^*$ as in \eqref{insertions}, we have
\begin{equation}\label{eq:common-row}
\tfrac12\mathcal H_i F_t
 =t\|Q_t^{1/2}(B_0+tH_XQ_tA_0)\|_{\mathrm{HS}}^2 .
\end{equation}
\begin{equation}\label{eq:first-column}
\tfrac12\mathcal H_j F_t
 =t^2\|P_t^{1/2}K_XP_tY\|_{\mathrm{HS}}^2 .
\end{equation}
\begin{equation}\label{eq:second-column}
\mathcal H_k F_t=0 .
\end{equation}
\begin{equation}\label{eq:mixed-columns}
\mathcal H_{jk} F_t=t\operatorname{tr}(P_tK_XP_tV).
\end{equation}
\end{lemma}
\begin{proof}
Varying the row masses as in \eqref{massline} gives
$A_0(\varepsilon_i)=A_0+\varepsilon_i B_0$ and
$T(\varepsilon_i)=T+\varepsilon_i H_X$ by \eqref{products}.
The first two derivatives of $Q_t$ at $\varepsilon_i=0$ are $tQ_tH_XQ_t$ and
$2t^2Q_tH_XQ_tH_XQ_t$. Thus the second derivative of \eqref{eq:resolvents}
divided by $2t$ is
\[
 \langle B_0,Q_tB_0\rangle+
 2t\Rea\langle B_0,Q_tH_XQ_tA_0\rangle+
 t^2\langle H_XQ_tA_0,Q_tH_XQ_tA_0\rangle ,
\]
which gives \eqref{eq:common-row}. The two column variations act independently:
\[
 S\longmapsto S+\varepsilon_j K_X,\qquad
 YY^*\longmapsto YY^*+\varepsilon_k V .
\]
In the expansion of $\tr((P_t-I)YY^*)$, the coefficient of
$\varepsilon_j^2$ is $t^2\tr(Y^*P_tK_XP_tK_XP_tY)$. There is no
$\varepsilon_k^2$ term. The coefficient of $\varepsilon_j\varepsilon_k$
is the right side of \eqref{eq:mixed-columns}. Only the pure second derivatives
acquire a factor of two.
\end{proof}

\subsection{Recovering the square at zero}
To recover $B_0$ from \eqref{eq:common-row}, we sample at the following
points of $(0,\tau]$, where $\tau=\rho^{2/q}/4$ as in \eqref{eq:resolvents}:
\begin{equation}\label{eq:nodes}
\begin{aligned}
 N&=\left\lceil(q-1)/2\right\rceil,\quad m=2N-1,\quad
 t_\nu=\tau\sin^2\!\left(\frac{(2\nu-1)\pi}{2m}\right),\\
 c_\nu&=\prod_{\mu\ne\nu}\frac{-t_\mu}{t_\nu-t_\mu},\qquad
 \pi_\nu=\frac{\sqrt\tau\,|c_\nu|}{m\sqrt{t_\nu}},
 \qquad 1\le\nu\le N .
\end{aligned}
\end{equation}
The empty product equals one. These nodes and weights are held fixed
throughout a density class. We use
\begin{equation}\label{eq:sampled}
\mathfrak F^{(q)}(X,Y)=\sum_{\nu=1}^N\pi_\nu F_{t_\nu}(X,Y).
\end{equation}
In particular the second matrix here is $Y$, not $Y/\rho$.

\begin{figure}[htbp]
\centering
\begin{tikzpicture}[tht]
 \begin{scope}[x=5.25cm,y=16.7cm]
  \node[tht title] at (.5,.239) {(a) Normalized second derivative};
  \foreach \y/\tick in {.05/0.05,.10/0.10,.15/0.15}{
    \draw[tht grid] (0,\y)--(1,\y);
    \node[left] at (0,\y) {$\tick$};
  }
  \draw[tht axis] (-.03,0)--(1.10,0) node[right] {$z$};
  \draw[tht axis] (0,-.004)--(0,.205);
  \draw[tht guide] (.25,0)--(.25,{.25*.75*.75/(1-.25/8)^3});
  \draw[thtblue,line width=1.05pt] plot[domain=0:1,samples=85]
    (\x,{\x*(1-\x)^2/(1-\x/8)^3});
  \node[tht point,fill=thtgreen,minimum size=5.4pt]
      at (.25,{.25*.75*.75/(1-.25/8)^3}) {};
  \node[tht point,fill=thtrust,minimum size=5.4pt] at (1,0) {};
  \node[below left] at (0,0) {$0$};
  \node[below] at (.25,0) {$1/4$};
  \node[below] at (1,0) {$1$};
  \node[text=thtblue] at (.72,.16) {$\mathfrak d(z)$};
 \end{scope}
 \begin{scope}[xshift=7.45cm,x=5.15cm,y=1cm]
  \node[tht title] at (.5,3.9913) {(b) Sampling weights};
  \draw[tht axis] (-.03,0)--(1.10,0) node[right] {$z$};
  \draw[tht axis] (0,-.06)--(0,3.42);
  \draw[tht grid] (0,3)--(1.03,3);
  \node[left] at (0,3) {$1$};
  \node[below left] at (0,0) {$0$};
  \draw[thtgreen,line width=1.35pt] (.25,0)--(.25,{8/3});
  \draw[thtrust,line width=1.35pt] (1,0)--(1,{1/3});
  \node[tht point,fill=thtgreen,minimum size=5.4pt] at (.25,{8/3}) {};
  \node[tht point,fill=thtrust,minimum size=5.4pt] at (1,{1/3}) {};
  \node[right=2pt,text=thtgreen] at (.25,{8/3}) {$\pi_1=8/9$};
  \node[left=2pt,text=thtrust] at (1,{1/3}) {$\pi_2=1/9$};
  \node[below] at (.25,0) {$1/4$};
  \node[below] at (1,0) {$1$};
 \end{scope}
\end{tikzpicture}
\caption{The example in Appendix~\ref{s:example} with $q=5$ and
$\tau x^2=1/8$. Both horizontal axes show $z=t/\tau$.
At the largest node $\mathfrak d(1)=0$, whereas the node $1/4$ contributes
strictly positively to the average.}
\label{fig:nodes}
\end{figure}
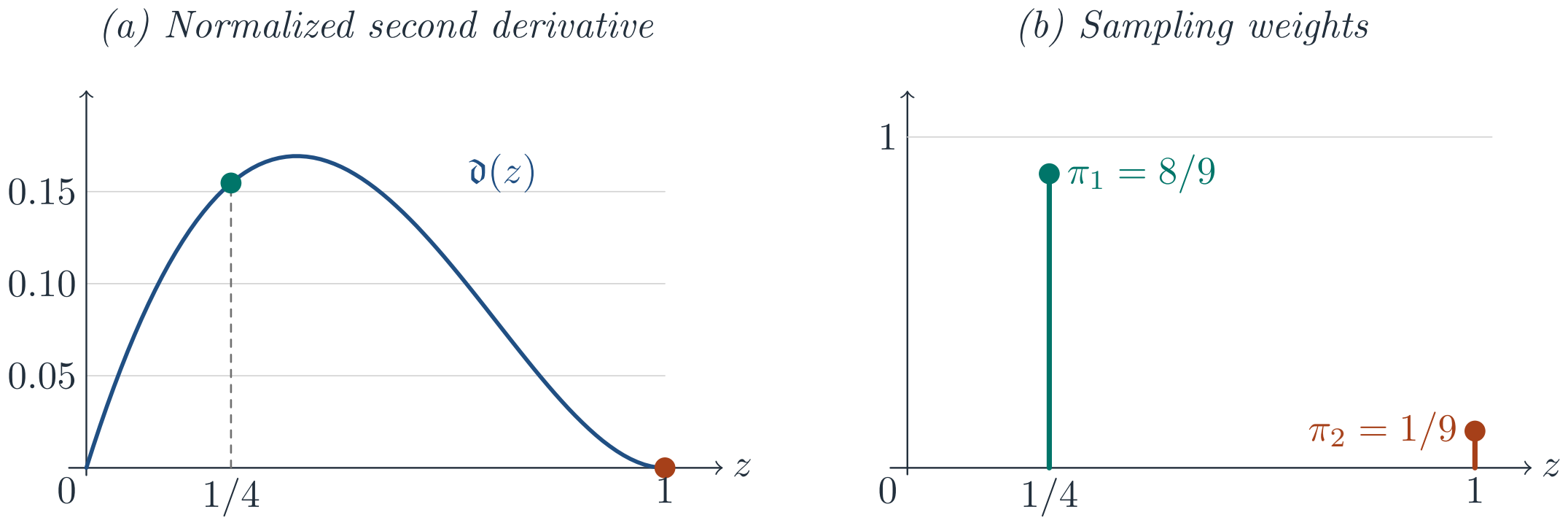

Consider the two-row example in Appendix~\ref{s:example}, where
the insertions are realized by \eqref{eq:masses}. With $z=t/\tau$,
formula \eqref{eq:common-row} becomes
\[
 \mathfrak d(z):=\frac{\mathcal H_i F_{\tau z}}
  {2\tau\|B_0\|_{\HS}^2}
 =\frac{z(1-z)^2}{(1-\tau x^2z)^3}.
\]
For $q=5$ one may take $\tau=1/6$ and $x=\sqrt3/2$,
so $\rho=(2/3)^{5/2}$ and $\tau x^2=1/8$.
Figure~\ref{fig:nodes} shows the loss at the largest node.
The argument below recovers the value at zero of the polynomial
approximating the vector \emph{inside} the square in \eqref{eq:common-row};
the factor $t$ forces $\mathcal H_iF_t$ itself to vanish at zero.

\begin{lemma}\label{l:sample}
The weights $\pi_\nu$ in \eqref{eq:nodes} are positive and sum to one.
For every polynomial $P$ of
degree less than $N$ with values in a Hilbert space,
\begin{equation}\label{eq:interpolation}
\sum_\nu\pi_\nu t_\nu\|P(t_\nu)\|^2\ge
 \frac{\tau}{m^2}\|P(0)\|^2 .
\end{equation}
\end{lemma}
\begin{proof}
By interpolation, $P(0)=\sum_\nu c_\nu P(t_\nu)$ and
$\operatorname{sgn}c_\nu=(-1)^{\nu-1}$. Indeed the cardinal polynomials
$\prod_{\mu\ne\nu}(t-t_\mu)/(t_\nu-t_\mu)$ reproduce polynomials of
degree less than $N$ by equality at $N$ points. Since $m=2N-1$ is odd,
\[
 p_m(\tau\sin^2\theta)=\frac{\sin(m\theta)}{m\sin\theta}
\]
defines a polynomial of degree at most $N-1$ in $\tau\sin^2\theta$:
expand the imaginary part of $(\cos\theta+i\sin\theta)^m$.
Now $p_m(0)=1$ and
$p_m(t_\nu)=(-1)^{\nu-1}\sqrt\tau/(m\sqrt{t_\nu})$.
Interpolating $p_m$ at zero proves $\sum_\nu\pi_\nu=1$.
Finally $\sum_\nu |c_\nu|^2/(\pi_\nu t_\nu)=m^2/\tau$;
apply Cauchy--Schwarz to $P(0)$.
\end{proof}

\begin{lemma}\label{l:row}
For the average \eqref{eq:sampled}, with $B_0=X^*L_iY$ and $E_{X,i}$
the row cost in \eqref{ends}, we have, with absolute constants,
\begin{equation}\label{eq:row-recovery}
\mathcal H_i\mathfrak F^{(q)}
 \ge\frac{c\rho^{2/q}}{q^2}\|B_0\|_{\mathrm{HS}}^2
      -C\|Y\|_{\mathrm{op}}^2 E_{X,i}.
\end{equation}
\end{lemma}
\begin{proof}
The finite geometric identity gives
\[
 B_0+tH_XQ_tA_0
 =\underbrace{B_0+\sum_{a=1}^{N-1}t^aH_XT^{a-1}A_0}_{\text{polynomial of degree }<N}
   +t^NH_XT^{N-1}Q_tA_0 .
\]
Since $T=X^*X\le I$ and $A_0=X^*Y$, the final term has
Hilbert--Schmidt norm at most $(4/3)t^N\|H_X\|_{\HS}\|Y\|_{\op}$.
Use $Q_t\ge I$ in \eqref{eq:common-row} and
$\|u+v\|^2\ge\frac12\|u\|^2-\|v\|^2$. Apply \eqref{eq:interpolation} to the
polynomial, whose value at zero is $B_0$. This yields
\[
 \mathcal H_i\en\ge
 \frac{\tau}{m^2}\|B_0\|_{\HS}^2
 -C\tau^{2N+1}\|H_X\|_{\HS}^2\|Y\|_{\op}^2.
\]
As $2N+1\ge q$ and $m\le q$, one has
$\tau^{2N+1}\le\rho^2$ and $\tau/m^2\ge\rho^{2/q}/(4q^2)$.
Use \eqref{eq:edge-lower} to finish. No derivative of a truncated series was used.
\end{proof}

\begin{proposition}\label{p:cross}
For either pair in \eqref{pairs} and each heat operator
\eqref{eq:heat-op} with $\alpha=\alpha^{(v)}$ and $\iota=0$,
\begin{equation}\label{eq:resolvent-lower}
\begin{aligned}
 \mathcal P_i^{\alpha,0}\mathfrak F^{(q)}(X,Y)
 \ge{}&\frac{c\rho^{2/q}}{q^2}\|X^*L_iY\|_{\mathrm{HS}}^2\\
 &-C(1+\|Y\|_{\mathrm{op}}^2)(E_{X,i}+E_{X,j}+E_{Y,k}).
\end{aligned}
\end{equation}
All three costs are given in \eqref{ends}; in particular $E_{Y,k}$
is the column cost of $Y/\rho$.
\end{proposition}
\begin{proof}
Let $D_t=tP_tK_XP_t$. It is self-adjoint. By \eqref{eq:edge-dual} and \eqref{eq:mixed-columns},
\[
 |\mathcal H_{jk}F_t|^2\le E_{Y,k}
 \left(\tfrac{\rho^2}2\|D_t\|_{\HS}^2+3\|D_tY\|_{\HS}^2\right).
\]
The two norms on the right are bounded by $(16/9)t\|K_X\|_{\HS}$ and
$(4/3)t\|K_XP_tY\|_{\HS}$, respectively. By \eqref{eq:edge-lower} and
$2uv\le u^2+v^2$,
\[
 (16/5+\kappa_0)|\mathcal H_{jk}F_t|
 \le t^2\|K_XP_tY\|_{\HS}^2+C(E_{X,j}+E_{Y,k}).
\]
The first term is absorbed by $\alpha_j\mathcal H_jF_t$ in \eqref{eq:first-column}.
Use \eqref{eq:second-column} and \eqref{eq:mass-chain}, average with the positive weights,
and apply \eqref{eq:row-recovery}, noting $1\le\alpha_i\le11/10$.
\end{proof}

\section{The local estimate for the odd kernel}\label{s:odd}

We now combine Lemmas~\ref{l:trace} and~\ref{l:wide} with
Proposition~\ref{p:cross}. The conclusion \eqref{eq:local-odd}
replaces the absolute value in \eqref{tree}, after normalization,
by derivatives of energies. The factor $q\rho^{-1/q}$ is the
one used in the density sum of Section~\ref{s:sum}.

Fix the centre and scale $(\bz,s)$ of \eqref{wind}. We use the
masses \eqref{eq:masses} four times: the base rates $\alpha^\base$ of
\eqref{rates} represent $\Q_s$ in \eqref{odd}, and the three
$\alpha^{(v)}$ differentiate the energies. Suppose that in all four
weightings
\begin{equation}\label{eq:local-size}
\|U\|_{\mathrm{op}}\le1,\qquad
 \|B\|_{\mathrm{HS}}+\|C\|_{\mathrm{HS}}\le C_0(1+|D|/\sqrt s)^{h_0}.
\end{equation}
Here $C_0,h_0$ are fixed and the unweighted kernels are the same for
all four choices of rates. The quantities below for a given $\alpha$ are
formed with that weighting. Throughout this section the implicit constants
may depend on $C_0,h_0$.
\begin{proposition}\label{p:local}
Assume \eqref{eq:local-size}. Between successive changes of the
mask \eqref{mask}, all derivatives in $(\bz,s)$ below act on the
Gaussian masses with the unweighted kernels $U,B,C$, the interval
partitions, $q,\rho$ and the rates fixed. At a change of the mask
we use one-sided values, as in Section~\ref{s:ibp}.
For all $q>2$ and $0<\rho\le1$ there is a common $\sigma>0$,
depending only on $C_0,h_0$, such that the following expression is
nonnegative for each $\alpha=\alpha^{(v)}$:
\begin{equation}\label{eq:dissipation}
\begin{aligned}
 \mathfrak D_\alpha
 ={}&w_1\sum_i \mathcal P_i^{\alpha,1}(e_i+e_i^{\mathrm{ed}})\\
 &+\sigma w_0\bigl(\mathcal P_0^{\alpha,0}\en(U,C^*)
                 +\mathcal P_1^{\alpha,0}\en(U^*,B)\bigr).
\end{aligned}
\end{equation}
The first line uses the star and edge energies \eqref{energies}.
The second uses the averages \eqref{eq:sampled} and is omitted when $\rho=1$.
On every open interval of constant unweighted kernels,
\begin{equation}\label{eq:local-odd}
\frac{w_0}{s}|\mathcal Q_s(U,B,C)|
 \lesssim q\rho^{-1/q}\sum_{v=0}^2\mathfrak D_{\alpha^{(v)}} .
\end{equation}
\end{proposition}
\begin{proof}
In addition to the quadratic forms $\A_\alpha,\E_\alpha$ in
\eqref{costs}, we need the two mixed products in \eqref{eq:mixed-trace}:
\[
 \mathcal M_\alpha
 =\|U^*L_0C^*\|_{\HS}^2+\|UL_1B\|_{\HS}^2 .
\]
For every fixed $h$, $w_0(1+|D|/\sqrt s)^h\lesssim_h w_1$ by
\eqref{wind}. When $\rho<1$, apply \eqref{eq:resolvent-lower} to the two pairs
in \eqref{pairs}.
Their combined error after multiplication by $w_0$
is at most $Cw_1\E_\alpha$ by \eqref{eq:local-size}; an edge end occurs at most
twice. Choose $0<\sigma\le1$ so that $\sigma C\le3/20$. By \eqref{eq:wide-bound},
\begin{equation}\label{eq:coercivity}
\mathfrak D_\alpha\ge w_1\mathcal A_\alpha+
 \tfrac3{20}w_1\mathcal E_\alpha+
 \ind_{\{\rho<1\}}\frac{c\sigma\rho^{2/q}}{q^2}w_0\mathcal M_\alpha .
\end{equation}
When $\rho=1$ the off-diagonal blocks in $R_i^*L_iR_i$, $i=0,1$, include
$U^*L_0 C^*$ and $UL_1B$ or their adjoints. Therefore \eqref{eq:divided-lower} implies
\[
 \mathcal M_\alpha\le
 \max_{i=0,1}\{\|R_i\|_{\op}(1+\|R_i\|_{\op})\}\A_\alpha .
\]
In this case $w_0\mathcal M_\alpha\lesssim w_1\A_\alpha$ by \eqref{eq:local-size}.

We now return to the odd integral \eqref{odd}. Superscripts
$\base$ and $(v)$ indicate the respective choices in \eqref{rates}.
In the notation of \eqref{eq:masses} take the following diagonal multiplier
at vertex $i$:
\[
 D_i(I)=\frac{1}{\omega_i^{\base}(I)}\int_I k_s(x-z_i)\,dx .
\]
These real diagonal matrices are bounded absolutely since
$|k_s|\lesssim\gamma_{1.1s}$. Expanding the trace in \eqref{eq:mixed-trace} with the
base matrices gives exactly \eqref{odd} before taking moduli.
In changing the rate at $v$ we keep the intervals, unweighted
kernels, centres and $s$ fixed. Only the row masses of $R_v$ change;
the column masses in both blocks stay fixed. Thus
\begin{equation}\label{eq:mass-transfer}
\begin{aligned}
 (R_v^{\mathrm{b}})^*D_vR_v^{\mathrm{b}}
  &=\sqrt s\,(R_v^{(v)})^*L_v^{(v)}R_v^{(v)},\\
 T_v^{(v)}&\le\sqrt{1.1}\,T_v^{\mathrm{b}}.
\end{aligned}
\end{equation}
The first equality follows by integrating
$k_s(x-z)=\sqrt s\,\del_z\gamma_s(x-z)$ on each interval, and the
inequality follows from $\gamma_s\le\sqrt{1.1}\,\gamma_{1.1s}$:
in the common column space one compares a sum of the same positive
row Gram matrices with two sets of masses. Both sets are strictly
positive, so the two Gram matrices have the same kernel. Applying
\eqref{eq:cost-monotone} with $S=T_v^{(v)}$, $T=T_v^{\base}$ and the common
insertion on the first line of \eqref{eq:mass-transfer}, we obtain
\[
 A_v^{\base}(D_v)\le\sqrt{1.1}\,s A_v^{(v)}(L_v^{(v)}).
\]
The same mass identity gives
\[
 U^{\base}D_1B^{\base}=\sqrt s\,U^{(1)}L_1^{(1)}B^{(1)},\qquad
 C^{\base}D_0U^{\base}=\sqrt s\,C^{(0)}L_0^{(0)}U^{(0)} .
\]
We make no rate change inside a resolvent.
Summing the costs $\mathcal A_\alpha$ and $\mathcal M_\alpha$
over the three differentiated rates, write
$\A_*=\sum_v\A_{\alpha^{(v)}}$ and
$\mathcal M_*=\sum_v\mathcal M_{\alpha^{(v)}}$.
Lemma~\ref{l:trace} gives
\[
 s^{-1}|\Q_s(U,B,C)|\lesssim \A_*+\sqrt{\A_*\mathcal M_*}.
\]
For $\rho<1$, use $w_0\lesssim w_1$ to obtain
\[
 w_0\sqrt{\A_*\mathcal M_*}
 \lesssim q\rho^{-1/q}
 \left(w_1\A_*+\frac{\rho^{2/q}}{q^2}w_0\mathcal M_*\right).
\]
Now apply \eqref{eq:coercivity}. For $\rho=1$ the preceding bound on
$w_0\mathcal M_\alpha$ suffices, even without the factor $q$.
\end{proof}

\part{The tree estimate and completion of Theorem A}\label{part:tree}

\section{Splitting the test by row and column density}\label{s:switch}

We return to Proposition~\ref{p:tree}. The local estimate of
Part~\ref{part:local} applies to fixed kernels satisfying
\eqref{eq:local-size}. On a tree we must arrange these bounds
on every square and control how often the kernels change. The
first task requires separate bounds on rows and columns. For the
second we use two thresholds, so that small fluctuations in a
density do not repeatedly change its class.

\subsection{A partition with controlled changes}
Fix a tree $\T$ with root $R=I_R\times J_R$ and density bound
$\delta=2^{-K}$ as in \eqref{average}. The number $\delta$ controls
averages over squares. The levels $r,u$ below describe individual
rows and columns, respectively. For $Q=I\times J\in\T$ define the
density of the row $E_a=\{b:(a,b)\in E\}$ at scale $J$ by
\begin{equation}\label{eq:row-density}
d_J(a)=\frac1{|J|}\int_{\mathbb R}
 (1+\operatorname{dist}(b,J)/|J|)^{-10}\ind_E(a,b)\,db.
\end{equation}
For each dyadic threshold $v=\delta,2\delta,\ldots,1/2$ give every
dyadic interval $J$ a state, depending on $a$. Set it equal to one if
$d_J>v$, zero if $d_J<\eta v$, and otherwise inherit the state of its
parent. Here $\eta\in(0,1)$ is an absolute constant chosen below.
All states are zero on sufficiently large scales because $E$ is bounded.
By induction down the generations the state is nonincreasing in $v$.
For fixed $J,a$, let $\Pi_{J,r}(a)$ be the indicator that the first
zero occurs at $r$, assigning $r=1$ if there is no zero. Thus
\begin{equation}\label{rowclasses}
 \sum_{r=\delta,2\delta,\ldots,1}\Pi_{J,r}(a)=1 .
\end{equation}
The defining rule gives
\begin{equation}\label{eq:class-bounds}
\Pi_{J,r}=1\ \Longrightarrow\ d_J\lesssim r,\qquad
 \Pi_{J,r}=1,\ r>\delta\ \Longrightarrow\ d_J\ge\eta r/2 .
\end{equation}
Indeed the state at $r/2$ is one for $r>\delta$; the upper bound at
$r=1$ follows by integration of the kernel. When $\delta=1$ there is
only the class $1$. Interchanging the coordinates gives the column
indicators $\Pi'_{I,u}(b)$. For a fixed pair of levels write
\begin{equation}\label{classes}
 \Pi_Q(a)=\Pi_{J,r}(a),\qquad \Pi'_Q(b)=\Pi'_{I,u}(b),
 \qquad m_r=\frac{\delta}{r},\quad m_u=\frac{\delta}{u}.
\end{equation}
Thus $\Pi_Q$ selects the rows and $\Pi'_Q$ the columns. The factors
$m_r,m_u$ bound the respective proportions in \eqref{eq:class-measure}.

Call two dyadic subintervals of $J_R$ partners if their lengths
are comparable and their distance is at most a fixed multiple of
the larger length. Choose the constants to include all projections
of neighbouring squares from the tree, as defined after \eqref{chi}.
For fixed $a,r$ the intervals where a row can change class form the set
\begin{equation}\label{switchfamily}
 \mathcal J_r(a)=
 \{J\subseteq J_R:\Pi_{J,r}(a)\ne\Pi_{J',r}(a)
       \text{ for some partner }J'\}.
\end{equation}
One may
restrict both intervals to the finite range of generations in use.
Comparison of the kernels in \eqref{eq:row-density} gives $d_J\sim d_{J'}$
for such partners and also for a parent and child: both normalized
distances plus one are comparable. Hence $d_J\lesssim r$ on this family.

\begin{lemma}\label{l:pack}
For every dyadic interval $K'$,
\begin{equation}\label{eq:packing}
\begin{aligned}
 \sum_{J\in\mathcal J_r(a),\,J\subseteq K'}|J|&\lesssim|K'|,\\
 \sum_{J\in\mathcal J_r(a)}|J|&\lesssim r^{-1}|J_R|d_{J_R}(a).
\end{aligned}
\end{equation}
For $A\ge1$ and $Q=I\times J\in\T$,
\begin{equation}\label{eq:class-measure}
\begin{aligned}
 \int_{A I_R}\sum_{J\in\mathcal J_r(a)}|J|\,da&\lesssim A^{O(1)}m_r|R|,\\
 \int_{A I}\Pi_{J,r}(a)\,da&\lesssim A^{O(1)}m_r\ell_Q .
\end{aligned}
\end{equation}
The column estimates hold with $m_u$.
\end{lemma}
\begin{proof}
First consider a single threshold $v$. An interval on which the state
differs from that of its parent is called a switch. At a switch,
$c_\eta v\le d_J\le C v$: for an opening the parent has density at most
$v$, while for a closing it has density at least $\eta v$.

Disjoint dyadic $J\subseteq K'$ satisfying $d_J\ge cv$ have total
length at most $C_c|K'|d_{K'}/v$. To see this, outside $3K'$ the
normalized kernel of any such $J$ is bounded by a constant times the
one for $K'$, since $\dist(b,K')\ge |K'|$ and $|J|\le |K'|$.
If $Cd_{K'}\ge cv/2$ use disjointness. Otherwise at least $cv/2$
comes from $3K'$. On all of $J$ the uncentred maximal function of
$\ind_{E_a\cap3K'}$ is then at least $c'v$:
the contribution on $2^{l+1}J\setminus2^lJ$ for $l\ge1$ is bounded
by $C2^{-9l}$ times the average on $2^{l+1}J$, and the central part
is bounded by twice the average on $2J$. Apply Lemma~\ref{l:max}
and $|E_a\cap3K'|\lesssim |K'|d_{K'}$.

Below a closing interval the maximal descendants that open have total
length at most $C_1\eta$ times its length, by the preceding assertion
with $c=1$. Choose $\eta$ so that $C_1\eta\le1/2$. Below an opening
the first closings have total length at most the length of the opening.
Thus the switches below a given switch, including itself, have total
length bounded by a geometric series times its length. Apply this to
the maximal switches in $K'$ using disjointness, or in $J_R$ using
the preceding assertion with $c=c_\eta$. This proves both estimates
in \eqref{eq:packing} for switches, with $v$ in place of $r$.

For each $J\in\mathcal J_r(a)$ fix one witness $J'$ in
\eqref{switchfamily}. A difference of class indicators requires a
difference of states at one of the thresholds $r/2,r$ that occur.
On the paths from the least common ancestor to $J$ and $J'$ there
is therefore a switch $S\subseteq J_R$ at that threshold which
contains exactly one of the two intervals as a subset. Assign $J$
to just one such $S$.

For a fixed switch $S$, we have $|J|\lesssim |S|$ and
$\dist(J,\partial S)\lesssim |J|$. Indeed, if the interval not
contained in $S$ is disjoint from $S$, the distance bound follows
from the partner condition. Otherwise that interval strictly contains
$S$ by dyadic nesting, and $|J|\asymp |J'|\asymp |S|$.
Thus only $O(1)$ intervals at each scale are assigned to $S$, and
their total length over all scales is $O(|S|)$. Summing over switches
at the relevant thresholds (at most two) gives the second bound
in \eqref{eq:packing}.

For the first bound restrict to $J\subseteq K'$. Switches
$S\subseteq K'$ contribute $O(|K'|)$ by the local estimate for
switches. If $S\cap K'=\varnothing$, then $J'\subseteq S$ is
disjoint from $K'$. If $K'\subsetneq S$, then $J'\not\subseteq S$,
which leaves two possibilities:
\begin{itemize}
\item If $J'\cap S=\varnothing$, then again $J'$ is disjoint from $K'$.
\item If $S\subsetneq J'$, then
$|K'|\ge |J|\gtrsim |J'|\ge |K'|$. Only boundedly many generations
occur, each contributing at most $|K'|$ by disjointness.
\end{itemize}
In the two cases with $J'$ disjoint from $K'$, the partner
condition puts $J$ in a strip of width $C|J|$ about $\partial K'$.
For $|J|=2^{-h}|K'|$ there are only $O(1)$ such intervals in total,
independently of the switches. Summing over $h\ge0$ proves the
first bound in \eqref{eq:packing}.

Finally, integrating $|J_R|d_{J_R}$ over $AI_R$ and splitting into
dyadic dilates of $J_R$ bounds the result by
$C\sum_{l\ge0}2^{-10l}(A+2^l)^2\delta |R|$ by \eqref{average}.
Use the second part of \eqref{eq:packing}. The same calculation on $Q$,
with the lower bound in \eqref{eq:class-bounds}, proves the other estimate in
\eqref{eq:class-measure}; for $r=\delta$ simply use $m_r=1$.
\end{proof}

\begin{lemma}\label{l:overlap}
For $A\ge1$ let $N_{r,A}(a,b)=\sum_{J\in\mathcal J_r(a)}\ind_{AJ}(b)$
count the dilated intervals on which a comparison can change the row class.
For $1\le z<\infty$,
\begin{equation}\label{eq:overlap}
\begin{aligned}
 \int_{A I_R\times\R} N_{r,A}^z\,da\,db
     &\lesssim_z A^{O_z(1)}m_r|R|,\\
 \int_{(A I_R\times\R)\cap E} N_{r,A}^z\,da\,db
     &\lesssim_z A^{O_z(1)}\delta|R|.
\end{aligned}
\end{equation}
The same bounds hold on exchanging rows and columns.
\end{lemma}
\begin{proof}
It suffices to use $k=\lceil z\rceil$ since the count is integer-valued.
For fixed $a$, expand its $k$th power and order the intersecting dilates
$AJ_1,\ldots,AJ_k$ by increasing length, allowing ties and repetitions.
The intersection has length at most $A|J_1|$, and its measure in $E_a$
is at most $CA^{10}r|J_1|$ by \eqref{eq:row-density} and $d_{J_1}\lesssim r$.
With $J_2$ fixed all possible $J_1$ are in $CAJ_2$, with length at
most $|J_2|$. Cover by $O(A)$ dyadic intervals of length $|J_2|$
and use \eqref{eq:packing}; the total length is $O(A|J_2|)$.
Iterating and applying \eqref{eq:class-measure} to the final sum proves the claim
since $r m_r=\delta$. The factor for ordering is at most $k!$.
\end{proof}

\subsection{Normalization for the local estimate}\label{s:size}
Assume \eqref{average} until Section~\ref{s:ibp}. Fix a row level
$r$ and a column level $u$ as in \eqref{classes}, and for $Q=I\times J$
write $\Pi_Q,\Pi'_Q$ for the associated projections. The following
bounds explain the normalization. At any point of $\B_Q$ in
\eqref{box}, consider the weighted matrix of $\Pi_Q H_s\Pi'_Q$
with the masses in \eqref{eq:masses}. Its absolute row and column
integrals are $O(r)$ and $O(u)$ by \eqref{eq:class-bounds} and
Gaussian decay. Its squared Hilbert--Schmidt norm is bounded by the
Gaussian measure of $E$, which is $O(\delta)$ by \eqref{average}.
Thus Schur's estimate and the Hilbert--Schmidt bound give
\[
 \|\Pi_Q H_s\Pi'_Q\|_{\op}\lesssim\sqrt{ru},
 \qquad
 \|\Pi_Q H_s\Pi'_Q\|_{\HS}\lesssim\sqrt\delta .
\]
Lemma~\ref{l:size} below proves these estimates, including the
stronger row bounds needed in Section~\ref{s:var}.

Since the operator norm is also bounded by the Hilbert--Schmidt norm,
we divide by a constant times the smaller of the two bounds. If that
scale is $d$, then the normalized matrix $U_Q$ has
$\|U_Q\|_{\HS}^2\lesssim\delta/d^2$. Choosing $\rho=d/\sqrt\delta$
gives $\rho^2\|U_Q\|_{\HS}^2\lesssim1$ as required for the energies.
For the other two edges, restricting an $L^q$ function to a proportion
$m$ of a square gives the factor $m^{1/2-1/q}$ in the normalized
$L^2$ average by H\"older's inequality. We use this power with the
proportions $m_r,m_u$ from \eqref{eq:class-measure}. Accordingly set
\begin{equation}\label{scales}
 d=\min(\sqrt{ru},\sqrt\delta),\quad
 \rho=\frac d{\sqrt\delta},\quad
 \beta=\frac12-\frac1q,\quad \Lr=1+\log(1/\rho).
\end{equation}
In contrast, the projections $\Pi_Q,\Pi'_Q$ depend on $Q=I\times J$.
Call $a$ active if $\Pi_Q(a)=1$ and $b$ active if $\Pi'_Q(b)=1$.
With $H_s$ the truncated testing function of \eqref{mask} and
$m_r=\delta/r$, $m_u=\delta/u$, put
\begin{equation}\label{eq:normalized}
 U_Q=\frac{\Pi_QH_s\Pi'_Q}{C_*d},\qquad
 B_Q=\frac{\Pi'_Q F}{m_u^\beta},\qquad C_Q=\frac{G\Pi_Q}{m_r^\beta}.
\end{equation}
Here $C_*$ is the absolute constant chosen in Lemma~\ref{l:size}.
Insert $(U_Q,B_Q,C_Q)$ into \eqref{eq:stars}. Only when $ru<\delta$,
equivalently $\rho<1$, do we also use the average \eqref{eq:sampled}
on $(U_Q,C_Q^*)$ and $(U_Q^*,B_Q)$.
The partitions \eqref{rowclasses} and their column analogues give
\begin{equation}\label{eq:reconstruct}
\mathcal Q_s(H_s,F,G)=
 \sum_{r,u} C_*d(m_r m_u)^\beta \mathcal Q_s(U_Q,B_Q,C_Q).
\end{equation}
Indeed each projection occurs twice in the product and is idempotent.
Since $E$ is a finite union of bounded rectangles, its slices are
constant on a finite interval partition in the other coordinate.
All the projections are constant there too. After common
refinement the kernels for all squares, levels, and times of a finite
system are therefore represented by the interval matrices of
Section~\ref{s:heat}.

In \eqref{box} the first two centres stay near $Q$ but $z_2$
is unrestricted. We measure the resulting growth by
\begin{equation}\label{normalgrowth}
 D_Q=1+\frac{|D|}{\ell_Q},\qquad D=z_0+z_1+z_2 .
\end{equation}
For a matrix $Z$ at row vertex $i$ remove the square root of the
row mass \eqref{eq:masses} before taking the supremum:
\begin{equation}\label{rownorm}
 \rr_Z(x)=\frac{\|\operatorname{row}_{I_x} Z\|_2}{\sqrt{\omega_i(I_x)}},
 \qquad \|Z\|_{\infty,2}=\sup_x\rr_Z(x).
\end{equation}
Here $I_x$ is the interval containing $x$, and $\rr_Z$ is zero outside
the partition. The corresponding column norm is $\rr_{Z^*}$.
If $K$ is a kernel with column vertex $j$, the triangle inequality gives
\begin{equation}\label{vector}
 \rr_{KZ}(x)\le\int |K(x,y)|\rr_Z(y)\dd\mu_j(y).
\end{equation}
Indeed the two square roots for the summation interval multiply to its
mass. In particular these bounds apply without a factor depending on
the number of intervals.

\begin{lemma}\label{l:size}
For an absolute choice of $C_*$, the matrices \eqref{eq:normalized} satisfy
\eqref{eq:local-size} throughout the enlarged region $\B_Q$ of \eqref{box},
for all four choices of rates in \eqref{rates}. Moreover,
\begin{equation}\label{sizes}
 \rho^2\|U_Q\|_{\HS}^2\lesssim1,\qquad
 \rr_{U_Q}\lesssim u^{-1/2},\qquad \rr_{U_Q^*}\lesssim r^{-1/2}.
\end{equation}
The same conclusions hold if $U_Q$ is replaced by any rectangular
step kernel of modulus at most $\Pi_Q\Pi'_Q\ind_E/(C_*d)$,
and if $B_Q,C_Q$ are restricted by the respective coordinate
projections. All kernels and projections are represented on a common
finite refinement as in Section~\ref{s:heat}.
\end{lemma}
\begin{proof}
The absolute row integral of $\Pi_Q\Pi'_Q\ind_E$ is at most
$C\min(r,m_u)=Cd^2/u$ with respect to $d\mu_1$.
For the first bound use \eqref{eq:class-bounds} in the active row and the Gaussian
upper bound $C\ell_Q^{-1}(1+\dist(b,J)/\ell_Q)^{-10}$.
For the second use the column version of \eqref{eq:class-measure} on $2^lJ$,
summing with Gaussian decay $Ce^{-c4^l}$ (enlarging the constant for
the central intervals). Similarly the column integral is at most
$Cd^2/r$. These are also bounds for the integrals of the squared
indicator. Thus \eqref{sizes} holds for rows and columns, and Schur's
estimate gives $\|U_Q\|_{\op}\le Cd/(C_*\sqrt{ru})\le C/C_*$.
The Gaussian integral of $\ind_E$ in the first two variables is
$O(\delta)$ by \eqref{average} on concentric dilates. This proves the
remaining bound, since $\rho^2\delta/d^2=1$.
Choose $C_*$ so large that $C/C_*\le1/2$ for both absolute integral
constants above as well. This choice will also serve in \eqref{eq:jt-bound}.

For $|a-z_0|,|c-z_2|\le A\ell_Q$ the point $(a,-a-c)$ belongs to
$C(A+D_Q)Q$: use $-a-c-z_1=-(a-z_0)-(c-z_2)-D$.
By \eqref{eq:class-measure} the part with $\Pi_Q(a)=1$ has area at most
$C(A+D_Q)^{C_1}m_r\ell_Q^2$. The $q$th power integral of $g$ on the
whole dilate is at most $C(A+D_Q)^2\ell_Q^2$ by \eqref{average}.
H\"older's inequality bounds the integral of $|g|^2$ on the indicated
part, divided by $\ell_Q^2$, by $C(A+D_Q)^{C_2}m_r^{1-2/q}$.
This power cancels $m_r^{-2\beta}$. Decompose the maximum of the two
distances into dyadic shells and sum with Gaussian decay to get
$\|C_Q\|_{\HS}\lesssim D_Q^{C_2}$. For $B_Q$ use $(-b-c,b)$ and $m_u$.
The powers $C_1,C_2$ can be fixed for all $q>2$. Since
$D_Q\sim 1+|D|/\sqrt{s}$ on $\B_Q$, this proves \eqref{eq:local-size}.
\end{proof}

For the scaled blocks $W_i$ and stars $R_i$ in \eqref{eq:stars} it follows
that $\rho^2\sum_i\|W_i\|_{\HS}^2\lesssim D_Q^{O(1)}$ and
$\|R_i\|_{\op}\lesssim D_Q^{O(1)}/\rho$. Use
$\Phi(x)\le x\Phi'(x)$ from \eqref{eq:phi} in \eqref{energies}, and
$0\le P_t-I\le I/3$ from \eqref{eq:resolvents} in \eqref{eq:sampled}. This gives
\begin{equation}\label{eq:energy-size}
\sum_i(e_i+e_i^{\mathrm{ed}})\lesssim\mathcal L_\rho D_Q^{O(1)},\qquad
 0\le \mathfrak F^{(q)}(X,Y)\le\tfrac13\|Y\|_{\mathrm{HS}}^2
 \lesssim D_Q^{O(1)}.
\end{equation}
The second estimate is needed only when $\rho<1$.

\smallskip\noindent\emph{Logarithmic growth on one edge.}
The logarithm in the first bound of \eqref{eq:energy-size} already
occurs on a tree consisting of $Q=[0,1)^2$ alone. Partition $[0,1)$
into intervals $I_j$ of dyadic length $\delta<1$ and take
\[
 E=\bigcup_j I_j\times I_j,\qquad H=\ind_E,\qquad
 F(b,c)=\ind_{[0,1)}(b)\ind_{[-2,0)}(c),\qquad G(c,a)=F(a,c).
\]
Since $|E|=\delta$ and $|f|,|g|\le1$ in \eqref{coord}, every square
containing $Q$ satisfies \eqref{average}. Fix $(\bz,s)\in\supp\chi_Q$
and one of the rates in \eqref{rates}, independently of $\delta$.
Choose constant radii with $\eps^2<s<L^2$ so that $H_s=H$.

For $a\in[0,1)$ and every dyadic $J\supseteq[0,1)$, the row
density in \eqref{eq:row-density} is exactly $\delta/|J|$.
The same holds for columns. Opening requires a strict inequality,
so at $Q$ the levels are $r=u=\delta$ and both projections are
the identity on $[0,1)$. Thus $m_r=m_u=1$, $d=\delta$ and
$\rho=\sqrt\delta$. By \eqref{eq:normalized} the weighted $B_Q$
is the rank-one matrix of $F$, with unique nonzero singular value
\[
 b_0=\bigl(\mu_1([0,1))\,\mu_2([-2,0))\bigr)^{1/2}>0
\]
independent of $\delta$. For the block $W_1=B_Q/\rho$, compare
the cubic expression with the actual edge energy in \eqref{energies}:
\[
 \rho^2(b_0/\rho)^3=\frac{b_0^3}{\rho},\qquad
 e_1^{\mathrm{ed}}=\rho^2\Phi(b_0^2/\rho^2)
 =2b_0^2\log(1/\rho)+O_{b_0}(1)
 \quad(\rho\downarrow0),
\]
by \eqref{eq:phi}. In particular the factor $\Lr$ cannot be replaced
by an absolute constant for this individual energy, even with $D_Q$
fixed. This example does not give a lower bound for the sum of
energy differences over a tree.

\section{Energy changes across squares and truncation radii}\label{s:path}

Integrating by parts will produce two differences of energies:
one between overlapping cutoffs, the other between the two
sides of a change in \eqref{mask}. In either case we need a
bound supported where the test changes. Lemma~\ref{l:change}
gives this bound with factor $\delta^{-1}$. The overlap and
endpoint estimates in Section~\ref{s:ibp} will supply the
compensating factor $\delta$.

\noindent\begin{minipage}{\linewidth}
\subsection{Quantities held fixed in a comparison}
Throughout this section we assume \eqref{average}.
Choose $r,u$ independently from
$\delta,2\delta,\ldots,1$. The table records which quantities can
change when two squares or two one-sided limits are compared.
\begin{center}
\small
\setlength{\tabcolsep}{4pt}
\renewcommand{\arraystretch}{1.13}
\begin{tabular}{@{}lll@{}}
\hline
Quantity & Determined by & Held fixed on\\
\hline
$\delta$ & Tree density bound \eqref{average} & The whole tree\\
$r,u$ & Choice of levels \eqref{classes} & One pair of levels\\
$m_r,m_u,d,\rho$ & $\delta,r,u$ in \eqref{classes}, \eqref{scales} & The tree at these levels\\
$\Pi_Q,\Pi'_Q$ & $E,Q,\delta,r,u$ and class rule & The side labelled by $Q$\\
$t_\nu,\pi_\nu$ & $q,\rho$ in \eqref{eq:nodes} & The tree at these levels\\
$\alpha^{(v)}$ & Vertex $v$ in \eqref{rates} & One heat operator and path\\
$\bz,s$ & Point of comparison & Both sides of a comparison\\
$Z_{r,u}$ & Tree, functions and levels \eqref{eq:majorant} & The tree at these levels\\
\hline
\end{tabular}
\end{center}
The function $Z_{r,u}$ is defined in the next subsection. The base rate
$\alpha^{\base}$ is used for the trace conversion in
\eqref{eq:mass-transfer}; no interpolation of rates occurs on a path.
\end{minipage}\par

\begin{figure}[htbp]
\centering
\begin{tikzpicture}[tht,x=.427cm,y=.427cm]
 \foreach \shift/\panel in {0/1,12/2,24/3}{
  \begin{scope}[shift={(\shift,0)}]
   \ifnum\panel=1
    \node[tht title] at (4,9.4) {(a) $Q$};
    \fill[thtrust!19] (0,2) rectangle (6,8);
    \draw[thtrust,line width=1.35pt] (-.45,2)--(-.45,8) (0,8.45)--(6,8.45);
   \fi
   \ifnum\panel=2
    \node[tht title] at (4,9.4) {(b) Common projections};
    \draw[thtgreen,line width=1.35pt] (-.45,2)--(-.45,6) (2,8.45)--(6,8.45);
   \fi
   \ifnum\panel=3
    \node[tht title] at (4,9.4) {(c) $Q'$};
    \fill[thtblue!16] (2,0) rectangle (8,6);
    \draw[thtblue,line width=1.35pt] (-.45,0)--(-.45,6) (2,8.45)--(8,8.45);
   \fi
   \fill[thtgreen!26] (2,2) rectangle (6,6);
   \draw[step=1,black!26,line width=.28pt] (0,0) grid (8,8);
   \draw[black!60] (0,0) rectangle (8,8);
   \ifnum\panel=1 \draw[thtrust,tht open] (0,2) rectangle (6,8);\fi
   \ifnum\panel=3 \draw[thtblue,tht open] (2,0) rectangle (8,6);\fi
   \draw[thtgreen,line width=1pt] (2,2) rectangle (6,6);
   \foreach \i/\j in {0/6,1/4,1/2,2/7,2/4,3/3,3/5,3/0,4/2,4/6,5/4,5/1,6/2,7/5,7/0,7/7}{
    \node[tht point,minimum size=3pt] at (\i+.5,\j+.5) {};
   }
   \ifnum\panel=1 \node at (4,-1.04) {$\Pi_QH_s\Pi'_Q$};\fi
   \ifnum\panel=2 \node at (4,-1.04) {$\widehat\Pi H_s\widehat\Pi'$};\fi
   \ifnum\panel=3 \node at (4,-1.04) {$\Pi_{Q'}H_s\Pi'_{Q'}$};\fi
  \end{scope}}
 \draw[->,line width=.9pt] (8.44,4)--(10.98,4);
 \draw[->,line width=.9pt] (22.98,4)--(20.44,4);
\end{tikzpicture}
\caption{Testing matrices for two neighbours. Rows correspond to $a$,
columns to $b$; the bars mark the active rows and columns.
Dots indicate $E$ in all three panels. Only dots in the shaded
regions can contribute. In (a), the dots in the shaded region
outside the central square represent $\D_0$ in \eqref{fixedset}.}
\label{fig:projections}
\end{figure}
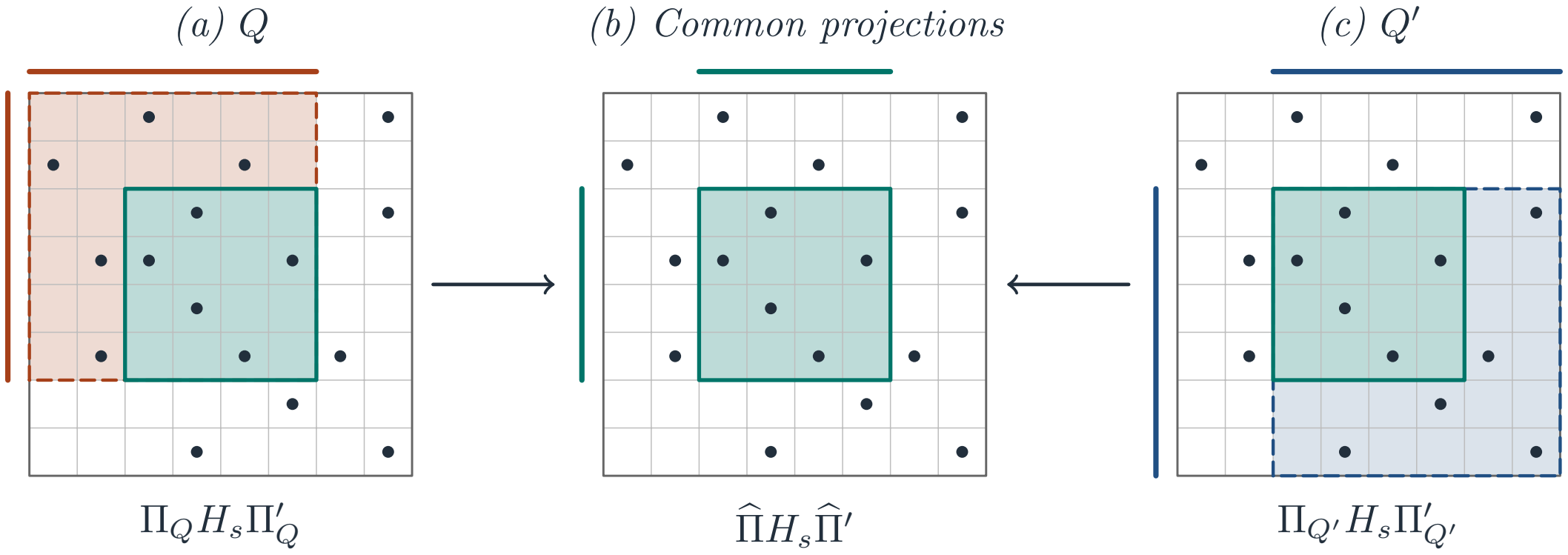

\smallskip\noindent\emph{Spatial comparisons.}
For neighbours $Q,Q'$ in one tree we work at a point
\[
 (\bz,s)\in\supp\chi_Q\cap\supp\chi_{Q'}
     \subset\B_Q\cap\B_{Q'}
\]
with the same rates $\alpha=\alpha^{(v)}$ and levels $(r,u)$
on both sides. The two row projections in
\eqref{classes} need not agree, nor need the two column projections.
Their intersections are
\[
 \widehat\Pi=\Pi_Q\Pi_{Q'},\qquad \widehat\Pi'=\Pi'_Q\Pi'_{Q'} .
\]
Starting from $Q$, move $U_Q$ along the line segment to
$\widehat\Pi H_s\widehat\Pi'/(C_*d)$, keeping $B_Q,C_Q$ fixed.
Then restrict the rows of $B_Q$ to $\widehat\Pi'$ and the columns of
$C_Q$ to $\widehat\Pi$. Starting from $Q'$ gives the same final triple.
For the first step on the $Q$ side use the fixed set
\begin{equation}\label{fixedset}
 \D_0=E\cap\{\Pi_Q=\Pi'_Q=1\}
 \cap\big(\{\Pi_Q\ne \Pi_{Q'}\}\cup\{\Pi'_Q\ne \Pi'_{Q'}\}\big).
\end{equation}
It contains every position of the testing matrix that can change
on this side, for every $s$. This independence of $s$ is needed in
the summation leading to \eqref{interior}.
Figure~\ref{fig:projections} shows a possible arrangement of the
active sets after a common reordering of the row and column atoms.
The middle panel is reached from either side before any deletion
on the other two edges.

\smallskip\noindent\emph{Temporal comparisons.}
At a squared radius $\lambda$ keep the square $Q$ fixed and require
\begin{equation}\label{eq:event-domain}
 (\bz,\lambda)\in\B_Q,\qquad\text{that is,}\qquad
 (z_0,z_1)\in\operatorname{int}(CQ),\quad
 c_1\ell_Q^2<\lambda<c_2\ell_Q^2 .
\end{equation}
There is no restriction on $z_2$. Take the one-sided limits of the
\emph{mask} \eqref{mask}. Form both weighted matrices using the
same masses \eqref{eq:masses} at $s=\lambda$ and the same
$\alpha^{(v)}$. This agrees with taking the one-sided limits of the
matrices because the masses are continuous. Join the two kernels by
\[
 X_h=\frac{\Pi_Q\big((1-h)H_{\lambda-}+hH_{\lambda+}\big)\Pi'_Q}{C_*d},
 \qquad 0\le h\le1 .
\]
The projections and $B_Q,C_Q$ remain fixed. Put
\begin{equation}\label{evtset}
 \D_\lambda=\{H_{\lambda-}\ne H_{\lambda+}\},\qquad
 \D_0=\D_\lambda\cap\{\Pi_Q=\Pi'_Q=1\}.
\end{equation}
For either comparison let $X=X_h$ denote the testing kernel on the
$Q$ side and let a dot denote differentiation in $h$. Then
\begin{equation}\label{eq:segment}
|X(a,b)|\le\frac{\Pi_Q(a)\Pi'_Q(b)\ind_E(a,b)}{C_*d},\qquad
 |\dot X(a,b)|\le\frac{2\,\ind_{\mathcal D_0}(a,b)}{C_*d}
\end{equation}
with reversed variables for $X^*$. Both endpoint masks have modulus
at most $\ind_E$, even when some cells open as others close.
The segment consists of step kernels on one finite partition.
Since the point of comparison belongs to $\B_Q$, Lemma~\ref{l:size}
applies for every $h$ with the same $C_*$. In particular
\begin{equation}\label{eq:path-inverse}
 \|X_h\|_{\op}\le1,\qquad
 0\le tX_hX_h^*\le\tfrac14 I,\qquad
 I\le (I-tX_hX_h^*)^{-1}\le\tfrac43 I
 \quad(0<t\le\tau).
\end{equation}
The last two inequalities are used only for $\rho<1$, with
$\tau=\rho^{2/q}/4$ as in \eqref{eq:resolvents}; they also hold for
$X_h^*$. The pointwise bound \eqref{eq:segment} alone would not suffice.
For example, take a single unit square $Q$, a small dyadic $\delta$,
and $H=\ind_E$ on a concentric square $E$ of side $\delta^2$.
On $E$ the row and column densities are $\delta^2<\eta\delta$, so
$r=u=d=\delta$. If the mask opens at $\lambda=\delta^6$ and
$(z_0,z_1)$ is the centre of $E$, the new testing matrix has rank
one. Its norm is the product of the square roots of the Gaussian
masses of the two sides of $E$, divided by $C_*\delta$, and is
therefore asymptotic to $(C_*\delta)^{-1}$ as $\delta\downarrow0$.
For $q=3$ the only node is $t=\delta^{1/3}/4$, so
$t\|X_1\|_{\op}^2>1$ for small $\delta$. Along $X_h=hX_1$ the
inverse would become singular. Condition \eqref{eq:event-domain}
excludes precisely this mismatch of scales and is enforced by
$\chi_Q(\bz,\lambda)$ in the jump integral. No path is taken between
different tree normalizations.

\subsection{A single majorant on the testing set}
Recall the row $E_a$ from \eqref{eq:row-density} and the functions $f,g$ on
the $(a,b)$ plane from \eqref{coord}. We localize both at the root $R$:
\begin{equation}\label{rootweight}
 (\widetilde f,\widetilde g)(a,b)
 =\frac{(f,g)(a,b)}{(1+\dist_\infty((a,b),R)/\ell_R)^4}.
\end{equation}
Splitting at distances $2^l\ell_R$ and using \eqref{average} at $R$ yields
$\|\widetilde f\|_q^q+\|\widetilde g\|_q^q\lesssim
 |R|(1+\sum_{l\ge0}2^{(2-4q)l})$.
Define
\begin{equation}\label{slice}
 Z_r(a,b)^2=\sup_{K'\ni b}
 \frac{\int_{K'}|\widetilde g(a,v)|^2\,dv}{|K'|+r^{-1}|E_a\cap K'|},
\end{equation}
where the supremum is over bounded intervals of positive length.
Rational endpoints give the same supremum by approximation, so the
function is measurable. Define $Z'_u$ by interchanging the coordinates,
replacing $r$ by $u$, and using $\widetilde f$ on slices of fixed
$b$ (that is, integrating in $a$). The polynomial loss in passing
from a slice to the square is measured by
\begin{equation}\label{eq:spatial-weight}
 \Omega_Q(a,b)=
 \left[\left(1+\frac{\dist(a,I)}{\ell_Q}\right)
       \left(1+\frac{\dist(b,J)}{\ell_Q}\right)D_Q\right]^{10},
 \qquad Q=I\times J,
\end{equation}

\begin{lemma}\label{l:slice}
We have $\|Z_r\|_{L^q(E)}\lesssim_q (r|R|)^{1/q}$.
For almost every $a$ with $\Pi_Q(a)=1$ and every $b$, on the
region $\B_Q$ of \eqref{box},
\begin{equation}\label{eq:slice-bound}
\left(\int |G(c,a)|^2\gamma_{\alpha_2s}(c-z_2)\,dc\right)^{1/2}
 \lesssim\Omega_Q(a,b)Z_r(a,b).
\end{equation}
There are identical assertions for $Z'_u$ and $F$. In particular,
\begin{equation}\label{eq:majorant}
Z_{r,u}(a,b)=m_r^{1/q}Z_r(a,b)+m_u^{1/q}Z'_u(a,b),\qquad
 \|Z_{r,u}\|_{L^q(E)}\lesssim_q(\delta|R|)^{1/q}.
\end{equation}
\end{lemma}
\begin{proof}
At fixed $a$ let $d\nu=(1+r^{-1}\ind_{E_a})\,db$.
The square in \eqref{slice} is the maximal function relative to $\nu$
of $|\widetilde g|^2\,db/d\nu$. Apply Lemma~\ref{l:max} at $q/2>1$,
using $\ind_{E_a}db\le r\,d\nu$ and $db/d\nu\le1$, then integrate in $a$.

For \eqref{eq:slice-bound}, split $|c-z_2|/\ell_Q$ into a central interval and
dyadic shells of outer radius $2^l$. On each shell put
\[
 B_l=2^l+D_Q+\frac{\dist(a,I)+\dist(b,J)}{\ell_Q}.
\]
The interval $K'=CB_lJ$ contains both $b$ and every $-a-c$ from
the shell, since $-a-c-z_1=-(a-z_0)-(c-z_2)-D$.
By \eqref{eq:row-density} and \eqref{eq:class-bounds},
$\nu(K')\lesssim B_l^{10}\ell_Q$. On the same shell
$|g(a,-a-c)|\lesssim B_l^4|\widetilde g(a,-a-c)|$, by \eqref{rootweight} and $Q\subseteq R$.
Thus the square root of the contribution is bounded by
$Ce^{-c_14^l} B_l^9 Z_r(a,b)$, with a harmless constant on the central
interval. Since $B_l\lesssim 2^l\Omega_Q(a,b)^{1/10}$ by
\eqref{eq:spatial-weight}, summation gives \eqref{eq:slice-bound}. The other direction
uses slices with $b$ fixed. Finally $m_r r=m_u u=\delta$ by
\eqref{classes}, which proves \eqref{eq:majorant}.
\end{proof}
In particular $Z_{r,u}$ is one function for the entire tree and pair $(r,u)$.
It does not vary with the square, Gaussian centres, variance rates,
scale or position on a segment.

\subsection{The first variation of the resolvent energy}\label{s:var}
The sampling scale chosen in Section~\ref{s:res} now has a
second use. The factor $t$ gained by differentiating a resolvent
offsets the loss $\rho^{-2/q}$ in \eqref{eq:jt-bound}.

Work on the $Q$ side of a spatial comparison on
$\supp\chi_Q\cap\supp\chi_{Q'}$, or of a temporal comparison subject
to \eqref{eq:event-domain}. Fix $(\bz,s)$, with $s=\lambda$ in the
second case, and a rate vector $\alpha^{(v)}$ from \eqref{rates}.
All norms and masses below refer to this same choice. Suppose
$ru<\delta$, so \eqref{scales} gives $d=\sqrt{ru}$ and
$\rho=\sqrt{ru/\delta}$.
Take $X$ to be the varying testing matrix and $Y=C_Q^*$ from
\eqref{eq:normalized}. For $0<t\le\rho^{2/q}/4$ recall from \eqref{eq:resolvents} that
\[
 P_t=(I-tXX^*)^{-1},\qquad F_t(X,Y)=\tr\bigl(Y^*(P_t-I)Y\bigr).
\]
By \eqref{eq:path-inverse} the inverse is uniformly bounded along
the segment. Write $J_t=X^*P_tY$. Differentiating with
$Y$ and all masses fixed gives
$\dot P_t=tP_t(\dot X X^*+X\dot X^*)P_t$. Hence
\begin{equation}\label{eq:first-variation}
d_X F_t[\dot X]=2t\Rea\langle P_tYJ_t^*,\dot X\rangle.
\end{equation}
The resolvent identity also gives
\begin{equation}\label{eq:jt-identity}
J_t=X^*Y+tX^*XJ_t ,
\end{equation}
\begin{equation}\label{eq:pt-identity}
P_tY=Y+tXJ_t .
\end{equation}

We will estimate $J_t$ in the normalized row norm \eqref{rownorm}.
For the measures $d\mu_i$ of \eqref{eq:masses} set
$G_2(a)=(\int |G(c,a)|^2\dd\mu_2(c))^{1/2}$, the left side of
\eqref{eq:slice-bound}. Jensen's inequality for $d\mu_2$ gives
\begin{equation}\label{eq:gaussian-slice}
\|G_2\|_{L^q(d\mu_0)}
 \le \left(\iint|G(c,a)|^q\,d\mu_2(c)d\mu_0(a)\right)^{1/q}
 \lesssim D_Q^{h_1} .
\end{equation}
For the second inequality repeat the change $(a,c)\mapsto(a,-a-c)$
in Lemma~\ref{l:size}, this time without the projection. Before taking the
$q$th root the integral is at most
$C\sum_{A=1,2,4,\ldots}e^{-cA^2}(A+D_Q)^2$ by \eqref{average}.
Here and below $h_1$ in a polynomial weight is an absolute exponent which
may be increased.

If $\Pi'_Q(b)=1$, the column version of \eqref{eq:class-bounds} gives
$\int\ind_E(a,b)\dd\mu_0(a)\lesssim u$. Since
$Y=\Pi_Q G^*/m_r^\beta$, the row bound \eqref{vector},
the support bound \eqref{eq:segment}, \eqref{eq:gaussian-slice} and H\"older give
\[
 \rr_{X^*Y}(b)\le
 \frac{\int\ind_E(a,b)G_2(a)\dd\mu_0(a)}{C_*d m_r^\beta}
 \lesssim\frac{D_Q^{h_1}}{C_*}\frac{u^{1-1/q}}{d m_r^\beta}.
\]
The left side vanishes if $\Pi'_Q(b)=0$. Substituting
$m_r=\delta/r$ and $\beta=1/2-1/q$ from \eqref{classes} and
\eqref{scales} gives
\begin{equation}\label{eq:row-scaling}
\frac{u^{1-1/q}}{dm_r^\beta}
 =\sqrt{\frac{u}{\delta}}\,\rho^{-2/q}.
\end{equation}
By Lemma~\ref{l:size} and \eqref{vector}, the norms of left
multiplication by $X$ and $X^*$ on the corresponding row spaces are
at most $Cr/(C_*d)$ and $Cu/(C_*d)$, respectively.
Thus
\[
 t\|X^*XZ\|_{\infty,2}\le
 \frac{C^2 t ru}{C_*^2 d^2}\|Z\|_{\infty,2}
 \le\tfrac12\|Z\|_{\infty,2}.
\]
Apply \eqref{eq:jt-identity}, absorb the last term and use \eqref{eq:row-scaling} to obtain
\begin{equation}\label{eq:jt-bound}
\|J_t\|_{\infty,2}\lesssim D_Q^{h_1}
       \sqrt{\frac{u}{\delta}}\,\rho^{-2/q}.
\end{equation}
On the set $\D_0$ from \eqref{fixedset} or \eqref{evtset}, use
the slice bound \eqref{eq:slice-bound} for the first term of \eqref{eq:pt-identity}
and \eqref{eq:jt-bound} for the second. This gives
\[
 \rr_{P_tY}(a)\lesssim m_r^{-\beta}\Omega_Q(a,b)Z_r(a,b)
 +tD_Q^{h_1}\frac r d\sqrt{\frac u\delta}\,\rho^{-2/q}.
\]
Since $(r/d)\sqrt{u/\delta}=m_r^{-1/2}$ and $t\rho^{-2/q}\le1/4$,
\begin{equation}\label{eq:pt-bound}
\mathsf r_{P_tY}(a)\lesssim
 \Omega_Q(a,b)^{h_1} m_r^{-1/2}\bigl(1+m_r^{1/q}Z_r(a,b)\bigr).
\end{equation}
This is where the upper bound on the sampling scale in \eqref{eq:resolvents}
is used. It holds for every node in the lower bound \eqref{eq:resolvent-lower}.

We spell out the passage from \eqref{eq:first-variation} to a kernel integral.
Let $I,J$ be intervals in the common refinement at vertices $0,1$.
Write $\dot X(a,b)$ for the kernel value on $I\times J$ and
$(\dot X)_{IJ}$ for the corresponding matrix coefficient. By
\eqref{eq:masses} and \eqref{rownorm}, for $(a,b)\in I\times J$,
\[
\begin{aligned}
 |(\dot X)_{IJ}|&=\sqrt{\omega_0(I)\omega_1(J)}\,|\dot X(a,b)|,\\
 |(P_tYJ_t^*)_{IJ}|
 &\le \sqrt{\omega_0(I)\omega_1(J)}\,
       \rr_{P_tY}(a)\rr_{J_t}(b).
\end{aligned}
\]
The second line is Cauchy--Schwarz in the column space at vertex $2$.
The product contains exactly the mass $\omega_0(I)\omega_1(J)$ of the
rectangle. Summing over all rectangles, then applying \eqref{eq:segment}
in \eqref{eq:first-variation}, bounds the absolute derivative by
\[
 \frac{4t}{C_*d}\int_{\D_0}
 \rr_{P_tY}(a)\rr_{J_t}(b)\dd\mu_0(a)\dd\mu_1(b).
\]
By \eqref{eq:jt-bound}--\eqref{eq:pt-bound} and the exact cancellation
\[
 \frac td\sqrt{\frac u\delta}\rho^{-2/q}m_r^{-1/2}
   =\delta^{-1}t\rho^{-2/q}\le(4\delta)^{-1},
\]
integration along the segment gives
\begin{equation}\label{eq:sample-change}
|\Delta F_t|
 \lesssim \delta^{-1}\int_{\mathcal D_0}
 \Omega_Q(a,b)^{h_1}(1+m_r^{1/q}Z_r(a,b))\,d\mu_0(a)d\mu_1(b).
\end{equation}
For the other pair, $(X,Y)=(U^*,B_Q)$, exchange $a,b$ and $r,u$
and use $Z'_u$ in place of $Z_r$. By Lemma~\ref{l:sample}
the weights in \eqref{eq:sampled} sum to one, so averaging preserves
the same bound.

\subsection{The common bound for the energy differences}

\begin{lemma}\label{l:change}
Assume \eqref{average}. Fix the levels $(r,u)$, the rates
$\alpha^{(v)}$ in \eqref{rates} and the point $(\bz,s)$.
For a spatial comparison require
$(\bz,s)\in\supp\chi_Q\cap\supp\chi_{Q'}$ with $Q,Q'$ in the same tree.
For a jump require $s=\lambda$ and \eqref{eq:event-domain}.
Let $e$ be a star or edge energy \eqref{energies}, or, if $ru<\delta$,
one of the two averages \eqref{eq:sampled} formed from
\eqref{eq:normalized}. Let $\Delta e$ denote the change on the $Q$
side of \eqref{eq:segment}, with $B_Q,C_Q$ and the masses
\eqref{eq:masses} fixed. Then
\begin{equation}\label{eq:energy-change}
 |\Delta e|
 \lesssim \frac1\delta
 \int_{\mathcal D_0}\Omega_Q(a,b)^{h_1}(1+Z_{r,u}(a,b))\,d\mu_0(a)d\mu_1(b).
\end{equation}
Here $\Omega_Q$ is the polynomial weight in \eqref{eq:spatial-weight}, and
$Z_{r,u}=m_r^{1/q}Z_r+m_u^{1/q}Z'_u$ is the common majorant in
\eqref{eq:majorant}. The integration set is given by \eqref{fixedset} for
neighbours and by \eqref{evtset} for a jump in $s$.
\end{lemma}
\begin{proof}
It remains to treat the spectral energies. Along the segment
\eqref{eq:segment}, write $R_0=[X,C_Q^*/\rho]$ and differentiate
in the path parameter, keeping the masses fixed. The column of
$R_0$ corresponding to a varying coefficient belongs to $X$ alone,
whereas its row contains both blocks. By \eqref{eq:rank-path},
\[
 |\dot e_0|\le 4\rho^2\iint
 |\dot X(a,b)|\,\rr_{X^*}(b)
 \bigl(\rr_X(a)+\rho^{-1}\rr_{C_Q^*}(a)\bigr)
 \dd\mu_0(a)\dd\mu_1(b).
\]
Indeed, on $I\times J$ the row of $R_0$ and the column of $X$ supply,
by \eqref{rownorm}, the factor
$\sqrt{\omega_0(I)\omega_1(J)}$. The matrix coefficient of
$\dot X$ contributes the same factor, giving the two measures in
the display. For star $1$ take the adjoint and interchange the two
coordinates, replacing $C_Q^*$ by $B_Q$. Star $2$ is unchanged.
For a single edge only the pure testing term can vary.
By \eqref{sizes}, \eqref{eq:segment} and \eqref{eq:slice-bound},
the integrands on $\D_0$ are thus bounded, up to
$C\Omega_Q^{h_1}$, by
\[
 \frac{\rho^2}{d\sqrt{ru}}+
 \frac{\rho^2 m_r^{-\beta}}{d\rho\sqrt r}Z_r
 +\frac{\rho^2 m_u^{-\beta}}{d\rho\sqrt u}Z'_u .
\]
No rank condition is imposed along this path. In both density regimes,
\[
 \frac{\rho^2\delta}{d\sqrt{ru}}=\frac d{\sqrt{ru}}\le1,\qquad
 \frac{\rho^2\delta m_r^{-\beta}}{d\rho\sqrt r}=m_r^{1/q},\qquad
 \frac{\rho^2\delta m_u^{-\beta}}{d\rho\sqrt u}=m_u^{1/q}.
\]
These bounds and \eqref{eq:sample-change} yield \eqref{eq:energy-change}.
\end{proof}

\begin{lemma}\label{l:delete}
Under the spatial hypotheses of Lemma~\ref{l:change}, first restrict
the testing matrix to the common projections of Section~\ref{s:path}.
Deleting the excess columns of $C_Q$ or rows of
$B_Q$ leaves both resolvent energies unchanged when $ru<\delta$.
For each spectral
energy the cost of deleting the excess columns of $C_Q$ is at most
\begin{equation}\label{eq:deletion}
 C\Lr D_Q^{h_1} m_r^{-2\beta}
 \iint \ind_{\{\Pi_Q=1,\,\Pi_{Q'}=0\}}(a)|G(c,a)|^2\,d\mu_0(a)d\mu_2(c).
\end{equation}
For a partial deletion restrict the integral to the columns actually
removed. For $B_Q$ interchange the two directions.
\end{lemma}
\begin{proof}
For the affected resolvent pair one has $X^*\Delta Y=0$, so \eqref{eq:resolvents}
is unchanged. In star $0$ the corresponding rows of $U$ already vanish,
so deleting the columns of $C_Q$ deletes whole rows of that star. In
star $2$ it deletes whole columns. Use $R_i^*R_i$ for row deletion and
$R_iR_i^*$ for column deletion. The Gram matrix decreases by a positive
semidefinite matrix whose trace is the squared Hilbert--Schmidt norm
of the removed part. Apply \eqref{eq:gram-deletion} and the bound
$\log(1+\|R_i\|_{\op})\lesssim\Lr D_Q^{h_1}$ used in \eqref{eq:energy-size}.
The factor $\rho^2$ in \eqref{energies} cancels the square of
$1/\rho$ in \eqref{eq:stars}. The same argument applies to the
single edge and to the other deletion.
\end{proof}

\section{Summing over scales by integration by parts}\label{s:ibp}

We fix one pair of density levels. A separate size estimate
for every square would count the area of the root once per
generation. Instead, the finite integration by parts identity
\eqref{eq:finite-identity} lets us sum differences of energies.
We apply Section~\ref{s:path} inside the tree and a separate
area bound at its boundary.

Fix a finite tree $\T$ with root $R$ and choose $a_\T,b_\T>0$ and
$\delta=\delta_\T=2^{-K_\T}$ so that \eqref{average} holds for
$f/a_\T,g/b_\T$. For Proposition~\ref{p:tree} take $a_\T=b_\T=1$;
the stopping construction in Section~\ref{s:stopping} uses the
values in \eqref{rootconstants}. Throughout this section form
\eqref{eq:normalized} with
$F/a_\T,G/b_\T$ in place of $F,G$. When a sum over $r,u$ occurs,
both run independently over $\delta,2\delta,\ldots,1$.
Recall from \eqref{classes} and \eqref{scales} that
\[
 m_r=\delta/r,\quad m_u=\delta/u,\quad
 d=\min(\sqrt{ru},\sqrt\delta),\quad \rho=d/\sqrt\delta,\quad
 \beta=1/2-1/q .
\]
\begin{proposition}[One pair of density levels]\label{p:pair}
Let $\T$ and its normalizing constants be as above, let $q>2$,
and fix $r,u\in\{\delta,2\delta,\ldots,1\}$. For the normalized
kernels \eqref{eq:normalized} one has
\begin{equation}\label{eq:pair-bound}
 \sum_{Q\in\T}\iint\chi_Q w_0|\Q_s(U_Q,B_Q,C_Q)|
              \dd\bz\,\frac{ds}{s}
 \le C_q q\rho^{-1/q}\bigl(1+\log(1/\rho)\bigr)|R|.
\end{equation}
The constant $C_q$ is independent of $\delta,r,u$, the depth of the
tree, the interval partitions and the values and number of
truncation radii. It is bounded by an absolute constant for $q\ge3$.
\end{proposition}

The proof occupies Sections~\ref{s:one-local}--\ref{s:one-end}.
First we integrate the local estimate \eqref{eq:local-odd} against a partition
of unity on the full grid, extending the energies by zero outside
the tree. The resulting spatial differences, jumps and cutoff errors
are estimated separately. In particular, the proof never compares
normalizations from different trees.

\subsection{Local domination for a fixed pair}\label{s:one-local}
Fix the pair $(r,u)$ in Proposition~\ref{p:pair}.
We group three indices into $\xi=(v,i,\iota)$. Here
$v\in\{0,1,2\}$ selects the variance rates in \eqref{rates},
$i\in\{0,1,2\}$ selects the vertex in \eqref{eq:heat-op}, and
$\iota\in\{0,1\}$ selects the normal weight in \eqref{wind}.
In particular,
\begin{equation}\label{eq:heat-index}
 \mathcal P_\xi=\mathcal P_i^{\alpha^{(v)},\iota},\qquad
 w_\xi=\gamma_{\kappa_\iota s}(D),\qquad \mathcal P_\xi^*w_\xi=0 .
\end{equation}
The adjoint is relative to $d\bz\,ds$. The base rates do not occur here.

\smallskip\noindent\emph{Energies on a square.}
The levels, hence also $\rho$, remain fixed throughout the proof.
For $Q\in\T$ write the terms of \eqref{eq:dissipation} using
\eqref{energies} and \eqref{eq:sampled}, with the same $\sigma$ as in
Proposition~\ref{p:local}:
\begin{equation}\label{eq:single-level}
 e_{\xi,Q}(r,u)
 =
 \begin{cases}
 e_i+e_i^{\mathrm{ed}},& \iota=1,\\
 \sigma\mathfrak F^{(q)}(U_Q,C_Q^*),& \iota=0,\ i=0,\ \rho<1,\\
 \sigma\mathfrak F^{(q)}(U_Q^*,B_Q),& \iota=0,\ i=1,\ \rho<1,\\
 0,&\text{otherwise}.
 \end{cases}
\end{equation}
All matrices in a given term use $\alpha^{(v)}$. The nodes and
weights in \eqref{eq:nodes} are fixed on the tree. To extend the
energy smoothly in the centre and scale variables between successive
events, choose $0\le\eta_Q\le1$ smooth in $(z_0,z_1,s)$, equal to
one on a neighbourhood of the projection of $\supp\chi_Q$, with
compact support inside the projection of $\B_Q$. This is possible by
\eqref{chi}--\eqref{box}. Put
\begin{equation}\label{eq:zero-energy}
 V_{\xi,Q}(\bz,s)=
 \begin{cases}
 \eta_Q(z_0,z_1,s)e_{\xi,Q}(r,u),&Q\in\T,\ (\bz,s)\in\B_Q,\\
 0,&\text{otherwise}.
 \end{cases}
\end{equation}
In particular we never evaluate a resolvent outside its domain.
On $\supp\chi_Q$ both one-sided values of $V_{\xi,Q}$ agree with
the corresponding values of $e_{\xi,Q}$, and no derivative of
$\eta_Q$ occurs there. For intersecting supports the same assertion
holds for both squares in the tree.

The subscript $\ac$ denotes classical differentiation between
successive squared radii. By Lemma~\ref{l:size}, the same unweighted
kernels satisfy \eqref{eq:local-size} in all four weightings.
Thus \eqref{eq:local-odd} gives, off the event times and for $Q\in\T$,
\begin{equation}\label{eq:local-domination}
 0\le \chi_Q\frac{w_0}{s}|\Q_s(U_Q,B_Q,C_Q)|
 \le Cq\rho^{-1/q}\chi_Q
         \sum_\xi w_\xi(\mathcal P_\xi V_{\xi,Q})_{\ac}.
\end{equation}
The sum over $\xi$ on the support of $\chi_Q$ is the sum of the
three dissipations in \eqref{eq:dissipation}. Nonnegativity is needed
only for this sum, not for the individual terms.

\subsection{Integration by parts on the finite tree}
\begin{figure}[htbp]
\centering
\begin{tikzpicture}[tht]
 \begin{scope}[scale=.955]
  \node[tht title] at (2.50,4.18) {(a) A spatial interface};
  \fill[thtblue!10] (0,0) rectangle (2.4,3.2);
  \fill[thtgreen!13] (2.4,0) rectangle (4,3.2);
  \draw[tht grid,step=.8cm] (0,0) grid (4.8,3.2);
  \draw[black!45] (0,0) rectangle (4.8,3.2);
  \draw[thtblue,line width=.8pt] (0,0) rectangle (2.4,3.2);
  \draw[thtgreen,line width=.8pt] (2.4,0) rectangle (4,3.2);
  \draw[thtrust,tht open] (4,0)--(4,3.2);
  \node at (1.2,3.54) {$\T$};
  \node at (3.2,3.54) {$\T'$};
  \node at (4.4,3.54) {$\mathcal{G}^c$};
  \node at (2,2.0) {$Q$};
  \node at (2.8,2.0) {$Q'$};
  \draw[thtink,line width=.75pt] (1.6,1.6) rectangle (2.4,2.4)
                         (2.4,1.6) rectangle (3.2,2.4);
  \draw[thtrust,line width=1.45pt] (2.4,1.6)--(2.4,2.4);
  \draw[thtink,line width=.75pt] (3.2,.8) rectangle (4,1.6)
                         (4,.8) rectangle (4.8,1.6);
  \node at (3.6,1.2) {$S$};
  \node at (4.4,1.2) {$S'$};
  \node at (2.4,-.48) {one generation};
 \end{scope}
 \begin{scope}[xshift=6.88cm]
  \node[tht title] at (2.8,3.992) {(b) A common event time};
  \draw[tht axis] (0,0)--(5.86,0) node[right] {$s$};
  \draw[tht guide] (2.85,-.08)--(2.85,3.5);
  \node[below] at (2.85,-.08) {$\lambda$};
  \foreach \a/\b/\lev/\n in {.55/2.85/2.92/1,2.85/5.17/2.08/2,1.21/2.85/1.24/3,.82/4.6/.40/4}{
    \node[left] at (0,\lev) {$A_{\n}$};
    \draw[thtblue,line width=1.5pt] (\a,\lev)--(\b,\lev);
    \foreach \xx in {\a,\b} \node[tht hollow,draw=thtblue] at (\xx,\lev) {};
  }
  \foreach \lev/\sign in {2.92/-,2.08/+,1.24/-}
    \node[tht hollow,draw=thtrust] at (2.85,\lev) {};
  \node[right=3pt,text=thtrust] at (2.85,2.92) {$-$};
  \node[left=3pt,text=thtrust] at (2.85,2.08) {$+$};
  \node[right=3pt,text=thtrust] at (2.85,1.24) {$-$};
 \end{scope}
\end{tikzpicture}
\caption{Left: two adjacent trees at one generation. The pair $Q,Q'$
contributes the $Q$ side in the identity for $\T$ and the $Q'$ side
in that for $\T'$. For $S,S'$ only the side in $\T'$ occurs;
$\mathcal G$ is the union of the square labels. Right: the open
intervals in \eqref{mask} on four cells. The three changes at
$\lambda$ produce one jump of the energy, with both signs included.}
\label{fig:interfaces}
\end{figure}
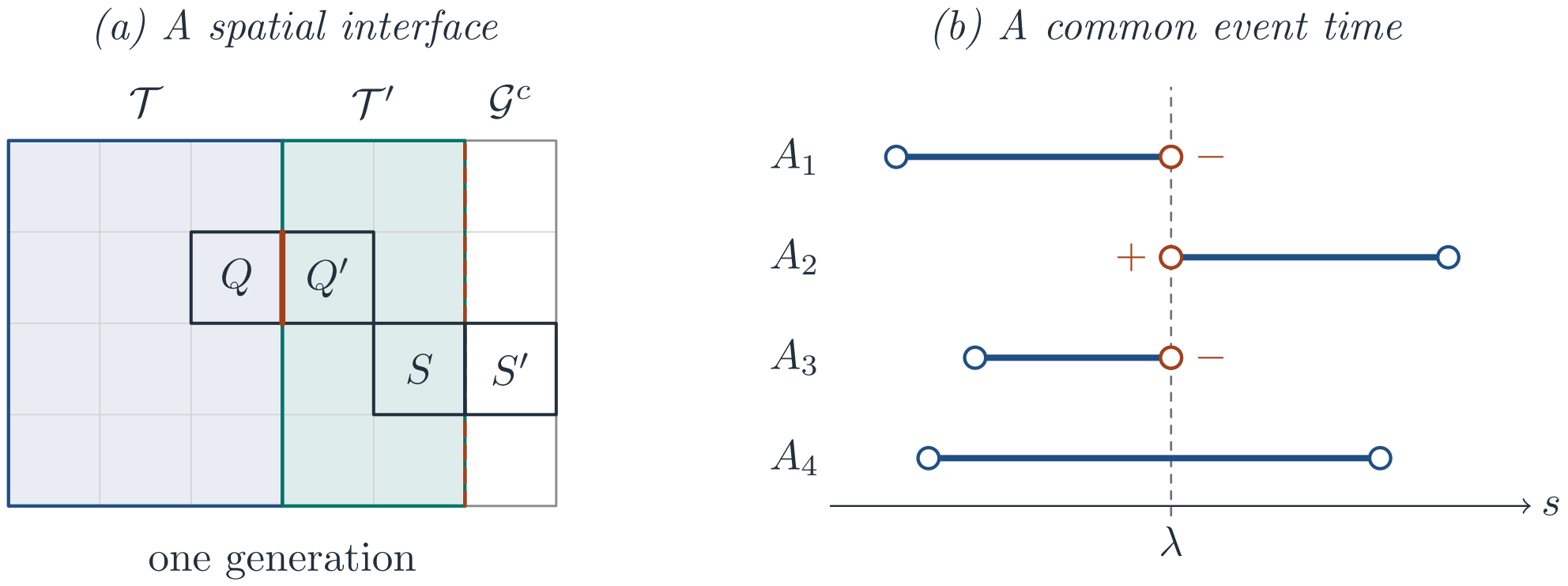

Let $\A_{\rm end}$ be the set of distinct values taken by $\eps^2$
and $L^2$ in \eqref{mask}. For the extension \eqref{eq:zero-energy} set
\[
 \Delta_\lambda V_{\xi,Q}(\bz)
 =V_{\xi,Q}(\bz,\lambda+)-V_{\xi,Q}(\bz,\lambda-).
\]
This is one jump for all changes at $\lambda$. Values assigned at
that single time do not affect integrals in $ds$.
Since $\chi_Q$ in \eqref{chi} does not restrict $z_2$, we first
truncate this coordinate. Let $\zeta$ be an even smooth function
equal to one on $[-1,1]$, vanishing off $[-2,2]$ and nonincreasing on
$[0,\infty)$. Put $\zeta_\Xi=\zeta(z_2/\Xi)$, $\Xi>0$. We integrate
the sum on the right of \eqref{eq:local-domination} with this cutoff:
\begin{equation}\label{cutintegral}
 \mathcal I_\Xi=\sum_{Q\in\D}\iint\zeta_\Xi\chi_Q
       \sum_\xi w_\xi(\mathcal P_\xi V_{\xi,Q})_{\ac}\dd\bz\dd s .
\end{equation}
The two kernels below are the adjoint applied to a single cutoff and
the corresponding antisymmetric difference:
\begin{equation}\label{cutkernels}
 K_{\xi,Q}^\Xi=\mathcal P_\xi^*(\zeta_\Xi w_\xi\chi_Q),\qquad
 K_{\xi;Q,Q'}^\Xi=\chi_{Q'}K_{\xi,Q}^\Xi-\chi_QK_{\xi,Q'}^\Xi .
\end{equation}
Then for every finite $\Xi$,
\begin{equation}\label{eq:finite-identity}
\boxed{\ \mathcal I_\Xi=\mathcal S_\Xi+\mathcal J_\Xi+\mathcal R_\Xi\ } ,
\end{equation}
where the spatial, jump and cutoff terms are, respectively,
\begin{align}
 \mathcal S_\Xi&=\tfrac12\sum_\xi\sum_{Q,Q'\in\D}
 \iint K_{\xi;Q,Q'}^\Xi(V_{\xi,Q}-V_{\xi,Q'})\dd\bz\dd s,\label{space}\\
 \mathcal J_\Xi&=2\sum_\xi\sum_{Q\in\D}\sum_{\lambda\in\A_{\rm end}}
 \int_{\R^3}(\zeta_\Xi w_\xi\chi_Q)(\bz,\lambda)
             \Delta_\lambda V_{\xi,Q}(\bz)\dd\bz,\label{jumps}\\
 \mathcal R_\Xi&=\sum_\xi\iint \mathcal P_\xi^*(\zeta_\Xi w_\xi)
       \Big(\sum_{Q\in\D}\chi_Q V_{\xi,Q}\Big)\dd\bz\dd s.\label{rem}
\end{align}
The pairs in \eqref{space} are ordered. Only neighbours, at least one
of which belongs to $\T$, contribute. The number of such pairs is
finite. Figure~\ref{fig:interfaces} illustrates the distinction
between the two types of boundary terms.

\par\medskip\noindent\begin{minipage}{\linewidth}
\noindent\textbf{Terms in the finite identity.}\enspace
The following bounds refer to the integral of the dissipation,
before multiplication by $q\rho^{-1/q}$ in \eqref{eq:local-domination}.
We first remove the normal cutoff with the finite data fixed.
The remaining bounds are uniform in the depth.
\begin{center}
\small
\setlength{\tabcolsep}{4pt}
\renewcommand{\arraystretch}{1.15}
\begin{tabular}{@{}lll@{}}
\hline
Contribution & Estimate used & Bound\\
\hline
Normal cutoff & Gaussian decay, \eqref{eq:cutoff-derivative} & $o(1)$ as $\Xi\to\infty$\\
Spatial changes of the test & Lemma~\ref{l:change} and \eqref{eq:overlap-local} & $C_q|R|$\\
Deletion on the other edges & Lemma~\ref{l:delete} and \eqref{eq:overlap-local} & $C_q\Lr|R|$\\
Jumps of the truncation radii & Endpoint count, \eqref{eq:event-sum} & $C_q|R|$\\
Exterior of the tree & Boundary packing, \eqref{eq:boundary-area} & $C\Lr|R|$\\
\hline
\end{tabular}
\end{center}
Here $\Lr=1+\log(1/\rho)$. The second, third and fifth rows
partition the spatial estimate: on an interior pair the test is
restricted first, and the other two edges are restricted only
afterwards. The fourth row concerns time jumps alone.
\end{minipage}\par

\smallskip\noindent\emph{Proof of \eqref{eq:finite-identity}.}
Between successive events the unweighted matrices are constant.
Positive diagonal multiplication on both sides preserves rank, so
the smoothness argument following \eqref{eq:mass-chain} applies to the spectral
energies. The resolvents are smooth as well. Since the time derivative
in \eqref{eq:heat-op} is $-2\partial_s$, we have in distributions
\[
 \mathcal P_\xi V_{\xi,Q}=(\mathcal P_\xi V_{\xi,Q})_{\ac}
 -2\sum_{\lambda\in\A_{\rm end}}\Delta_\lambda V_{\xi,Q}\,\delta_\lambda .
\]
Pairing with $\zeta_\Xi w_\xi\chi_Q$ and using
\eqref{cutintegral}--\eqref{cutkernels} gives
$\mathcal I_\Xi-\mathcal J_\Xi=\sum_{\xi,Q}\iint V_{\xi,Q} K_{\xi,Q}^\Xi\dd\bz\dd s$.
This fixes both the sign and the factor two. There are no terms at zero
or infinity in time, by compact support in $0<s<\infty$. At fixed $\xi$,
the locally finite partition of unity gives
\begin{align*}
 \sum_Q K_{\xi,Q}^\Xi V_{\xi,Q}
 &=\sum_{Q,Q'}\chi_{Q'} K_{\xi,Q}^\Xi(V_{\xi,Q}-V_{\xi,Q'})\\
 &\quad+\mathcal P_\xi^*(\zeta_\Xi w_\xi)\sum_{Q'}\chi_{Q'}V_{\xi,Q'} .
\end{align*}
Interchanging $Q,Q'$ and averaging proves \eqref{eq:finite-identity}.
Restricting the partition to $\T$ would omit the exterior boundary.
Even on the full grid the last term above generally does not vanish
at finite $\Xi$.

\subsection{Removing the normal cutoff}
Recall that $D=z_0+z_1+z_2$, and that $\xi=(v,i,\iota)$ in
\eqref{eq:heat-index}. The weight $w_\xi$ depends spatially only on $D$.
Since $\mathcal P_\xi^*w_\xi=0$, the product rule in \eqref{eq:heat-op} gives
\begin{equation}\label{eq:cutoff-derivative}
\begin{aligned}
 \mathcal P_\xi^*(\zeta_\Xi w_\xi)
 ={}&\alpha_2^{(v)}\zeta_\Xi''w_\xi\\
 &+\left[2\alpha_2^{(v)}
 -\bigl(\tfrac{16}{5}+\kappa_\iota\bigr)\ind_{\{i\ne2\}}\right]
          \zeta_\Xi'\partial_D w_\xi .
 \end{aligned}
\end{equation}
Primes here are derivatives in $z_2$. The mixed derivative involves
$z_2$ exactly once if $i\ne2$ and never if $i=2$. Thus the absolute
value in \eqref{eq:cutoff-derivative} is bounded by
\[
 C\ind_{\{\Xi\le|z_2|\le2\Xi\}}
 (\Xi^{-2}w_\xi+\Xi^{-1}|\del_D w_\xi|).
\]
Keep $\T,r,u$ and the finite event set fixed. On the relevant
supports $z_0,z_1$ are bounded and $s$ lies in a compact subinterval
of $(0,\infty)$.
With $\Lr=1+\log(1/\rho)$ and $D_Q=1+|D|/\ell_Q$ from
\eqref{scales} and \eqref{normalgrowth}, the size estimates
\eqref{eq:energy-size} give, for an absolute $B$,
\begin{equation}\label{eq:cutoff-growth}
 |e_{\xi,Q}(r,u)|\lesssim\Lr D_Q^B\qquad\text{on }\supp\chi_Q .
\end{equation}
For large $\Xi$ one has $|D|\ge|z_2|/2$ on the displayed annulus.
By \eqref{eq:cutoff-growth} the integrand of each term of \eqref{rem}
is then bounded by $C(1+|z_2|)^{B+1}e^{-c z_2^2}$ there, with constants
allowed to depend on the fixed finite data. Thus $\mathcal R_\Xi\to0$.
Likewise each term of
$K_{\xi,Q}^\Xi-\zeta_\Xi \mathcal P_\xi^*(w_\xi\chi_Q)$ contains a derivative of
$\zeta_\Xi$ and tends to zero after pairing. Dominated convergence in the
remaining terms, including both one-sided limits at the finitely many
events, gives $\mathcal S_\Xi\to\mathcal S$, $\mathcal J_\Xi\to\mathcal J$,
where we put $\zeta_\Xi=1$ in \eqref{space} and \eqref{jumps}.
By \eqref{eq:local-domination} we may use monotone convergence on the left after
summing in $\xi$. Thus
\begin{equation}\label{eq:full-identity}
\begin{aligned}
 \mathcal I
 &:=\sum_{Q\in\T}\iint\chi_Q
       \sum_\xi w_\xi(\mathcal P_\xi V_{\xi,Q})_{\mathrm{ac}}\,d\mathbf z\,ds\\
 &=\lim_{\Xi\to\infty}\mathcal I_\Xi
 =\mathcal S+\mathcal J .
 \end{aligned}
\end{equation}
This step uses no separate integrability of the signed summands on the
left. Uniform estimates for the right-hand side are proved next; no
uniform rate of convergence in $\Xi$ is required.

\subsection{Neighbours within one tree and changes of radii}
Set $\zeta_\Xi=1$ in \eqref{cutkernels} and omit the superscript $\Xi$.
The derivative bounds for \eqref{chi}, the identity $\mathcal P_\xi^*w_\xi=0$
and Gaussian differentiation imply
\begin{equation}\label{eq:neighbour-kernels}
\begin{aligned}
 |\mathcal P_\xi^*(w_\xi\chi_Q)|
 &\lesssim s^{-1}\gamma_{2\kappa_\iota s}(D)
             \ind_{\operatorname{supp}\chi_Q},\\
 |K_{\xi;Q,Q'}|
 &\lesssim s^{-1}\gamma_{2\kappa_\iota s}(D)
             \ind_{\operatorname{supp}\chi_Q\cap\operatorname{supp}\chi_{Q'}} .
 \end{aligned}
\end{equation}
Fix $\xi$ as well as $\T,r,u$ in this subsection, and write
$e_Q=e_{\xi,Q}(r,u)$ as in \eqref{eq:single-level}. On the intersection
of two supports with $Q,Q'\in\T$, \eqref{eq:zero-energy} gives
$V_{\xi,Q}-V_{\xi,Q'}=e_Q-e_{Q'}$. At an event we integrate only
over $\{\bz:(\bz,\lambda)\in\supp\chi_Q\}$; products with $\chi_Q$
are understood as zero off this set. We prove separately
\begin{align}
 \sum_{\substack{Q,Q'\in\T\\Q\sim Q'}}
 \iint |K_{\xi;Q,Q'}|\,|e_Q-e_{Q'}|\dd\bz\dd s
 &\lesssim_q \Lr |R|,\label{interior}\\
 \sum_{Q\in\T}\sum_{\lambda\in\A_{\rm end}}
 \int(w_\xi\chi_Q)(\bz,\lambda)|\Delta_\lambda e_Q|\dd\bz
 &\lesssim_q |R|.\label{events}
\end{align}

\subsubsection*{Changes of the testing matrix}
For \eqref{interior} use the two paths to the common projections
of Section~\ref{s:path}. The support in \eqref{eq:neighbour-kernels}
places the same $(\bz,s)$ in both enlarged regions. For
\eqref{events} there is one segment at $s=\lambda$;
$\chi_Q(\bz,\lambda)\ne0$ implies \eqref{eq:event-domain}.
In either case the rates $\alpha^{(v)}$ and the matrices $B_Q,C_Q$
are fixed on the $Q$ side. Form $Z_{r,u}$ in \eqref{eq:majorant} from
$g/b_\T,f/a_\T$. For a spatial comparison the set $\D_0$ in
\eqref{fixedset} is independent of $s$. For a jump we write
$\D_0(\lambda)$ for the projected set in \eqref{evtset}.
For a spatial comparison, multiply \eqref{eq:energy-change} by the second bound
in \eqref{eq:neighbour-kernels}. After integration in $(z_0,z_1,D)$
and in $ds/s$, the cost on the $Q$ side is at most
\begin{equation}\label{eq:variation-sum}
 \frac{C_q}{\delta}
 \sum_{A=1,2,4,\ldots} A^{O(1)}e^{-cA^2}
  \int_{\D_0\cap CAQ}(1+Z_{r,u}).
\end{equation}
For an event, multiply \eqref{eq:energy-change} by $w_\xi\chi_Q$ at $s=\lambda$.
Keeping the time support gives
\begin{equation}\label{eq:event-sum}
\begin{aligned}
 &\int (w_\xi\chi_Q)(\bz,\lambda)|\Delta_\lambda e_Q|\dd\bz\\
 &\quad\le
 \frac{C_q}{\delta}\,
 \ind_{\{c_1\ell_Q^2<\lambda<c_2\ell_Q^2\}}
 \sum_{A=1,2,4,\ldots} A^{O(1)}e^{-cA^2}
  \int_{\D_0(\lambda)\cap CAQ}(1+Z_{r,u}).
\end{aligned}
\end{equation}
In \eqref{eq:variation-sum} and \eqref{eq:event-sum} we have
$s\asymp\ell_Q^2$ on the support. Integration in $D$ against the
normal Gaussian absorbs every fixed power of $D_Q$. Each of the two remaining
Gaussian densities is bounded by $C\ell_Q^{-1}$ times a Gaussian in
the distance to the appropriate interval divided by $\ell_Q$.
The area of the centre region cancels the two inverse lengths. Splitting
$(a,b)$ into $CQ$ and successive dyadic dilates now gives
the two bounds, since $\Omega_Q$ in \eqref{eq:spatial-weight} grows
only polynomially there. The spatial $ds/s$ integral is bounded.
At an event the time derivative has already produced the point mass
in \eqref{jumps}; there is no $s^{-1}$ factor or time integration.

If $\Pi_Q\ne\Pi_{Q'}$ in \eqref{fixedset}, the interval $J$ belongs
to the family $\mathcal J_r(a)$ of \eqref{switchfamily}. For fixed
$a,J$ there are $O(A)$ intervals $I$ of the same generation with
$a\in CAI$, and each $Q$ has boundedly many neighbours. Thus, up to
powers of $A$, the required bound is for
$\delta^{-1}\int_{E\cap CAR}(1+Z_{r,u})N_{r,CA}$.
Here $N_{r,CA}(a,b)=\sum_{J\in\mathcal J_r(a)}\ind_{CAJ}(b)$.
Restricting the two estimates of \eqref{eq:overlap} to $CAR$ gives,
for $1\le z<\infty$,
\begin{equation}\label{eq:overlap-local}
 \int_{E\cap CAR}N_{r,CA}^z\lesssim_z A^{O_z(1)}\delta|R|,
 \qquad
 \int_{CAR}N_{r,CA}^z\lesssim_z A^{O_z(1)}m_r|R|.
\end{equation}
Take $z=1$ for the constant term. For $Z_{r,u}$, use H\"older's inequality
with $z=q/(q-1)$ in the first bound and \eqref{eq:majorant}. This gives
$C_q A^{O_q(1)}|R|$. The column comparison uses the same argument with
$u$ and reversed coordinates. Subadditivity on the union in
\eqref{fixedset} gives the sum of the two bounds. Since
$\sum_{A=1,2,4,\ldots} A^B e^{-cA^2}<\infty$ for every fixed $B$,
the part of \eqref{interior} due to these segments is $O_q(|R|)$.

\subsubsection*{Simultaneous events}
Recall from \eqref{evtset} that
$\D_\lambda=\{H_{\lambda-}\ne H_{\lambda+}\}$ before projection.
Since \eqref{mask} selects a single interval at each point,
$\sum_\lambda\ind_{\D_\lambda}\le2\ind_E$.
The whole change at each time is estimated along one segment.
In \eqref{eq:event-sum} enlarge $\D_0(\lambda)$ to $\D_\lambda$.
For fixed $\lambda$ the admissible side lengths belong to
$(\sqrt{\lambda/c_2},\sqrt{\lambda/c_1})$, which contains only a
bounded number of dyadic lengths. At each such length the dilates
$CAQ$ have multiplicity $O(A^2)$. Consequently
\[
 \sum_{Q\in\T}\sum_{\lambda\in\A_{\rm end}}
 \ind_{\{c_1\ell_Q^2<\lambda<c_2\ell_Q^2\}}\,\ind_{\D_\lambda}\ind_{CAQ}
 \lesssim A^2\ind_{E\cap CAR}.
\]
By \eqref{average} and \eqref{eq:majorant},
\[
 \int_{E\cap CAR}(1+Z_{r,u})
 \le |E\cap CAR|+|E\cap CAR|^{1-1/q}\|Z_{r,u}\|_{L^q(E)}
 \lesssim_q A^2\delta|R|.
\]
This cancels $\delta^{-1}$ in \eqref{eq:event-sum}; summing the
Gaussian series proves \eqref{events}. The counting is local to this
tree and this pair of levels.

\subsubsection*{Deletion on the two remaining edges}
After restricting the testing matrix, remove the excess rows or
columns on each side. The final three matrices agree. In \eqref{eq:deletion}
an excess column of $C_Q$ requires $\Pi_Q(a)=1$ and $\Pi_{Q'}(a)=0$,
hence $J\in\mathcal J_r(a)$. The bound for this deletion is
\[
 C\Lr D_Q^B m_r^{-2\beta}
 \iint\ind_{\{J\in\mathcal J_r(a)\}}|G(c,a)/b_\T|^2\dd\mu_0(a)\dd\mu_2(c).
\]
By \eqref{coord}, $G(c,a)=g(a,-a-c)$. Change variables from $c$ to
$b=-a-c$, so $b-z_1=-(a-z_0)-(c-z_2)-D$. With $s\sim\ell_Q^2$,
\begin{align*}
 &\int_{(z_0,z_1)\in CQ}D_Q^B\gamma_{2\kappa_\iota s}(D)
  \gamma_{\alpha_0^{(v)}s}(a-z_0)\gamma_{\alpha_2^{(v)}s}(c-z_2)\dd\bz\\
 &\hspace{25mm}\lesssim
  \exp\big(-c_0\dist((a,b),Q)^2/\ell_Q^2\big).
\end{align*}
Indeed the distance is at most a constant times
$\ell_Q+|a-z_0|+|c-z_2|+|D|$. Use half of each Gaussian exponent for this
bound and integrate the rest in $(z_0,z_2,D)$, with unit Jacobian.
After \eqref{eq:neighbour-kernels}, integration in $ds/s$, and the same count of $I$,
use the second bound of \eqref{eq:overlap-local} on $CAR$. Since
$2\beta=1-2/q$ by \eqref{scales}, we obtain
\begin{align*}
 m_r^{-2\beta}\int_{CAR}|g/b_\T|^2N_{r,CA}
 &\le m_r^{-2\beta}\|g/b_\T\|_{L^q(CAR)}^2
                   \|N_{r,CA}\|_{L^{q/(q-2)}(CAR)}\\
 &\lesssim_q A^{O_q(1)}m_r^{-2\beta+1-2/q}|R|
 =A^{O_q(1)}|R|,
\end{align*}
where \eqref{average} bounds the $L^q$ norm. Deleting rows
of $B_Q$ uses $f/a_\T$ and $m_u$ in the same way. Gaussian decay sums
these bounds over $A$ and proves \eqref{interior}.

\subsection{The boundary and completion of the proof}\label{s:one-end}
If $Q\in\T$ and $Q'\notin\T$, the extension in \eqref{eq:zero-energy}
makes the difference in \eqref{space} equal to $V_{\xi,Q}$.
Since $K_{\xi;Q',Q}=-K_{\xi;Q,Q'}$, the two orders of the pair
give equal contributions; the factor $1/2$ counts the pair once.
For $\del_\D\T=\{Q\in\T:Q\sim Q'\text{ for some }Q'\notin\T\}$
we claim that
\begin{equation}\label{eq:boundary-area}
\sum_{Q\in\partial_{\mathcal D}\mathcal T}|Q|
 \lesssim |R_{\mathcal T}|.
\end{equation}
In fact neighbours disjoint from $R=R_\T$ force $Q$ into a strip of
width $O(\ell_Q)$ along $\del R$, of area $O(2^{-k}|R|)$ at generation
$k$ below $R$. Neighbours containing $R$ affect boundedly many generations.
Every other missing neighbour lies in a maximal missing dyadic subsquare
$S$ of $R$, including those below the last generation. These $S$ are
disjoint. By the ancestor condition $Q$ cannot lie in $S$, and
$\ell_Q\lesssim\ell_S$. If $Q$ contains $S$, only boundedly many ancestors
are possible. Otherwise $Q$ lies within $O(\ell_Q)$ of $\del S$;
at side $2^{-k}\ell_S$, $k\ge0$, the total area is $O(2^{-k}|S|)$.
The remaining comparable scales cost $O(|S|)$. Summing in $k$ and
using $\sum_S|S|\le|R|$ proves \eqref{eq:boundary-area}.

By \eqref{eq:cutoff-growth} and \eqref{eq:neighbour-kernels}, for
each such pair and each $\xi$,
\[
 \iint |K_{\xi;Q,Q'}V_{\xi,Q}|\dd\bz\dd s
 \lesssim\Lr|Q|.
\]
Indeed the moments of $D_Q$ against the normal Gaussian are bounded,
the region of the first two centres has area $O(|Q|)$, and the
$ds/s$ integral has bounded length in $\log s$. Bounded degree and
\eqref{eq:boundary-area} give a total cost $O(\Lr|R|)$, including
the largest and smallest generations. There is no additional term
from a truncation in time.

\begin{proof}[Conclusion of the proof of Proposition~\ref{p:pair}]
The two terms of \eqref{eq:full-identity} satisfy
\[
 |\mathcal S|\lesssim_q \Lr|R|,\qquad
 |\mathcal J|\lesssim_q |R|
\]
by \eqref{interior}, the boundary estimate just proved, and
\eqref{events}. There are only $18$ choices of $\xi$ in
\eqref{eq:heat-index}. Integrating \eqref{eq:local-domination} and
using $\Lr\ge1$ gives
\[
 \sum_{Q\in\T}\iint\chi_Q w_0|\Q_s(U_Q,B_Q,C_Q)|
             \dd\bz\,\frac{ds}{s}
 \le Cq\rho^{-1/q}\mathcal I
 \lesssim_q q\rho^{-1/q}\Lr|R|.
\]
The uniformity for $q\ge3$ is verified in Section~\ref{s:uniform}.
\end{proof}

\section{Summing the density levels and proving Theorem A}\label{s:sum}

Proposition~\ref{p:pair} bounds a single pair $(r,u)$
independently of the number of generations. It remains to recover
the density power in \eqref{tree}. We first restore the factors
removed in \eqref{eq:normalized}, then sum over the pairs with a
given product $ru$. The critical product is $ru=\delta$.

\subsection{Reconstruction and finite families of trees}
We retain the tree normalizations of Section~\ref{s:ibp} and let
$r,u$ vary. The coefficients for reconstruction and for
the estimate after integration by parts are, respectively,
\begin{equation}\label{coeff}
 c_\T(r,u)=C_*a_\T b_\T d(m_rm_u)^\beta,\qquad
 \Lambda_\T(r,u)=q\rho^{-1/q}c_\T(r,u).
\end{equation}
Restoring $a_\T,b_\T$ in \eqref{eq:reconstruct} gives
\begin{equation}\label{eq:reconstruct-tree}
 \Q_s(H_s,F,G)
 =\sum_{r,u}c_\T(r,u)\,\Q_s(U_Q,B_Q,C_Q).
\end{equation}
Applying the triangle inequality to \eqref{eq:reconstruct-tree} and
then using \eqref{eq:pair-bound} gives
\begin{equation}\label{eq:tree-before-density}
 \sum_{Q\in\T}\iint\chi_Qw_0|\Q_s(H_s,F,G)|\dd\bz\,\frac{ds}s
 \lesssim_q |R|\sum_{r,u}\Lambda_\T(r,u)\Lr .
\end{equation}
The factor $q\rho^{-1/q}$ is included only once, in $\Lambda_\T$.
For a finite family $\F$ of trees disjoint as sets of square labels, write
$\mathcal G=\bigsqcup_{\T\in\F}\T$. Roots may overlap. Adding
\eqref{eq:tree-before-density} yields
\begin{equation}\label{eq:forest-sum}
 \sum_{Q\in\mathcal G}\iint\chi_Qw_0|\Q_s(H_s,F,G)|
                                    \dd\bz\,\frac{ds}s
 \lesssim_q\sum_{\T\in\F}|R_\T|
         \sum_{r,u}\Lambda_\T(r,u)\Lr .
\end{equation}
Each inner sum uses only the parameters of its own tree.

\smallskip\noindent\emph{Interfaces between trees.}
At fixed $\Xi$ the identity \eqref{eq:finite-identity} is linear in
the zero extensions \eqref{eq:zero-energy}. It holds, in particular, for
\begin{equation}\label{eq:summed-energy}
 V^{\F}_{\xi,Q}=\sum_{\T\in\F}\sum_{r,u}
              \Lambda_\T(r,u)V_{\xi,Q}^{\T,r,u}.
\end{equation}
At a pair $Q,Q'$ in distinct trees, each extension contributes
on just one side. Estimating the two boundaries separately gives
\begin{equation}\label{eq:interface-triangle}
 |V^{\F}_{\xi,Q}-V^{\F}_{\xi,Q'}|
 \le |V^{\F}_{\xi,Q}|+|V^{\F}_{\xi,Q'}|.
\end{equation}
If $Q'\notin\mathcal G$, the second term vanishes. The factor
$1/2$ in \eqref{space} accounts for both orders, and the time jumps
occur only in \eqref{jumps}; see Figure~\ref{fig:interfaces}.
All these sums are finite, so removal of the normal cutoff commutes
with their addition. The grid is enlarged only after \eqref{eq:forest-sum}.

\subsection{Uniform constants for large exponents}\label{s:uniform}
Before summing the density levels, we verify that the implicit
constant in \eqref{eq:forest-sum} is absolute for $q\ge3$. This is
where the quantitative assertion of Proposition~\ref{p:pair}
enters the proof of Theorem~\ref{thm:quant}.

First, the matrix and Gaussian estimates from \eqref{eq:phi}
through \eqref{eq:wide-bound} have no dependence on $q$.
In \eqref{eq:nodes}, $m=2N-1$ with $N=\lceil(q-1)/2\rceil$.
The loss $m^2$ in \eqref{eq:interpolation} yields the factor $q$ in \eqref{eq:local-odd},
already included in $\Lambda_\T(r,u)$ in \eqref{coeff}.
The weights sum to one, so averaging the differentiated terms and
the errors costs no factor $N$. In \eqref{eq:packing}
and \eqref{eq:class-measure} all geometric constants are fixed. In Lemma~\ref{l:size}
and \eqref{eq:gaussian-slice}, H\"older's inequality raises these constants to powers
in $[0,1]$; all exponents in the polynomial bounds are bounded absolutely.
Thus $C_*,C_0,h_0$ and then $\sigma$ can be fixed independently of $q$.

Second, the estimate preceding \eqref{slice} is uniform, since the sum
of $2^{(2-4q)l}$ is bounded. In Lemma~\ref{l:slice} the maximal
exponent is $q/2\ge3/2$, for which Lemma~\ref{l:max} is uniform. The
absorption in \eqref{eq:jt-bound} uses only the absolute row and column bounds.
In \eqref{eq:overlap-local} the exponents needed are $1$, $q/(q-1)\le3/2$ and
$q/(q-2)\le3$. The counting functions are integer-valued, so their
first three integer moments suffice. All Gaussian sums therefore
involve only fixed polynomial powers. This proves the asserted
uniformity in \eqref{eq:pair-bound} and \eqref{eq:forest-sum}.

\subsection{Summation along the density diagonals}
\begin{proof}[Proof of Proposition~\ref{p:tree}]
We sum the coefficients in \eqref{eq:tree-before-density}. Write
$\delta=2^{-K}$, $r=\delta 2^m$, $u=\delta 2^n$
with $0\le m,n\le K$. By \eqref{classes} and \eqref{scales},
$m_r=2^{-m}$, $m_u=2^{-n}$ and $\rho^2=\min(1,2^{m+n-K})$.
Substituting these values and $\beta=1/2-1/q$ in \eqref{coeff} gives
\begin{equation}\label{eq:diagonal-coeff}
\frac{\Lambda_\T(r,u)}
 {C_*q\,a_{\mathcal T}b_{\mathcal T}\delta^{1-1/q}}
 =
 \begin{cases}
 2^{-(K-m-n)/(2q)},&m+n<K,\\
 2^{-\beta(m+n-K)},&m+n\geq K .
 \end{cases}
\end{equation}
The logarithmic factor $\Lr=1+\log(1/\rho)$ is
$1+(K-m-n)(\log 2)/2$ in the first case and $1$ in the second.
For $0\le l\le K$ each diagonal $m+n=K\pm l$ contains exactly
$K-l+1$ pairs; the diagonal $l=0$ is counted only in the second sum.
For example, at $K=8$ the $81$ pairs split into $36$ below the
critical diagonal, $9$ on it and $36$ above it. As
Figure~\ref{fig:layers} illustrates, it is the distance in the
index $m+n$, not the size of either index alone, that governs the
decay.

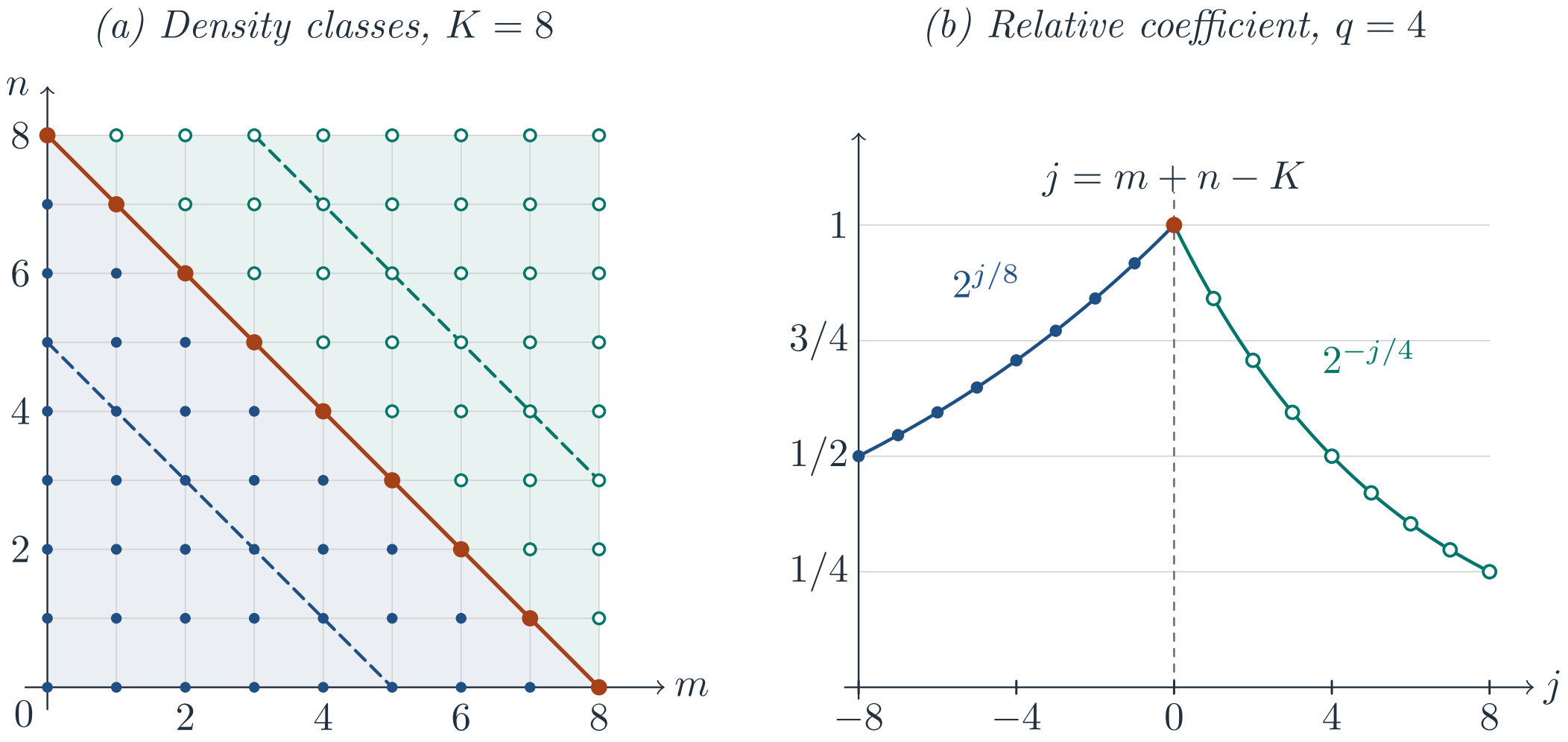
\begin{figure}[htbp]
\centering
\begin{tikzpicture}[tht]
 \begin{scope}[x=.612cm,y=.612cm]
  \node[tht title] at (4,9.56) {(a) Density classes, $K=8$};
  \fill[thtblue!9] (0,0)--(8,0)--(0,8)--cycle;
  \fill[thtgreen!9] (8,8)--(8,0)--(0,8)--cycle;
  \draw[tht grid,step=1] (0,0) grid (8,8);
  \draw[tht axis] (-.32,0)--(8.95,0) node[right] {$m$};
  \draw[tht axis] (0,-.32)--(0,8.71) node[left=2pt] {$n$};
  \foreach \i in {2,4,6,8}{
    \node[below] at (\i,-.1) {$\i$};
    \node[left] at (-.1,\i) {$\i$};
  }
  \node[below left] at (-.05,-.05) {$0$};
  \draw[thtrust,line width=1pt] (0,8)--(8,0);
  \draw[thtblue,tht open] (0,5)--(5,0);
  \draw[thtgreen,tht open] (3,8)--(8,3);
  \foreach \i in {0,...,8}{
   \foreach \j in {0,...,8}{
    \ifnum\numexpr\i+\j\relax<8
     \fill[thtblue] (\i,\j) circle[radius=1.36pt];
    \else
     \ifnum\numexpr\i+\j\relax=8
       \fill[thtrust] (\i,\j) circle[radius=2.05pt];
     \else
       \draw[thtgreen,fill=white,line width=.65pt] (\i,\j) circle[radius=1.44pt];
     \fi
    \fi
   }}
 \end{scope}
 \begin{scope}[xshift=10.0cm,x=.35cm,y=4.1cm]
  \node[tht title] at (0,1.428) {(b) Relative coefficient, $q=4$};
  \foreach \t/\lab in {.25/{1/4},.5/{1/2},.75/{3/4},1/1}{
   \draw[tht grid] (-8,\t)--(8,\t);
   \node[left] at (-8,\t) {$\lab$};
  }
  \draw[tht axis] (-8.35,0)--(9.12,0) node[right] {$j$};
  \draw[tht axis] (-8,-.025)--(-8,1.2);
  \draw[tht guide] (0,0)--(0,1.07);
  \foreach \i in {-8,-4,0,4,8}{
    \draw (\i,.014)--(\i,-.014) node[below] {$\i$};
  }
  \draw[thtblue,line width=.85pt] plot[domain=-8:0,samples=40] (\x,{2^(\x/8)});
  \draw[thtgreen,line width=.85pt] plot[domain=0:8,samples=40] (\x,{2^(-\x/4)});
  \foreach \i in {1,...,8}{
   \fill[thtblue] (-\i,{2^(-\i/8)}) circle[radius=1.55pt];
   \draw[thtgreen,fill=white,line width=.7pt] (\i,{2^(-\i/4)}) circle[radius=1.6pt];
  }
  \fill[thtrust] (0,1) circle[radius=2.05pt];
  \node[text=thtblue] at (-4.76,.882) {$2^{j/8}$};
  \node[text=thtgreen] at (4.94,.718) {$2^{-j/4}$};
  \node[above] at (0,1.04) {$j=m+n-K$};
 \end{scope}
\end{tikzpicture}
\caption{Summing \eqref{eq:diagonal-coeff} by diagonals. Below the solid diagonal,
$ru<\delta$ (filled dots); above it, $ru>\delta$ (open circles).
There are nine pairs on $j=0$ and six on each dashed diagonal
$j=\pm3$. The right panel plots the ratio in \eqref{eq:diagonal-coeff}
at integer $j$ before multiplication by $\Lr$.}
\label{fig:layers}
\end{figure}

It follows that
\begin{align*}
 \sum_{r,u}\Lambda_\T(r,u)\Lr
 &\lesssim q a_\T b_\T\delta^{1-1/q}(K+1)
 \left(\sum_{l\ge1}(1+l)2^{-l/(2q)}+\sum_{l\ge0}2^{-\beta l}\right).
\end{align*}
Both series converge for $q>2$. For $q\ge3$ they are $O(q^2)$ and
$O(1)$ respectively since $1-2^{-1/(2q)}\gtrsim 1/q$ and $\beta\ge1/6$.
In particular, for $q\ge3$,
\begin{equation}\label{eq:density-sum}
\sum_{r,u}\Lambda_\T(r,u)\mathcal L_\rho
 \lesssim q^3 a_{\mathcal T}b_{\mathcal T}\delta^{1-1/q}(K+1).
\end{equation}
Taking $a_\T=b_\T=1$ in \eqref{eq:tree-before-density} proves
\eqref{tree} for $q>2$. The bound for $q\ge3$ follows from
\eqref{eq:density-sum} and the uniformity established in
Section~\ref{s:uniform}.
\end{proof}

\begin{proof}[Conclusion of the proof of Theorem~\ref{thm:main}]
For $p_1,p_2$ as in the theorem take $q,\theta$ as in
\eqref{eq:exponent-choice}. The tree estimate just proved gives
\eqref{finite-test} by the stopping argument of
Section~\ref{s:stopping}, hence Proposition~\ref{p:testing}
by monotone convergence. Section~\ref{s:pre} then gives
\eqref{main}, including the assertion about the common set of
full measure. For later use, the constant in \eqref{smooth-strong}
contains the factor $C_q=O(q^3)$ from \eqref{eq:density-sum}
and the two exponent gaps displayed there.
\end{proof}

\part{Theorems B and C: the full range and norm growth}\label{part:consequences}

\section{Proof of Theorem B: convergence and the full H\"older range}\label{s:conseq}

For pointwise convergence we keep the two directions in
\eqref{def:T} fixed and use Theorem~\ref{thm:main} to pass from
smooth functions to general data. For the scalar limit we can
first permute the three functions. This is the step that extends
the range of exponents.

\subsection{Joint principal values}\label{s:joint}
For $f_1,f_2\in C_c^\infty(\R^2)$ we first record the support and
cancellation that will also be used in Section~\ref{s:scalar}.
If both supports lie in $[-A,A]^2$, then
\[
 h_{x,y}(t)=f_1(x+t,y)f_2(x,y+t)
\]
vanishes unless $|x|,|y|\le A$ and $|t|\le 2A$: the two untranslated
coordinates first restrict $y$ and $x$, respectively. Moreover
$|h_{x,y}(t)-h_{x,y}(-t)|\le 2|t|\sup_{x,y,u}|h'_{x,y}(u)|$.
Writing the truncation as
$\int_\eps^L(h_{x,y}(t)-h_{x,y}(-t))\,dt/t$ gives joint convergence
uniformly in $(x,y)$, hence also in every finite $L^p$, $p\ge1$.

\begin{proof}[Proof of the corollary to Theorem~\ref{thm:main}]

For general $F_i$ choose $f_{i,n}\in C_c^\infty(\R^2)$ converging to
$F_i$ in $L^{p_i}$. On a common set of full measure, simultaneously
for every pair of radii,
\[
\begin{aligned}
 &|T_{\eps,L}(F_1,F_2)-T_{\eps,L}(f_{1,n},f_{2,n})|\\
 &\qquad\le T_*(F_1-f_{1,n},F_2)+T_*(f_{1,n},F_2-f_{2,n})
 =:D_n .
\end{aligned}
\]
Theorem~\ref{thm:main} gives $\|D_n\|_p\to0$ since
$\sup_n\|f_{1,n}\|_{p_1}<\infty$. Pass to a subsequence along which
$D_n\to0$ almost everywhere. At each such point, given a tolerance,
choose $n$ first, and then take both inner radii sufficiently small
and both outer radii sufficiently large for the smooth pair.
The triangle inequality gives the joint Cauchy criterion for
$T_{\eps,L}(F_1,F_2)$. The limit $T(F_1,F_2)$ is measurable, for
example by taking $\eps=1/k$ and $L=k$ with $k\ge2$.
Finally $|T_{\eps,L}-T|\le2T_*$ on this pair, with $T_*\in L^p$.
Dominated convergence along every sequence of radii tending to
$(0,\infty)$ gives the asserted joint norm convergence.
\end{proof}

\subsection{The scalar form and norm convergence}\label{s:scalar}
\begin{proof}[Proof of Theorem~\ref{thm:scalar}]
For fixed radii the original integral converges absolutely by
H\"older at each $t$ and integration of $1/|t|$ on the annulus.
Hence \eqref{simplex} is valid. At least two of the exponents exceed
$2$, since otherwise two reciprocals already sum to at least one.
Permute the vertices to place these two functions on $(b,c)$ and
$(c,a)$, exchanging arguments where needed. This preserves both the
kernel and all norms. The two coordinate maps in \eqref{coord} are
invertible, so Theorem~\ref{thm:main} followed by H\"older with the
third function gives \eqref{scalar}. In these same coordinates
the corollary to Theorem~\ref{thm:main} gives joint convergence in
the space dual to that of the third function. Pairing with the third
function proves convergence of the scalar integrals. This permutation
is made only for fixed radii; it makes no assertion about the
pointwise supremum after permuting the testing function.
\end{proof}

\begin{corollary}[Individual truncations]
Suppose $1<p_1,p_2<\infty$ and $1/p=1/p_1+1/p_2<1$.
For $F_i\in L^{p_i}(\R^2)$,
\begin{equation}\label{eq:fixed-radii}
 \sup_{0<\eps<L<\infty}\|T_{\eps,L}(F_1,F_2)\|_p
 \lesssim_{p_1,p_2}\|F_1\|_{p_1}\|F_2\|_{p_2}.
\end{equation}
The truncations converge in $L^p$ as $\eps\downarrow0$ and
$L\uparrow\infty$ independently.
\end{corollary}
\begin{proof}
At each fixed pair of radii, Minkowski's and H\"older's inequalities
give an $L^p$ bound with factor $2\log(L/\eps)$. Taking
$(s_0,s_1,s_2)=(p',p_1,p_2)$ in \eqref{scalar} and using $L^p$
duality removes this factor and proves \eqref{eq:fixed-radii}.

For $f_{i,n}\in C_c^\infty$ converging to $F_i$ in $L^{p_i}$,
bilinearity and \eqref{eq:fixed-radii} give
\[
\begin{aligned}
 &\sup_{0<\eps<L}\|T_{\eps,L}(F_1,F_2)
                 -T_{\eps,L}(f_{1,n},f_{2,n})\|_p\\
 &\qquad\lesssim_{p_1,p_2}
 \|F_1-f_{1,n}\|_{p_1}\|F_2\|_{p_2}
 +\|f_{1,n}\|_{p_1}\|F_2-f_{2,n}\|_{p_2}\longrightarrow0 .
\end{aligned}
\]
For each $n$ the truncations of the smooth pair converge jointly
by Section~\ref{s:joint}. The uniform approximation therefore gives
the joint Cauchy criterion in $L^p$ for the original pair.
\end{proof}

The supremum in \eqref{eq:fixed-radii} is outside the norm.
If one of $p_1,p_2$ is at most two, this proof yields neither
an estimate for $T_*$ nor almost-everywhere convergence.

\section{Proof of Theorem C: growth of the maximal norm}\label{s:quant}

The exponent dependence in the upper bound comes from three
places: summing the density levels in \eqref{eq:density-sum},
passing from trees to testing in \eqref{finite-test}, and passing
from sets to norms in \eqref{smooth-strong}. The lower bound uses
just one square.

\begin{proof}[Proof of Theorem~\ref{thm:quant}]
\emph{Upper bound.}
For $p_1=p_2=2p$ with $p\ge2$, choose the auxiliary exponents
of \eqref{eq:exponent-choice} as follows:
\[
 q=3p/2,\qquad \theta=1-\frac5{6p},\qquad
 1-\frac1q-\theta=\theta+\frac1p-1=\frac1{6p}.
\]
The density sum \eqref{eq:density-sum} contributes $O(q^3)$, including the
factor $q$ from \eqref{eq:local-odd}. The gap in \eqref{finite-test} costs
$6p$. Since $2p/q=4/3$, Lemma~\ref{l:max} gives
\[
 \|M_q f\|_{2p}=\|M(|f|^q)\|_{4/3}^{1/q}
 \le (2\cdot36^{3/4})^{1/q}\|f\|_{2p},
\]
and likewise for $g$. The constant at $\theta p'$ multiplies only
an error tending to zero for fixed $p$. The rearrangement estimate
\eqref{eq:rearranged} costs at most the absolute factor $9$ in
addition to the testing constant. The parentheses in
\eqref{smooth-strong} equal $p/(p-1)+6p$. For the error kernels in
\eqref{hard-error} the one-dimensional maximal bound is uniform at
exponent $p\ge2$. Thus the total upper bound is
\[
 C q^3\,(6p)\left(\frac{p}{p-1}+6p\right)+C
 \lesssim p^5 .
\]

\smallskip\noindent\emph{Lower bound.}
Set $F_1=F_2=\ind_{(0,1)^2}$, so both $L^{2p}$ norms equal one.
For $0<x<1/4$ and $1/4<y<3/4$ choose $\eps=x$ and $L=1/4$.
When $-1/4<t<-x$ the first factor vanishes, whereas for $x<t<1/4$
both factors are one. Consequently
\[
 T_*(F_1,F_2)(x,y)\ge\int_x^{1/4}\frac{dt}{t}
 =\log\frac1{4x}.
\]
Integration in $y$ and the substitution $v=\log(1/(4x))$ yield
\[
 \|T_*(F_1,F_2)\|_p^p
 \ge\frac12\int_0^{1/4}\left(\log\frac1{4x}\right)^p dx
 =\frac18\int_0^\infty v^p e^{-v}\,dv
 =\frac{\Gamma(p+1)}8 .
\]
Restricting the integral to $[p,p+1]$ gives the lower bound
$p^p e^{-(p+1)}/8$.
Taking $p$th roots proves the lower bound in \eqref{quant}.
\end{proof}

\section{An application to odd homogeneous kernels}\label{s:rotations}
The method of rotations in \cite[Appendix~B.2]{KTZ} preserves the
distinction between \eqref{eq:fixed-radii} and \eqref{main}.
We give the argument for radial truncations, keeping track of the
uniformity in the linear maps.

\begin{corollary}[Odd homogeneous kernels]
Let $d\ge2$, let $A_1,A_2:\R^d\to\R^d$ be linear, and let
$\Omega\in L^1(\mathbb S^{d-1},d\sigma)$ be odd, where $\sigma$
is surface measure. For $0<\eps<L<\infty$ set
\[
 \mathcal R_{\eps,L}(F_1,F_2)(x)=
 \int_{\eps<|u|<L} F_1(x+A_1u)F_2(x+A_2u)
             \,\Omega(u/|u|)\,\frac{du}{|u|^d}.
\]
If $1<p_1,p_2<\infty$ and $1/p=1/p_1+1/p_2<1$, then
\[
 \sup_{0<\eps<L<\infty}\|\mathcal R_{\eps,L}(F_1,F_2)\|_p
 \lesssim_{p_1,p_2}\|\Omega\|_1\|F_1\|_{p_1}\|F_2\|_{p_2}.
\]
If in addition $p_1,p_2>2$, then
\[
 \left\|\sup_{0<\eps<L<\infty}
             |\mathcal R_{\eps,L}(F_1,F_2)|\right\|_p
 \lesssim_{p_1,p_2}\|\Omega\|_1\|F_1\|_{p_1}\|F_2\|_{p_2}.
\]
The constants are independent of $d,A_1,A_2$.
\end{corollary}

\begin{proof}
First take $F_i\in C_c^\infty(\R^d)$. For $v_1,v_2\in\R^d$ write
\[
 T^{v_1,v_2}_{\eps,L}(F_1,F_2)(x)
 =\int_{\eps<|t|<L}F_1(x+tv_1)F_2(x+tv_2)\,\frac{dt}{t}.
\]
We claim that \eqref{eq:fixed-radii} and \eqref{main} hold for
these truncations in their respective ranges, uniformly in the
vectors. It suffices to treat a single annulus for the former and
a maximum over an arbitrary finite family for the latter.

If $v_1,v_2$ are independent, complete them to the columns of an
invertible matrix $S$ and write $x=S(y_1,y_2,z)$, $z\in\R^{d-2}$.
At each fixed $z$ the two translations act on $(y_1,y_2)$ exactly
as in \eqref{def:T}. Apply the planar estimate on this slice and
then H\"older's inequality in $z$ with exponents $p_1/p,p_2/p$
(omit this step if $d=2$). Returning to $x$ costs the factor
$|\det S|^{1/p-1/p_1-1/p_2}=1$. For a dependent pair approximate
by independent pairs. Dominated convergence on each fixed annulus
gives pointwise convergence, also for a finite maximum. Fatou's
lemma proves the claim.

Polar coordinates and the oddness of $\Omega$ give
\[
 \mathcal R_{\eps,L}(F_1,F_2)
 =\frac12\int_{\mathbb S^{d-1}}\Omega(\omega)
 T^{A_1\omega,A_2\omega}_{\eps,L}(F_1,F_2)\dd\sigma(\omega).
\]
The negative half of the $t$ integral gives the same contribution
as the positive half after $\omega\mapsto-\omega$. Minkowski's
inequality now gives the first bound. For the second, take absolute
values and move the finite maximum inside the angular integral
before applying Minkowski's inequality.

For general $F_i\in L^{p_i}$, the integral of the absolute value
on a fixed annulus has $L^p$ norm at most
$\log(L/\eps)\|\Omega\|_1\|F_1\|_{p_1}\|F_2\|_{p_2}$ by Minkowski's
and H\"older's inequalities. Thus approximation gives both bounds
for every finite family. Applying the absolute integrability
statement on $1/n<|u|<n$, $n\ge2$, gives continuity in the radii
outside a common null set. Exhausting all rational pairs and using
monotone convergence proves the maximal estimate.
\end{proof}

\appendix
\section{Sharpness of the resolvent sampling rule}\label{s:example}

\subsection{Cancellation at a single sample}
We first show that replacing the average \eqref{eq:sampled} by its last
sample $F_\tau$ can invalidate Proposition~\ref{p:cross}, even when
the insertions are the logarithmic derivatives of the Gaussian
masses in \eqref{eq:masses}. Take $q=5$, so $\tau=\rho^{2/5}/4$
by \eqref{eq:resolvents}. Fix $0<x<1$ and set
\[
 X=\frac{x}{\sqrt2}\binom11,\quad L_i=\diag(1,0),\quad L_j=L_k=0,\quad
 v=\frac{\tau x^2}{2-\tau x^2},\quad Y=\frac1{\sqrt{1+v^2}}\binom{-v}{1}.
\]

\smallskip\noindent\emph{Realization by Gaussian masses.}
Use the first pair in \eqref{pairs}, so $(i,j,k)=(0,1,2)$,
and fix $s=1$, $\bz=0$, $\alpha=\alpha^{(i)}$. At vertex $i$
the rate is one and \eqref{eq:masses} gives
\[
 L_i(I)=\frac{\int_I u\gamma_1(u)\,du}{\int_I\gamma_1(u)\,du}.
\]
Choose $I_2=[-1/8,1/8)$, so $L_i(I_2)=0$.
For $I_1=[b,b+1/4)$ the displayed mean depends continuously on $b$.
It is less than one at $b=3/4$ and greater than one at $b=1$.
An intermediate $b$ realizes $L_i(I_1)=1$ with $I_1$ disjoint
from $I_2$. At vertices $j,k$ take one interval each, $J,K$,
symmetric about zero, so $L_j=L_k=0$.

For $a=1,2$ prescribe the constant kernel values
\[
 U|_{I_a\times J}=\frac{X_a}{\sqrt{\omega_i(I_a)\omega_j(J)}},
 \qquad
 C^*|_{I_a\times K}=\frac{Y_a}{\sqrt{\omega_i(I_a)\omega_k(K)}},
\]
and set them equal to zero elsewhere. These values are fixed when
differentiating: only the masses vary. The weighted pair at the
chosen centre, scale and rates is exactly $(X,Y)$. This construction
does not impose the density and support restrictions in
\eqref{eq:normalized}; whether those additional restrictions permit
a single sample is a separate question.

\smallskip\noindent\emph{Cancellation at the last node.}
Recall from \eqref{products} and \eqref{insertions} that
\[
\begin{aligned}
 T&=X^*X=x^2,& H_X&=X^*L_iX=x^2/2,\\
 A_0&=X^*Y=\frac{x(1-v)}{\sqrt{2(1+v^2)}},&
 B_0&=X^*L_iY=\frac{-xv}{\sqrt{2(1+v^2)}} .
\end{aligned}
\]
Since $Q_t=(I-tT)^{-1}$ by \eqref{eq:resolvents}, the expression inside the
square in \eqref{eq:common-row} satisfies
\[
 B_0+tH_XQ_tA_0=B_0\frac{1-t/\tau}{1-tx^2}.
\]
By \eqref{eq:common-row}--\eqref{eq:mixed-columns} the differential expression in \eqref{eq:mass-chain}
vanishes at $t=\tau$. But $\rho^{2/5}\|B_0\|_{\HS}^2\sim_x\rho^{6/5}$,
the cost \eqref{ends} is $E_{X,i}=\rho^2 x^3/(4(1+x))$, and the
other two error terms vanish.
The right side of \eqref{eq:resolvent-lower} is therefore positive for small $\rho$.
In contrast, \eqref{eq:nodes} gives nodes $(\tau/4,\tau)$ and weights
$(8/9,1/9)$. Substitution in \eqref{eq:common-row} yields
\[
 \frac{\sum_\nu\pi_\nu\mathcal H_iF_{t_\nu}}
 {\rho^{2/5}\|B_0\|_{\HS}^2}=\frac1{16(1-\tau x^2/4)^3}
 \longrightarrow \frac1{16}.
\]

\subsection{Polynomial sampling}
For the polynomial inequality \eqref{eq:interpolation}, both the number
of nodes and the constant are sharp. Indeed, for $k<N$ positive nodes
$s_1,\ldots,s_k$, the polynomial $\prod_{j=1}^k(1-t/s_j)$ vanishes at
every node but equals one at zero. To see that no choice of probability
weights on $(0,\tau]$ can improve the constant, take the polynomial
$p_m$ from the proof of Lemma~\ref{l:sample}. It satisfies
\[
 p_m(0)=1,\qquad
 t|p_m(t)|^2=\frac{\tau}{m^2}\sin^2(m\theta)
 \le\frac{\tau}{m^2},\qquad t=\tau\sin^2\theta .
\]
Averaging this inequality gives the upper bound $\tau/m^2$ for
the best constant, attained by the rule in \eqref{eq:nodes}.
The polynomial obstruction alone does not settle the question
for \eqref{eq:resolvent-lower}: one must realize the polynomials
inside the square in \eqref{eq:common-row} and control the edge
errors. We do this next.

\subsection{Realization in the matrix inequality}\label{s:sample-sharpness}
\begin{proposition}\label{p:sample-sharpness}
Fix $q>2$ and put $N=\lceil(q-1)/2\rceil$, $m=2N-1$ as in
\eqref{eq:nodes}. In particular $m<q\le m+2$. For each $0<\rho<1$
let $\nu_\rho$ be a probability measure on $(0,\tau]$,
$\tau=\rho^{2/q}/4$, chosen independently of the matrices and
held fixed under differentiation. Suppose that
\[
 \int \mathcal P_i^{\alpha,0}F_t(X,Y)\dd\nu_\rho(t)
 \ge a_q\rho^{2/q}\|B_0\|_{\HS}^2
    -C_q(1+\|Y\|_{\op}^2)(E_{X,i}+E_{X,j}+E_{Y,k})
\]
holds under the hypotheses of Proposition~\ref{p:cross}, with
$a_q>0$ and $C_q<\infty$ independent of $\rho$ and the matrices.
Then
\[
 a_q\le\frac{1}{2m^2},\qquad
 \#\supp\nu_\rho\ge N\quad\text{for all sufficiently small }\rho .
\]
\end{proposition}

\begin{proof}
Take $(i,j,k)=(0,1,2)$, $\bz=0$, $s=1$ and
$\alpha=\alpha^{(0)}$ as in the two-row example. In particular
$\alpha_i=1$. We construct isometries $U_0,V_0$ from
$\mathbb C^N$ into the interval spaces at $i,j$, respectively,
such that
\[
 U_0^*L_iU_0=hh^*,\qquad V_0^*L_jV_0=0,\qquad
 h=N^{-1/2}(1,\ldots,1)^t .
\]
At $i$ use the interval $I_1$ of logarithmic derivative one
constructed above, together with $N-1$ disjoint pairs of reflected
intervals inside $(-1/2,1/2)$. Within each pair the two logarithmic
derivatives are opposite, so the normalized sum of the two
coordinate vectors has compression zero. These sums and the
coordinate of $I_1$ give a diagonal compression with diagonal
$(1,0,\ldots,0)$. A unitary change of basis gives $hh^*$.
At $j$ use $N$ disjoint reflected pairs in the same way. At $k$
one symmetric interval gives $L_k=0$.

Choose distinct $\lambda_1,\ldots,\lambda_N$ in $(0,1)$, set
$D=\diag(\sqrt{\lambda_1},\ldots,\sqrt{\lambda_N})$ in this proof,
and take
\[
 X=U_0 D V_0^*,\qquad Y=U_0y,\qquad \|y\|_2=1 .
\]
As above, dividing the matrix coefficients by the square roots
of the two interval masses realizes these matrices by step kernels
held fixed under differentiation. We have $\|X\|_{\op}<1$,
$\|Y\|_{\op}=1$ and $K_X=V=0$ in \eqref{insertions}. Thus the
only possibly nonzero cost is $E_{X,i}=O_q(\rho^2)$, since
$T=V_0D^2V_0^*$ and $H_X=V_0Dhh^*DV_0^*$ are fixed.
Since $P_tU_0=U_0(I-tD^2)^{-1}$, putting $w=V_0Dh\ne0$ gives
\[
 X^*L_iP_tY=w\,h^*(I-tD^2)^{-1}y ,
 \qquad
 \mathcal P_i^{\alpha,0}F_t=2t\|Q_t^{1/2}X^*L_iP_tY\|_{\HS}^2
\]
by \eqref{eq:mass-chain} and Lemma~\ref{l:hess}.

Let $P$ be any fixed polynomial of degree less than $N$ with
$P(0)=1$. Put $d(t)=\prod_{\ell=1}^N(1-\lambda_\ell t)$ and write
\[
 \frac{P(t/\tau)}{d(t)}
 =\sum_{\ell=1}^N\frac{b_\ell}{1-\lambda_\ell t},\qquad
 b_\ell=\frac{P(1/(\tau\lambda_\ell))}
                {\prod_{r\ne\ell}(1-\lambda_r/\lambda_\ell)} .
\]
After clearing denominators this is interpolation at the $N$
points $1/\lambda_\ell$. In particular $\sum b_\ell=1$ and
$\|b\|_2\lesssim_{q,P}\tau^{-(N-1)}$ with the $\lambda_\ell$
fixed for each $q$. Taking $y=b/\|b\|_2$ gives
\[
 X^*L_iP_tY=B_0\,\frac{P(t/\tau)}{d(t)},\qquad
 B_0=\frac{w}{\sqrt N\|b\|_2},\qquad
 \|B_0\|_{\HS}\gtrsim_{q,P}\tau^{N-1}.
\]
The edge error is negligible even when $B_0$ tends to zero.
Indeed, since $\rho^2=(4\tau)^q$ and $m=2N-1$,
\[
 \frac{2C_q E_{X,i}}{\rho^{2/q}\|B_0\|_{\HS}^2}
 \lesssim_{q,P}\frac{\tau^q}{\tau\,\tau^{2N-2}}
 =\tau^{q-m}\longrightarrow0
 \qquad(\rho\downarrow0).
\]

Let $\widetilde\nu_\rho$ be the image of $\nu_\rho$ under
$t\mapsto z=t/\tau$. Uniformly on $0\le t\le\tau$, we have
$Q_t=I+O(t)$ in operator norm and $d(t)=1+O_q(t)$.
Dividing the assumed estimate by $\rho^{2/q}\|B_0\|_{\HS}^2$ and
using $2\tau/\rho^{2/q}=1/2$ therefore gives
\[
 a_q\le \frac12\int_{[0,1]}z|P(z)|^2\dd\widetilde\nu_\rho(z)
           +o_{q,P}(1).
\]
Taking the polynomial $p_m$ above with scale one proves the
bound on $a_q$. If the measures had fewer than $N$ support points
along a sequence $\rho\downarrow0$, pass to a subsequence along
which their number is constant and the ordered rescaled points
converge in $[0,1]$. Take $P(z)=\prod_\zeta(1-z/\zeta)$ over
the distinct positive limits $\zeta$. The integrand then tends
to zero at every moving point, including those approaching zero
because of the factor $z$. This contradicts $a_q>0$.
\end{proof}

Since $m<q\le m+2$, Propositions~\ref{p:cross}
and~\ref{p:sample-sharpness} give the optimal order $q^{-2}$ and
the minimum number of samples for these rules in the matrix
inequality \eqref{eq:resolvent-lower}. The construction realizes Gaussian
insertions but does not enforce the projections and density
bounds in \eqref{eq:normalized}. It gives no lower bound on the
number of samples for that narrower class, nor does it determine
the growth of the maximal norm in Theorem~\ref{thm:quant}.

\begin{center}
	{\bf AI usage}
\end{center}
We used ChatGPT 6.3 Astra for English-language editing and proofreading, as well as to explore possible approaches to parts of the proofs. The principal ideas underlying the results were suggested by ChatGPT 6.3 Astra. The authors developed, carefully verified, and rewrote all the mathematical arguments, simplifying most of the proofs in the process. The authors are responsible for this paper.

\par\medskip\noindent\begin{minipage}{\linewidth}
\small\raggedright
\textsc{Wenjuan Li}\\
School of Mathematics and Statistics, Northwestern Polytechnical University, 710129, Xi'an, People's Republic of China\\
\emph{Email address:} \texttt{liwj@nwpu.edu.cn}\par
\medskip
\textsc{Boqian Liu}\\
School of Mathematics and Statistics, Northwestern Polytechnical University, 710129, Xi'an, People's Republic of China\\
\emph{Email address:} \texttt{boq\_liu@mail.nwpu.edu.cn}\par
\medskip
\textsc{Huiju Wang (Corresponding author)}\\
School of Mathematics and Statistics, Henan University, 475000, Kaifeng, People's Republic of China\\
\emph{Email address:} \texttt{huijuwang@mail.nwpu.edu.cn}\par
\medskip
\textsc{Shaoyi Wu}\\
School of Mathematics and Statistics, Northwestern Polytechnical University, 710129, Xi'an, People's Republic of China\\
\emph{Email address:} \texttt{wushaoyi@mail.nwpu.edu.cn}\par
\end{minipage}

\end{document}